\pdfoutput=1
\documentclass[a4paper,12pt,reqno]{amsart}

\usepackage[a4paper,left=26mm,right=26mm,top=25mm,bottom=25mm]{geometry}
\usepackage{amsmath,amssymb,amsthm,mathtools,bm,mathrsfs}
\usepackage{booktabs,array,tabularx,enumitem,etoolbox,needspace}
\usepackage{xcolor}
\definecolor{LinkBlue}{RGB}{0,51,153}
\definecolor{ReferencePurple}{RGB}{76,29,111}
\usepackage[colorlinks=true,linkcolor=LinkBlue,citecolor=ReferencePurple,urlcolor=ReferencePurple,pdfauthor={Ruiyi Zhang, Xiaoxin Zheng}]{hyperref}

\allowdisplaybreaks[2]
\setlist[enumerate]{label=(\arabic*),leftmargin=2.2em,topsep=5pt,itemsep=4pt,parsep=3pt}
\newcolumntype{L}[1]{>{\raggedright\arraybackslash}p{#1}}
\numberwithin{equation}{section}

\makeatletter
\AtBeginDocument{\setlength{\linespacing}{\baselineskip}}
\g@addto@macro\@adjustvertspacing{%
  \setlength{\jot}{6pt}%
  \setlength{\abovedisplayskip}{10pt plus 2.5pt minus 2pt}%
  \setlength{\belowdisplayskip}{10pt plus 2.5pt minus 2pt}%
  \setlength{\abovedisplayshortskip}{6.5pt plus 2pt minus 1.5pt}%
  \setlength{\belowdisplayshortskip}{8.5pt plus 2pt minus 1.5pt}%
}
\patchcmd{\abstract}{\Small}{\small}{}{}
\patchcmd{\@setauthors}{\footnotesize}{\normalfont\fontsize{10}{12}\selectfont}{}{}
\renewcommand\section{\@startsection{section}{1}\z@
  {1.1\linespacing\@plus.4\linespacing}{.55\linespacing}%
  {\normalfont\scshape\centering}}
\renewcommand\subsection{\@startsection{subsection}{2}\z@
  {.85\linespacing\@plus.3\linespacing}{.35\linespacing}%
  {\normalfont\bfseries}}
\def\l@section{\@tocline{1}{4pt plus 1pt}{0pt}{2.1em}{\bfseries}}
\def\l@subsection{\@tocline{2}{0pt}{1.6em}{2.8em}{}}
\makeatother

\newtheorem{theorem}{Theorem}[section]
\newtheorem{lemma}[theorem]{Lemma}
\newtheorem{proposition}[theorem]{Proposition}
\newtheorem{corollary}[theorem]{Corollary}
\theoremstyle{definition}
\newtheorem*{comparison}{Remark}
\newtheorem*{definition}{Definition}
\newtheorem{remark}[theorem]{Remark}
\BeforeBeginEnvironment{theorem}{\Needspace{6\baselineskip}}
\BeforeBeginEnvironment{lemma}{\Needspace{6\baselineskip}}
\BeforeBeginEnvironment{proposition}{\Needspace{5\baselineskip}}
\BeforeBeginEnvironment{corollary}{\Needspace{5\baselineskip}}
\BeforeBeginEnvironment{remark}{\Needspace{4\baselineskip}}
\BeforeBeginEnvironment{definition}{\Needspace{4\baselineskip}}

\newcommand{\RR}{\mathbb R}
\newcommand{\TT}{\mathbb T}
\newcommand{\ZZ}{\mathbb Z}
\newcommand{\Sym}{\mathcal S}
\newcommand{\MM}{\mathcal M}
\newcommand{\DD}{\mathscr D}
\newcommand{\loc}{\mathrm{loc}}
\newcommand{\dd}{\mathrm d}
\newcommand{\dx}{\,\dd\boldsymbol{x}}
\newcommand{\dy}{\,\dd\boldsymbol{y}}
\newcommand{\dt}{\,\dd t}

\newcommand{\ii}{\mathrm i}
\newcommand{\Div}{\operatorname{div}}
\newcommand{\Dtwo}{\operatorname{div}^{2}}
\newcommand{\tr}{\operatorname{tr}}
\newcommand{\supp}{\operatorname{supp}}
\newcommand{\curl}{\operatorname{curl}}
\newcommand{\inc}{\operatorname{inc}}
\newcommand{\dist}{\operatorname{dist}}

\newcommand{\sym}{\nabla_{\mathrm{sym}}}
\newcommand{\weakstar}{\overset{*}{\rightharpoonup}}
\newcommand{\opB}{\mathcal B}
\newcommand{\opL}{\mathcal L}
\newcommand{\opP}{\mathcal P}
\newcommand{\opA}{\mathcal A}
\newcommand{\ind}{\mathbf 1}
\newcommand{\bu}{\boldsymbol{u}}
\newcommand{\bv}{\boldsymbol{v}}
\newcommand{\bw}{\boldsymbol{w}}
\newcommand{\bz}{\boldsymbol{z}}
\newcommand{\bx}{\boldsymbol{x}}
\newcommand{\by}{\boldsymbol{y}}
\newcommand{\bk}{\boldsymbol{k}}
\newcommand{\bmvec}{\boldsymbol{m}}
\newcommand{\be}{\boldsymbol{e}}
\newcommand{\bfv}{\boldsymbol{f}}
\newcommand{\bg}{\boldsymbol{g}}
\newcommand{\bxi}{\boldsymbol{\xi}}
\newcommand{\bnu}{\boldsymbol{\nu}}
\newcommand{\btau}{\boldsymbol{\tau}}
\newcommand{\bomega}{\boldsymbol{\omega}}
\newcommand{\bphi}{\boldsymbol{\varphi}}
\newcommand{\bpsi}{\boldsymbol{\psi}}
\newcommand{\bzero}{\boldsymbol{0}}
\newcommand{\Id}{\mathbf{I}}
\newcommand{\J}{\mathbf{J}}
\newcommand{\M}{\mathbf{M}}
\newcommand{\Tens}{\mathbf{T}}
\newcommand{\R}{\mathbf{R}}
\newcommand{\Q}{\mathbf{Q}}
\newcommand{\F}{\mathbf{F}}
\newcommand{\G}{\mathbf{G}}
\newcommand{\D}{\mathbf{D}}
\newcommand{\E}{\mathbf{E}}
\newcommand{\A}{\mathbf{A}}
\newcommand{\B}{\mathbf{B}}
\newcommand{\PP}{\mathbf{P}}
\newcommand{\HH}{\mathbf{H}}
\newcommand{\SSS}{\mathbf{S}}
\newcommand{\bmu}{\boldsymbol{\mu}}
\newcommand{\Zero}{\mathbf 0}

\title[Rigidity and flexibility in Navier-Stokes flows]{Rigidity and flexibility in weak limits of Navier-Stokes flows}
\hypersetup{pdftitle={Rigidity and flexibility in weak limits of Navier-Stokes flows}}
\author[R.~Zhang]{Ruiyi Zhang}
\author[X.~Zheng]{Xiaoxin Zheng}
\begin{document}
\begin{abstract}
The weak limit of a sequence of velocities need not determine the limit of the convective fluxes. For the unforced incompressible Navier-Stokes equations at fixed positive viscosity, we ask which fluxes can arise locally from distributional solutions when we prescribe the limits of both velocity and physical pressure. If the pressures converge strongly in $L^1_{\loc}$, energy concentration in dimensions three and higher can produce any positive semidefinite additional stress compatible with the momentum equation. In two dimensions such a stress can be realized if and only if its double divergence vanishes. This restriction disappears under distributional convergence of the pressures. We use an endpoint estimate for the symmetric gradient to describe energy concentration on time slices in the plane, and stress potentials from the elasticity complex to construct local perturbations that preserve the pressure. In dimensions three and higher we also confine both velocity and pressure to any prescribed space-time cylinder, realize any nonnegative smooth energy profile compactly supported in its time interval and minimize the $L^1$ norm of the pressure at each time.
\end{abstract}
\maketitle
\tableofcontents

\section{Introduction}\label{sec:intro}

\subsection{Weak limits of Navier-Stokes flows}\label{sub:limits}

Let $U$ be a nonempty open subset of $\RR\times\RR^n$, $n\ge2$. We consider the unforced incompressible Navier-Stokes equations
\begin{equation}\label{eq:NS}
 (\partial_t-\Delta)\bu+\Div(\bu\otimes\bu+p\Id)=\bzero,\qquad
 \Div\bu=0 .
\end{equation}
The viscosity is fixed and positive, and we choose units in which it equals one. We study distributional solutions without imposing an energy inequality.

At fixed positive viscosity, De Lellis and Sz\'ekelyhidi \cite[Theorem 3.2]{DeLellisSzekelyhidi2022} proved that the velocity of any smooth strict subsolution on the three-dimensional torus is a weak limit in space-time $L^2$ of velocities solving \eqref{eq:NS}. How much of the subsolution can we recover in this limit?

Suppose that $\bu$, $p$ and a symmetric tensor $\M$ satisfy
\[
 (\partial_t-\Delta)\bu+\Div(\M+p\Id)=\bzero,\qquad
 \Div\bu=0,\qquad \M\ge\bu\otimes\bu .
\]
Can we find, on each relatively compact open subset of $U$, a single sequence of weak solutions for which
\[
 \bu_j\rightharpoonup\bu,\qquad
 \bu_j\otimes\bu_j\weakstar\M,\qquad p_j\longrightarrow p\,?
\]
Only the sum $\M+p\Id$ enters the momentum equation. For any $\rho\ge0$, the change
\[
 (\M,p)\longmapsto(\M+\rho\Id,p-\rho)
\]
leaves this sum unchanged while increasing the energy density $\tr\M$ by $n\rho$. Once we prescribe the full convective flux and the physical pressure separately, the answer depends both on the dimension and on how we ask the pressures to converge.

Consider first a smooth example. Take a nonnegative $\rho\in C_c^\infty(U)$ with $\Delta\rho\not\equiv0$. Prescribe zero limiting velocity and set
\[
 \M=\rho\Id,\qquad p=-\rho .
\]
Then $\M+p\Id=\Zero$. Given an open set $U_0\Subset U$, can the squares $(\bu_j\cdot\bxi)^2$ have the same limiting density $\rho$ for every unit vector $\bxi$? We seek weak solutions on $U_0$ with
\[
 \bu_j\rightharpoonup\bzero\ \text{in }L^2(U_0),\qquad
 \bu_j\otimes\bu_j\weakstar\rho\Id,\qquad
 p_j\to-\rho\ \text{in }L^1(U_0) .
\]
The fluxes converge locally weakly-$*$ as measures. In dimensions three and higher, all three limits can always be realized. In two dimensions, if $\Delta\rho$ is nonzero somewhere in $U_0$, even local uniform integrability of the pressures rules out the first two limits occurring together.
If we allow the pressures to concentrate, requiring only $\sup_j\|p_j\|_{L^1(U_0)}<\infty$ and $p_j\weakstar-\rho$, the same triple can be realized in two dimensions.

\subsection{Weak solutions, concentration and the generation problem}\label{sub:background}

We study limits in the interior without prescribing common initial data. For fixed initial data, the energy inequality plays an important role in selecting solutions. Leray \cite{Leray1934} established global existence of weak solutions with energy bounds in the whole space and Hopf \cite{Hopf1951} treated the initial boundary value problem. The work of Prodi, Serrin and Ladyzhenskaya \cite{Prodi1959,Serrin1963,Ladyzhenskaya1967} shows how additional space-time integrability yields weak-strong uniqueness in this class. For the periodic case see Wiedemann \cite[Theorem 4.2]{Wiedemann2018}.

What happens when neither solution has this additional integrability? In $\RR^3$, Albritton, Bru\'e and Colombo \cite{AlbrittonBrueColombo2022} constructed two distinct Leray solutions with zero initial data and the same self-similar force.
For the unforced equations, Thomas Y. Hou, Wang and Yang \cite[Theorem 1]{HouWangYang} constructed a compactly supported initial datum with infinitely many suitable Leray-Hopf solutions.
Thomas Y. Hou, Qin, Song and Zhang \cite[Theorem 1.1]{HouQinSongZhang} found a nonzero initial datum that admits a continuum of solutions satisfying the energy equality on a common time interval.

In the whole space, Fabes, Jones and Rivi\`ere \cite[Theorems (2.1) and (4.2)]{FabesJonesRiviere1972} related the weak and integral formulations, and Furioli, Lemari\'e-Rieusset and Terraneo \cite[Theorem 1]{FurioliLemarieRieussetTerraneo2000} proved uniqueness in $C([0,T);L^3(\RR^3))$. For critical $L^n$ spaces on smooth domains see \cite{LionsMasmoudi2001,Masmoudi2003}, and for critical Besov spaces in the plane see \cite{GallagherPlanchon}.

For incompressible Euler, Brenier, De Lellis and Sz\'ekelyhidi \cite[Theorem 2]{BrenierDeLellisSzekelyhidi2011} extended weak-strong uniqueness to measure-valued solutions satisfying the energy inequality. As long as a strong solution exists, the energy inequality rules out both oscillation and concentration for the same initial data.

The compensated compactness theory of Murat and Tartar \cite{Murat1978,Tartar1979} relates the possible directions of oscillation to linear differential constraints. In his 1978 lecture, Tartar \cite[p.~IX.8, (17)]{Tartar1978} described these directions for first-order constant-coefficient operators by the union of the kernels of their symbols at nonzero frequencies. For the same formula and its application to conservation laws see \cite[pp.~270 and 278, (10) and (26)]{Tartar1983}.
M\"uller and \v Sver\'ak \cite{MullerSverak2003} and Kirchheim \cite{Kirchheim2003} developed iterative and Baire category methods for first-order differential inclusions.
De Lellis and Sz\'ekelyhidi expressed the Euler equations as linear conservation laws subject to a pointwise constraint. They used localized oscillations along the wave cone to construct solutions with bounded, compactly supported velocity and pressure \cite{DeLellisSzekelyhidi2009}, and strict subsolutions to study energy and admissibility \cite{DeLellisSzekelyhidi2010}. For the role of the wave cone in this formulation, see \cite{DeLellisSzekelyhidi2012}.

For periodic Euler flows in three dimensions, Constantin, E and Titi \cite{ConstantinETiti} proved energy conservation above the H\"older exponent $1/3$. Building on advances in prescribing the energy of continuous flows \cite{DeLellisSzekelyhidi2013} and approximating strict subsolutions by H\"older flows \cite{DaneriSzekelyhidi2017}, Isett \cite{Isett2018} constructed nontrivial flows of compact temporal support at every positive H\"older exponent below $1/3$. With weak fractional dissipation, Colombo, De Lellis and De Rosa \cite{ColomboDeLellisDeRosa2018} proved nonuniqueness of Leray solutions for some initial data. De Rosa \cite{DeRosa2019} extended the range of dissipation exponents.

With the full Laplacian, a central difficulty is to make the viscous stress small while keeping the kinetic energy fixed. Buckmaster and Vicol \cite{BuckmasterVicol2019} used spatial intermittency to construct finite-energy weak solutions on the three-dimensional torus with prescribed energy profiles.
For a pipe flow that is constant along its axis, concentration is confined to the transverse directions. In dimensions four and higher this suffices to construct nonzero stationary solutions, as Luo \cite{Luo2019} showed.

Time dependence opens up a further possibility. Buckmaster, Colombo and Vicol \cite{BuckmasterColomboVicol2022} used intermittent jets to join two mean-zero strong solutions and confined the singular times to a set of Hausdorff dimension less than one.
Cheskidov and Luo \cite[Theorem 1.5]{CheskidovLuo2022} combined spatial concentration with temporal intermittency. For every mean-zero divergence-free $\bu_0\in L^2(\TT^2)$ they constructed a weak solution $\bu$ that differs from the Leray-Hopf solution with the same data and satisfies $\lim_{t\downarrow0}\|\bu(t)-\bu_0\|_{L^2(\TT^2)}=0$. They subsequently obtained nonuniqueness in $C([0,T];L^p(\TT^2))$ for each $1\le p<2$ \cite[Theorem 1.2]{CheskidovLuo2023}.

On the two-dimensional torus, Lemari\'e-Rieusset \cite[Proposition 1]{LemarieRieusset2025} proved uniqueness of integral solutions in $C([0,T);L^{2,1}(\TT^2))$. For weak solutions defined using divergence-free test fields, Hedong Hou \cite[Theorem 1.1]{Hou2026} proved nonuniqueness in $C([0,T];L^2(\TT^2))$.

These results compare velocities evolving from the same initial data. In a weak limit, even complete knowledge of the limiting velocity can leave open how the kinetic energy is distributed among directions.

DiPerna and Majda \cite{DiPernaMajda1987} introduced measure-valued solutions to study limits of incompressible flows.
In the generalized Young measure formulation of Alibert and Bouchitt\'e \cite{AlibertBouchitte1997}, a probability measure $\nu_{t,\bx}$ describes oscillation, while a measure $\lambda$ and a distribution of directions $\nu^\infty_{t,\bx}$ describe the intensity and direction of concentration.
Conversely, can a sequence of weak solutions generate a prescribed measure? For bounded-energy measure-valued solutions of incompressible Euler, Sz\'ekelyhidi and Wiedemann \cite{SzekelyhidiWiedemann2012} answered this question affirmatively.

Tracking the pressure as well imposes further constraints on generation. For periodic weak solutions with uniformly bounded velocities and pressures, Gallenm\"uller \cite[Theorem 1.1]{Gallenmuller2023} derived a necessary Jensen-type inequality for the augmented Young measure.

At fixed positive viscosity, De Lellis and Sz\'ekelyhidi \cite[Theorem 3.2]{DeLellisSzekelyhidi2022} linked weak approximation in three dimensions to the failure of the embedding of $W^{1,1}(\TT^3)$ into $L^2(\TT^3)$. For $n\ge3$, $1<r<2n/(n+2)$ and a smooth strictly positive energy profile $e$, Sattig and Sz\'ekelyhidi \cite[Theorems 2 and 5 and (21a)]{SattigSzekelyhidi2023} completed the corresponding space of subsolution velocities in the $C([0,T];W^{1,r}(\TT^n))$ metric. The weak solutions with $\bu\in C([0,T];L^2(\TT^n))$ and $\|\bu(t)\|_{L^2(\TT^n)}^2=2e(t)$ form a residual set in this completion.

\Needspace{10\baselineskip}
\par\smallskip\noindent\textbf{From differential inclusions to the elasticity complex.}\enspace\ignorespaces
Inspired by the work of De Lellis and Sz\'ekelyhidi on the Euler equations \cite{DeLellisSzekelyhidi2009,DeLellisSzekelyhidi2010}, we first sought to characterize weak limits of Navier-Stokes flows via differential inclusions. The search for local perturbations preserving the physical pressure led us to two differential operators
\[
 \begin{aligned}
 \opL\bv&=2\sym\bv-2(\Div\bv)\Id,\\
 \opB\Q&=\Delta\Q-2\sym(\Div\Q)+(\Dtwo\Q)\Id.
 \end{aligned}
\]
They satisfy, respectively,
\[
 \Dtwo\opL=0,\qquad \Div\opB=0.
\]

In their work on nonuniqueness for the three-dimensional Navier-Stokes equations, Coiculescu and Palasek had already used $\mathcal D=-\opL$ \cite[Definitions 3.4, 3.10 and Remark 3.11]{CoiculescuPalasek2026}.

Partway through our investigation, we noticed a fundamental difference between two and three dimensions. In two dimensions, local uniform integrability of the pressures forces the defect measure to satisfy
\[
 \Dtwo\bmu=0,
\]
even though $\Div\bmu$ need not vanish.

It occurred to us that these differential identities might be part of a differential complex. This led us to the classical elasticity complex \cite[(2)]{Eastwood2000}. In two dimensions,
\[
 \opB\Q=(\Delta\tr\Q)\Id-\nabla^2\tr\Q,
\]
whereas in three dimensions,
\[
 \opB\Q=-\inc\bigl(\Q-(\tr\Q)\Id\bigr).
\]
These are the Airy stress potential \cite{Airy1863} and, after a trace transformation, the Beltrami stress potential \cite{Beltrami1892}.

We can add a divergence-free, trace-free symmetric tensor to the stress while preserving both the physical pressure and the trace of the flux. At each nonzero frequency $\bxi$, Proposition~\ref{prop:transverse} gives
\[
 \dim\{\Tens\in\Sym^n:\Tens\bxi=\bzero,\ \tr\Tens=0\}
 =\frac{(n+1)(n-2)}2 .
\]
In two dimensions $\bxi^\perp$ is a line, so the trace determines the entire transverse stress. In three dimensions $\bxi^\perp$ is a plane. We use the two degrees of freedom of a trace-free symmetric matrix on this plane to remove a logarithmic loss in the viscous stress.

\subsection{The linear system and local recovery}\label{sub:defs}

Write $\Sym^n$ for the space of real symmetric matrices and $\Sym^n_+$ for its positive semidefinite cone.
We denote distributions by $\DD'(U)$ and locally finite Radon measures by $\MM_{\loc}(U)$. We test weak-$*$ convergence in the latter space against compactly supported continuous functions.
We write $\MM(U;X)$ for Radon measures of finite total variation with values in a finite-dimensional space $X$. For a symmetric matrix-valued measure, $\bmu\ge\Zero$ means that $\bxi^\top\bmu\bxi\ge0$ for every $\bxi\in\RR^n$.
We denote the cone of these measures in $\MM(U;\Sym^n)$ by $\MM(U;\Sym^n_+)$, with the same convention locally. We often identify a locally integrable function with the measure having that density.

Taking the full convective flux $\M$ as an independent unknown gives the linear system
\begin{equation}\label{eq:NS_lin}
 (\partial_t-\Delta)\bu+\Div(\M+p\Id)=\bzero,\qquad \Div\bu=0 .
\end{equation}
Here $\nabla,\Div,\Delta$ act on the spatial variables. We take the divergence of a matrix by rows and set $\Dtwo\Q=\sum_{i,k}\partial_i\partial_kQ_{ik}$.
In the sense of distributions, \eqref{eq:NS_lin} means that $\Div\bu=0$ and that, for every $\bphi\in C_c^\infty(U;\RR^n)$,
\begin{equation}\label{eq:NS_lin_weak}
 \int_U\bu\cdot(-\partial_t\bphi-\Delta\bphi)\dx\dt
 -\int_U\nabla\bphi:\dd\M-\langle p,\Div\bphi\rangle=0 .
\end{equation}

\begin{definition}[{Weak solutions, relaxed solutions and recovery sequences}]\phantomsection\label{def:recovery}
Let $\bu\in L^2_{\loc}(U;\RR^n)$, $\M\in\MM_{\loc}(U;\Sym^n)$ and $p\in\DD'(U)$.
We call $(\bu,p)$ a \emph{weak solution} of \eqref{eq:NS} if $p\in\MM_{\loc}(U)$ and \eqref{eq:NS_lin} holds with $\M=\bu\otimes\bu\,\dd\bx\dt$.
We call $(\bu,\M,p)$ a \emph{relaxed solution} if it satisfies \eqref{eq:NS_lin} and its defect measure satisfies
\begin{equation}\label{eq:defect}
 \bmu=\M-\bu\otimes\bu\,\dd\bx\dt\ge\Zero .
\end{equation}
Here $p$ may be a distribution.

On an open set $U_0\Subset U$, a \emph{local recovery sequence} for $(\bu,\M)$ is a sequence of weak solutions $(\bu_j,p_j)\in L^2(U_0;\RR^n)\times L^1(U_0)$ on $U_0$ such that
\begin{equation}\label{eq:rec_conv}
 \begin{aligned}
 \bu_j&\rightharpoonup\bu &&\text{in }L^2(U_0),\\
 \bu_j&\to\bu &&\text{in }L^r(U_0)\quad(1\le r<2),\\
 \bu_j\otimes\bu_j&\weakstar\M &&\text{in }\MM_{\loc}(U_0;\Sym^n).
 \end{aligned}
\end{equation}
We specify the convergence of the pressures separately in each result.
\end{definition}

Local recoverability always means that such a sequence exists on every $U_0\Subset U$. The sequence may depend on $U_0$.
For fixed $\bu,\M$, equation \eqref{eq:NS_lin_weak} determines $p$ up to a distribution with zero spatial gradient. On a connected cylinder this distribution depends only on time.
Our results concern a prescribed representative $p$. In the whole space, compact spatial support fixes the representative uniquely.
We retain the trace of $\M$ and distinguish the physical pressure $p$ from the modified pressure $\Pi=p+\tr\M/n$ obtained by absorbing the trace.

We say that pressures $p_j\in L^1_{\loc}(U_0)$ are locally uniformly integrable if, for every $V\Subset U_0$,
\[
 \lim_{\ell\to\infty}\sup_j
 \int_{V\cap\{|p_j|>\ell\}}|p_j|\dx\dt=0 .
\]
In a cylinder $I\times\Omega$, $I$ is a nonempty open interval and $\Omega$ a nonempty open subset of $\RR^n$. An interior cylinder satisfies $I\times\Omega\Subset U$.

\Needspace{10\baselineskip}
\subsection{Main results}\label{sub:results}

\begin{theorem}[{Local compactness for $n\ge2$ and local weak closure for $n\ge3$}]\label{thm:closure}
Let $U$ be a nonempty open subset of $\RR\times\RR^n$.
\begin{enumerate}[label=(\roman*)]
\item Let $n\ge2$. Let $(\bu_j,p_j)$ be weak solutions on $U$ bounded in $L^2_{\loc}(U;\RR^n)\times\MM_{\loc}(U)$. There is a relaxed solution $(\bu,\M,p)$ on $U$, with $p\in\MM_{\loc}(U)$, such that along a subsequence
\begin{equation}\label{eq:closure_conv}
 \begin{aligned}
 \bu_j&\to\bu &&\text{in }L^r_{\loc}(U)\quad(1\le r<2),\\
 \bu_j&\rightharpoonup\bu &&\text{in }L^2_{\loc}(U),\\
 \bu_j\otimes\bu_j&\weakstar\M &&\text{in }\MM_{\loc}(U;\Sym^n),\\
 p_j&\weakstar p &&\text{in }\MM_{\loc}(U).
 \end{aligned}
\end{equation}
\item Let $n\ge3$ and let $(\bu,\M,p)$ be any relaxed solution on $U$ with $p\in\DD'(U)$. Every $U_0\Subset U$ admits a local recovery sequence with $p_j\to p$ in $\DD'(U_0)$. If $p\in\MM_{\loc}(U)$, we can arrange that
\begin{equation}\label{eq:pressure_bound}
 \sup_j\|p_j\|_{L^1(U_0)}<\infty,\qquad
 p_j\weakstar p\quad\text{in }\MM_{\loc}(U_0).
\end{equation}
If $p\in L^1_{\loc}(U)$, we can arrange that $p_j\to p$ in $L^1(U_0)$.
\end{enumerate}
\end{theorem}

\begin{comparison}[{Approximating the velocity and recovering the flux}]
The approximation results in Section~\ref{sub:background} for flows at fixed viscosity concern the velocity. In Theorem~\ref{thm:closure}(ii) a single sequence recovers the prescribed physical pressure and satisfies
\[
 (\bu_j\cdot\bxi)^2\,\dx\dt\weakstar\bxi^\top\M\bxi
 \quad\text{in}\ \MM_{\loc}(U_0)
 \qquad(\bxi\in\RR^n).
\]
This prescribes how the energy in each direction is distributed in space and time. The defect may be singular, and its density with respect to its trace may lie on the boundary of the positive semidefinite cone.
\end{comparison}

\begin{comparison}[{Second moments of the concentration directions}]
For Euler flows on $\RR^n\times[0,T]$, Sz\'ekelyhidi and Wiedemann \cite[Theorem 1]{SzekelyhidiWiedemann2012} recover the full distribution of concentration directions. Their energy bound gives $\lambda=\lambda_t\,\dd t$ with $\operatorname*{ess\,sup}_{0<t<T}\lambda_t(\RR^n)<\infty$. At the level of second moments, Daneri and Sz\'ekelyhidi \cite[Theorem 1.2]{DaneriSzekelyhidi2017} approximate the velocity and quadratic flux of a smooth strict subsolution on $\TT^3$ by H\"older Euler flows. Both quantities converge weakly-$*$ in $L^\infty(\TT^3)$ uniformly in time, and the spatial integral of the flux agrees exactly at every time.

Local convergence in measure in Theorem~\ref{thm:closure}(i) rules out velocity oscillations. Along a further subsequence, $|\bu_j|\bu_j$ generates a generalized Young measure locally. By the representation formula of Alibert and Bouchitt\'e \cite[Theorem 2.5 and Remark 2.6]{AlibertBouchitte1997}, its concentration measure $\lambda$ and distribution of directions $\nu^\infty_{t,\bx}$ satisfy
\[
 \lambda=\tr\bmu,\qquad
 \bmu=\left(\int_{\mathbb S^{n-1}}\bomega\otimes\bomega
                    \,\dd\nu^\infty_{t,\bx}(\bomega)\right)\lambda .
\]
Theorem~\ref{thm:closure}(ii) prescribes the second moment of this distribution. The full distribution may remain undetermined.
\end{comparison}

For $p\in\MM_{\loc}(U)$, part (ii) and the two-dimensional results below allow the sequence to depend on $U_0$. It is therefore equivalent to require only $p_j\weakstar p$ in $\MM_{\loc}(U_0)$ in place of \eqref{eq:pressure_bound}.
Indeed, choose $U_0\Subset U_1\Subset U$ and restrict a recovery sequence on $U_1$ to $U_0$. Zero extension $C_0(U_0)\hookrightarrow C_c(U_1)$ and the uniform boundedness principle give $\sup_j\|p_j\|_{L^1(U_0)}<\infty$. For a sequence given only on $U_0$, local weak-$*$ convergence guarantees a uniform bound only on relatively compact subsets.

In two dimensions, taking the divergence of \eqref{eq:NS_lin} gives
\begin{equation}\label{eq:div2_balance}
 \Delta p+\Dtwo(\bu\otimes\bu)=-\Dtwo\bmu .
\end{equation}
If $\Dtwo\bmu=0$, the prescribed pressure itself solves $\Delta p=-\Dtwo(\bu\otimes\bu)$. When $\Dtwo\bmu\ne0$, we can still ask whether $\Delta p_{\bu}=-\Dtwo(\bu\otimes\bu)$ has a locally integrable solution.

\begin{theorem}[{Three pressure conditions in two dimensions}]\label{thm:2d_class}
Let $U\subset\RR\times\RR^2$ be nonempty and open, with $\bu\in L^2_{\loc}(U;\RR^2)$, $\M\in\MM_{\loc}(U;\Sym^2)$ and $p\in\DD'(U)$.
\begin{enumerate}[label=(\arabic*)]
\item \textbf{Locally uniformly integrable pressures.}
Suppose $p\in\MM_{\loc}(U)$. Every $U_0\Subset U$ admits a local recovery sequence with locally uniformly integrable pressures and $p_j\weakstar p$ in $\MM_{\loc}(U_0)$ if and only if $(\bu,\M,p)$ is a relaxed solution, $p\in L^1_{\loc}(U)$ and
\begin{equation}\label{eq:div2_zero}
 \Dtwo\bmu=0\qquad\text{in }\DD'(U).
\end{equation}
Under these conditions we can arrange that $p_j\to p$ in $L^1(U_0)$.

Now fix $U_0\Subset U$. Suppose a sequence of weak solutions on $U_0$ satisfies \eqref{eq:rec_conv} and its pressures are locally uniformly integrable. Even without assuming convergence of the pressures, we have on every interior cylinder $I\times\Omega\Subset U_0$
\begin{equation}\label{eq:2d_mixed_compact}
 \bu_j\to\bu\quad\text{in }L^q(I;L^2(\Omega;\RR^2))
 \qquad (1\le q<2).
\end{equation}
\item \textbf{Uniform $L^1(U_0)$ bounds on the pressures for locally integrable limiting flux and pressure.}
Suppose $\M,p$ are locally integrable on $U$. Every $U_0\Subset U$ admits a local recovery sequence with the pressure bound and weak-$*$ convergence in \eqref{eq:pressure_bound} if and only if $(\bu,\M,p)$ is a relaxed solution and, for every $I\times\Omega\Subset U$, there is a $p_{\bu}\in L^1(I\times\Omega)$ satisfying
\begin{equation}\label{eq:kin_pressure}
 \Delta p_{\bu}=-\Dtwo(\bu\otimes\bu)
 \qquad\text{in }\DD'(I\times\Omega).
\end{equation}
\item \textbf{Distributional convergence of the pressures.}
Every $U_0\Subset U$ admits a local recovery sequence with $p_j\to p$ in $\DD'(U_0)$ if and only if $(\bu,\M,p)$ is a relaxed solution.
\end{enumerate}
\end{theorem}

In Theorem~\ref{thm:2d_class}(1), local uniform integrability of the pressures together with local weak-$*$ convergence to $p$ is equivalent to $p_j\rightharpoonup p$ in $L^1_{\loc}(U_0)$ by the Dunford-Pettis theorem and uniqueness of distributional limits. We can also achieve strong convergence in the construction.

\begin{comparison}[{Three conditions on the pressure}]
By \eqref{eq:div2_balance}, the given physical pressure $p$ itself solves \eqref{eq:kin_pressure} in (1). Part (2) allows a different $p_{\bu}$, and (3) requires no integrable $p_{\bu}$.
Table~\ref{tab:regimes} compares the three conditions when $\M$ and $p$ are locally integrable. Passing from (1) to (2) strictly enlarges the class of limits. Indeed, for $\bu=\bzero$, $\M=\rho\Id$ and $p=-\rho$ we can take $p_{\bu}=0$, yet $\Delta p=-\Delta\rho\not\equiv0$. Even without assuming convergence of the pressures, local uniform integrability would give a convergent subsequence by Theorem~\ref{thm:closure}(i), and (1) would force $\Delta\rho=0$.
\end{comparison}

\begin{table}[htbp]
\centering
\caption{Criteria for local recovery (Theorems~\ref{thm:closure}(ii) and~\ref{thm:2d_class})}
\label{tab:regimes}
\begin{minipage}{\linewidth}
Let $(\bu,\M,p)$ be a relaxed solution with locally integrable $\M$ and $p$. Require \eqref{eq:rec_conv} on each $U_0\Subset U$ and, in the last two rows, $p_j\weakstar p$ in $\MM_{\loc}(U_0)$. Write $Q=I\times\Omega$.
\end{minipage}
\par\medskip
\setlength{\tabcolsep}{5pt}
\renewcommand{\arraystretch}{1.32}
\begin{tabularx}{\linewidth}{@{}L{46mm} >{\raggedright\arraybackslash}X l@{}}
\toprule
Pressure condition & $n=2$ & $n\ge3$\\
\midrule
$p_j\to p$ in $\DD'(U_0)$ & No restriction & No restriction\\
\addlinespace[5pt]
$\sup_j\|p_j\|_{L^1(U_0)}<\infty$ &
$\forall\,Q\Subset U,\ \exists\,q\in L^1(Q)$\newline
$\Delta q=-\Dtwo(\bu\otimes\bu)$ & No restriction\\
\addlinespace[5pt]
Local uniform integrability on $U_0$ &
$\Delta p=-\Dtwo(\bu\otimes\bu)$ & No restriction\\
\bottomrule
\end{tabularx}
\end{table}

In higher dimensions the perturbations that generate the flux have another property. Apart from the isotropic shift $(\M,p)\mapsto(\M+\rho\Id,p-\rho)$, they preserve the spatial integral of the flux at each time.
Starting from the zero solution, we can add isotropic flux and decrease the pressure in successive steps, converting the entire prescribed integral of the trace into kinetic energy. We measure the energy on the whole space by $\|\bu(t)\|_{L^2(\RR^n)}^2$.

\begin{theorem}[{Compactly supported solutions attaining the pressure bound}]\label{thm:main}
Let $n\ge3$, let $I\subset\RR$ be a nonempty open interval and let $\Omega\subset\RR^n$ be a nonempty open set.
Given any nonnegative $e\in C_c^\infty(I)$, extend it by zero outside $I$.
There exists a weak solution of \eqref{eq:NS} on $\RR\times\RR^n$ with
\[
 \bu\in C(\RR;L^2(\RR^n;\RR^n)),\qquad
 p\in C(\RR;L^1(\RR^n)),
\]
such that $\supp\bu\cup\supp p\Subset I\times\Omega$ and, for every $t\in\RR$,
\begin{equation}\label{eq:energy_target}
 \|\bu(t)\|_{L^2(\RR^n)}^2=e(t),\qquad p(t,\cdot)\le0\ \text{a.e.},\qquad
 \|p(t)\|_{L^1(\RR^n)}=\frac{e(t)}{n}.
\end{equation}
\end{theorem}

\begin{comparison}[{Compactly supported flows}]
Scheffer \cite[Theorem 1.1]{Scheffer1993} constructed a nontrivial Euler flow on the plane with compact support in space and time. Shnirelman \cite{Shnirelman1996,Shnirelman1997} constructed a flow on the two-dimensional torus with compact support in time. De Lellis and Sz\'ekelyhidi \cite[Theorem 4.1]{DeLellisSzekelyhidi2009} went further. Given a bounded space-time domain, they obtained a bounded Euler flow of unit speed almost everywhere inside the domain, with bounded pressure and with both velocity and pressure vanishing outside.

For the Navier-Stokes equations on $\TT^3$, choosing a nonnegative $e\in C_c^\infty((0,T))$ in Buckmaster and Vicol's theorem \cite[Theorem 1.2]{BuckmasterVicol2019} already gives a velocity with compact support in time and regularity $C([0,T];H^\beta(\TT^3))$ for some $\beta>0$. In $\RR^3$, Miao, Nie and Ye \cite[Theorem 1.2]{MiaoNieYe2026} realized two smooth positive energy profiles that agree on the first half of the time interval, starting from the same initial data. Their construction confines the Reynolds stress to a bounded region while allowing a nonlocal component of the velocity.

Theorem~\ref{thm:main} gives a viscous counterpart of the flows of Scheffer and Shnirelman. In every dimension $n\ge3$ we can confine both the velocity and the physical pressure to any prescribed space-time cylinder and realize any nonnegative smooth energy profile compactly supported in its time interval.
\end{comparison}

\begin{comparison}[{The minimum pressure norm}]
For the stationary equations in three dimensions, Zhao \cite[Theorems 1.2 and 1.3 and Corollary 1.5]{Zhao2026} constructed compactly supported solutions in any open ball $B$.
On any nonempty open set $\Omega\subset\RR^3$, Zhao also prescribed $\|\bu\|_{L^2(\Omega)}=E>0$ with $E^2/3\le\|p\|_{L^1(\Omega)}\le C_\Omega E^2$.

Let $(\bu,p)$ be a weak solution on $\RR\times\RR^n$ with the time continuity stated above. If a fixed compact set contains the spatial supports of both fields at all times, testing against affine vector fields gives
\[
 \int_{\RR^n}\bu(t)\otimes\bu(t)\dx
 =-\left(\int_{\RR^n}p(t)\dx\right)\Id .
\]
Taking the trace yields $\|p(t)\|_{L^1(\RR^n)}\ge\|\bu(t)\|_{L^2(\RR^n)}^2/n$, with equality precisely when $p(t,\cdot)\le0$ almost everywhere. See Proposition~\ref{prop:affine}.
Thus \eqref{eq:energy_target} realizes the minimum at each time. The profile $e$ may vanish at interior times and may have several disjoint intervals of positive energy.
\end{comparison}

\subsection{Outline and notation}\label{sub:notation}

\par\smallskip\noindent\textbf{Time slices in the plane.}\enspace\ignorespaces
Under the local bounds of Theorem~\ref{thm:closure}(i), Section~\ref{sec:rigidity} first proves local compactness of the velocities by a heat kernel argument.
In the plane we use the endpoint estimate for the symmetric gradient
\[
 \|\bv\|_{L^2(\RR^2)}\le C\|\sym\bv\|_{L^1(\RR^2)}
 \qquad\bigl(\bv\in C_c^\infty(\RR^2;\RR^2)\bigr).
\]

Suppose $p_j\in L^1_{\loc}(U)$. Combining this estimate with a weak-type bound in time for the heat equation, we control the sum of the $3/2$ powers of the $L^2$ norms of the velocity differences on many small balls at once. On the time slices selected in Proposition~\ref{prop:2d_slices}, a common subsequence and cutoff $\chi$ give
\[
 \begin{gathered}
 \chi(\bu_j(t)-\bu(t))\otimes(\bu_j(t)-\bu(t))\,\dd\bx\weakstar\A_t,\qquad
 \chi p_j(t)\,\dd\bx\weakstar P_t,\\
 \A_t=-P_t^{\mathrm{at}}\Id .
 \end{gathered}
\]
If \eqref{eq:2d_mixed_compact} fails, local uniform integrability of the pressures lets us choose a slice with $\A_t\ne\Zero$ but $P_t^{\mathrm{at}}=0$, a contradiction. With only a uniform $L^1(U_0)$ bound, the structure theorem of De Philippis and Rindler \cite{DePhilippisRindler2016} rules out a singular continuous part of $P_t$ once the atoms cancel. Since the subsequence may depend on $t$, we use \eqref{eq:kin_bound} and Fatou's lemma to estimate the auxiliary pressure of the limiting velocity directly.

\par\smallskip\noindent\textbf{Recovery in two dimensions.}\enspace\ignorespaces
Section~\ref{sec:2d_recovery} proves sufficiency in two dimensions. When $\Dtwo\bmu=0$, we use Saint-Venant compatibility and the area formula for monotone maps to construct a tensor-valued measure with the same divergence as the localized positive semidefinite defect.
Placing the localized data on the unit space-time torus, we obtain from Corollary~\ref{cor:lift}
\[
 \HH=\HH_t(\bx)\,\dd\bx\,\dd\nu(t),\qquad
 (\HH_t)_{t\in\TT}\in L^1(\TT,\dd\nu;L^s(\TT^2;\Sym^2))
 \quad(1<s<2).
\]
The time measure $\nu$ may have atoms.
We first mollify the stress in space, then choose a separate time scale for each difference of successive spatial mollifications. This lets us retain the original velocity up to a correction tending to zero in $L^2(U_0)$. Since this velocity is merely square integrable, we control its cross terms with the shear flows by shifting all the phases by a common parameter and averaging over that parameter.

If the pressures need only converge in distributions, we can start in any dimension by mollifying the velocity, flux and pressure together in the interior.

\par\smallskip\noindent\textbf{Viscous stress in a three-dimensional pipe.}\enspace\ignorespaces
Dimension first enters through the size of the viscous stress. Shrink the cross section of a fixed smooth pipe flow profile on $\TT^n$ to radius $r$, keeping its energy equal to one. Then
\[
 \|\bw_r\|_{L^2(\TT^n)}=1,\qquad
 \|2\sym\bw_r\|_{L^1(\TT^n)}\asymp r^{(n-3)/2}.
\]
In dimensions four and higher, shrinking the pipe suffices to make the stress tend to zero. In three dimensions we change the profile with the scale and add a divergence-free, trace-free symmetric correction to the viscous stress.

Let $\btau$ be a unit vector perpendicular to the pipe axis $\bnu$. For the logarithmic potential $G_\delta$ in Remark~\ref{rem:log_profile}, the Beltrami correction in \eqref{eq:dipole_cancel} replaces the Hessian by its trace. On the unit disk $B_1$ in $\bnu^\perp$,
\[
 \|\nabla^2G_\delta\,\btau\|_{L^1(B_1)}\asymp\log(1/\delta),\qquad
 \|\Delta G_\delta\|_{L^1(B_1)}=\frac{2\pi}{1+\delta^2} .
\]
The axial velocity is proportional to $\partial_{\btau}G_\delta$. As $\delta\downarrow0$,
\[
 \|\partial_{\btau} G_\delta\|_{L^2(B_1)}^2=\pi\log(1/\delta)+O(1),\qquad
 \frac{\|\Delta G_\delta\|_{L^1(B_1)}}{\|\partial_{\btau} G_\delta\|_{L^2(B_1)}}\longrightarrow0 .
\]

\par\smallskip\noindent\textbf{Localization and energy.}\enspace\ignorespaces
Cutting off a pipe flow spoils the momentum equation. We cut off the potentials $\bpsi,\Q$ instead and set
\[
 \bw=\Div\opL\bpsi,\qquad
 \Tens=\opB\Q+\opL(\Delta-\partial_t)\bpsi .
\]
For compactly supported potentials, Lemma~\ref{lem:potential} gives
\[
 (\partial_t-\Delta)\bw+\Div\Tens=\bzero,\qquad
 \Div\bw=0,\qquad \int_{\RR^n}\Tens(t,\bx)\dx=\Zero .
\]
Thus we can approximate a positive semidefinite stress in Proposition~\ref{prop:step} without changing the pressure. The pressure increments needed to remove the remaining error are summable in $L^1(U_0)$. To prescribe the energy we also add $(\rho_k\Id,-\rho_k)$ at step $k$, with $\rho_k\ge0$. This accounts for the entire increase $n\int_{\RR^n}\rho_k(t)\dx$ in the spatial integral of the trace and keeps the pressure nonincreasing from one step to the next.

\par\smallskip\noindent\textbf{Notation.}\enspace\ignorespaces
Write $B_r(\bx)$ for the open ball centered at $\bx$, $B_r=B_r(\bzero)$, and $\TT^n=\RR^n/\ZZ^n$ for the unit torus. A bar denotes spatial averaging. We use the convention
\[
 \Delta^{-1}\colon\DD'(\TT^n)\longrightarrow
 \{v\in\DD'(\TT^n):\overline v=0\},\qquad
 \Delta\Delta^{-1}f=f-\overline f .
\]
This operator acts componentwise on vectors and matrices.
We write
\[
 \begin{gathered}
 (\nabla\bv)_{ij}=\partial_jv_i,\qquad
 (\Div\Q)_i=\sum_j\partial_j Q_{ij},\qquad
 \sym\bv=\tfrac12(\nabla\bv+(\nabla\bv)^\top),\\
 \Q:\M=\sum_{i,j}Q_{ij}M_{ij},\qquad |\Q|=(\Q:\Q)^{1/2}.
 \end{gathered}
\]
In the plane, $\J(z_1,z_2)=(-z_2,z_1)$, $\nabla^\perp=\J\nabla$ and $\curl\bv=\partial_1v_2-\partial_2v_1$.
We use the Euclidean norm on vectors and the Frobenius norm on matrices and higher order tensors. We may omit the target space from a norm subscript when it is clear. We write
\[
 \|f\|_{C^m(D)}=\sum_{j=0}^m\sup_D|\mathrm D^j f|\qquad(m=1,2),
\]
where $\mathrm D$ denotes the full derivative, including time for functions of space and time. For a Banach space $X$, we equip the space $C_b(\RR;X)$ of bounded continuous functions with the supremum norm. Constants denoted by $C$ may change from line to line.

\section{Local compactness and two-dimensional rigidity}\label{sec:rigidity}

\subsection{Local compactness of velocities}\label{sub:heat}

Keeping the pressure in the source measure together with the convective flux lets us apply the heat kernel locally without choosing a pressure normalization. Integrability of its first spatial derivatives over finite time intervals gives compactness of the velocities in $L^1_{\loc}(U)$.

\begin{proof}[{Proof of Theorem~\ref{thm:closure}(i)}]
Let $n\ge2$. By the local bounds and a diagonal extraction we may assume that
\[
 \begin{aligned}
 \bu_j&\rightharpoonup\bu &&\text{in }L^2_{\loc}(U),\\
 \bu_j\otimes\bu_j&\weakstar\M &&\text{in }\MM_{\loc}(U;\Sym^n),\\
 p_j&\weakstar p &&\text{in }\MM_{\loc}(U).
 \end{aligned}
\]
The linear system \eqref{eq:NS_lin} passes to the limit. For every $\bxi\in\RR^n$ and every nonnegative $\varphi\in C_c^\infty(U)$, weak lower semicontinuity gives
\[
 \int_U\varphi\,|\bxi\cdot\bu|^2\dx\dt
 \le\liminf_j\int_U\varphi\,|\bxi\cdot\bu_j|^2\dx\dt
 =\int_U\varphi\,\bxi^\top\dd\M\,\bxi .
\]
Thus $\bmu\ge\Zero$.

Fix $U_0\Subset U$ and take $\chi\in C_c^\infty(U)$ equal to one near $\overline{U_0}$.
Write $\F_j=\bu_j\otimes\bu_j+p_j\Id$. Extending the localized terms by zero gives
\begin{equation}\label{eq:loc_heat}
 \begin{aligned}
 (\partial_t-\Delta)(\chi\bu_j)&=-\Div\G_j+\bg_j,\\
 \G_j&=\chi\F_j+2\bu_j\otimes\nabla\chi,\\
 \bg_j&=\F_j\nabla\chi+(\partial_t\chi+\Delta\chi)\bu_j .
 \end{aligned}
\end{equation}
The measures $\G_j,\bg_j$ have uniformly bounded total variation and are supported in $\supp\chi$.
Let $\Gamma$ be the forward heat kernel. Since $\chi\bu_j$ is compactly supported,
\[
 (\chi\bu_j)_i=-\sum_{k=1}^n\partial_k\Gamma*(\G_j)_{ik}
                 +\Gamma*(\bg_j)_i .
\]
Choose $T$ larger than the diameter of the time projection of $\supp\chi$. On $U_0$ these convolutions involve only
\[
 \begin{gathered}
 \ind_{(0,T)}\Gamma,\quad \ind_{(0,T)}\partial_k\Gamma
 \in L^1(\RR\times\RR^n),\\
 \|\Gamma(t)\|_{L^1(\RR^n)}=1,\qquad
 \|\nabla\Gamma(t)\|_{L^1(\RR^n)}=C_n t^{-1/2}\quad(t>0).
 \end{gathered}
\]
Let $\Lambda$ be one of these truncated kernels. Write $\lambda_j$ for the corresponding scalar component of the source measure and $\lambda$ for its weak-$*$ limit. Approximate $\Lambda$ in $L^1(\RR\times\RR^n)$ by $\Lambda_m\in C_c^\infty(\RR\times\RR^n)$.
For fixed $m$ the translates $\{\Lambda_m(t-\cdot,\bx-\cdot):(t,\bx)\in\overline{U_0}\}$ form a compact subset of $C_0(\RR\times\RR^n)$. Hence
\[
 \begin{aligned}
 \|\Lambda_m*(\lambda_j-\lambda)\|_{C(\overline{U_0})}
 &\longrightarrow 0\qquad(j\to\infty),\\
 \limsup_j\|\Lambda*(\lambda_j-\lambda)\|_{L^1(U_0)}
 &\le\|\Lambda-\Lambda_m\|_{L^1(\RR\times\RR^n)}
       \sup_j|\lambda_j-\lambda|(\RR\times\RR^n).
 \end{aligned}
\]
Let $m\to\infty$. We get $\bu_j\to\bu$ in $L^1(U_0)$ and, by interpolation, \eqref{eq:closure_conv}.
\end{proof}

\subsection{Differential potentials for symmetric stresses}\label{sub:geometry}

In the two-dimensional analysis of time slices we assume $p_j\in L^1_{\loc}(U)$. By incompressibility the total flux satisfies $\Dtwo\F_j=0$ at almost every time.
To estimate $\Delta^{-1}\Div\F_j$ under this constraint, we will use the symmetry of $\F_j$.
The same identities explain how we can change the three-dimensional viscous stress in Section~\ref{sec:higher_dim} while preserving its divergence.

\begin{proposition}[{The trace in two dimensions and transverse stresses in higher dimensions}]\label{prop:transverse}
Let $D$ be an open subset of $\RR^n$ or $\TT^n$. Define the second-order operator $\opB\colon\DD'(D;\Sym^n)\to\DD'(D;\Sym^n)$ by
\begin{equation}\label{eq:B}
 \opB\Q=\Delta\Q-2\sym(\Div\Q)+(\Dtwo\Q)\Id .
\end{equation}
Then $\Div\opB\Q=\bzero$.
Fix $\bxi\ne\bzero$ and set $\be=\bxi/|\bxi|$, $\PP_\perp=\Id-\be\otimes\be$.
With the convention $\partial_k\mapsto\ii\xi_k$, for every $\Q\in\Sym^n$ we have
\begin{equation}\label{eq:transverse}
 -|\bxi|^{-2}\widehat{\opB}(\bxi)\Q
 =\PP_\perp\Q\PP_\perp+(\be^\top\Q\be)\PP_\perp .
\end{equation}
The range of $\widehat{\opB}(\bxi)$ consists of all symmetric matrices $\Tens$ with $\Tens\be=\bzero$.
The right-hand side of \eqref{eq:transverse} equals $\Q$ whenever $\Q\be=\bzero$. Among these matrices, the trace-free ones form a space of dimension $(n+1)(n-2)/2$.
For any $\Q\in\DD'(D;\Sym^n)$,
\[
 \tr\opB\Q=\Delta\tr\Q+(n-2)\Dtwo\Q .
\]
For $n=2$,
\begin{equation}\label{eq:2d_alg_id}
 \opB\Q=(\Delta\tr\Q)\Id-\nabla^2\tr\Q .
\end{equation}
\end{proposition}

\begin{proof}
In a positively oriented orthonormal frame with first vector $\be$, the block form of \eqref{eq:B} is
\[
 \Q=\begin{pmatrix}q&\bv^\top\\ \bv&\Q_\perp\end{pmatrix},
 \qquad
 -|\bxi|^{-2}\widehat{\opB}(\bxi)\Q
 =\begin{pmatrix}0&\bzero^\top\\ \bzero&\Q_\perp+q\Id_{n-1}\end{pmatrix}.
\]
The lower right block is arbitrary. Its trace-free part has $\tfrac12 n(n-1)-1=\tfrac12(n+1)(n-2)$ degrees of freedom. In two dimensions the only entry of the block is $\tr\Q$, giving \eqref{eq:2d_alg_id}.
\end{proof}

In this frame the symbol condition $\bxi^\top\Q\bxi=0$ for the double divergence requires only $q=0$. For the divergence, $\Q\bxi=\bzero$ also requires $\bv=\bzero$.
In \eqref{eq:transverse_split} we decompose a smooth mean-zero periodic symmetric tensor with vanishing double divergence into a part generated by a first-order potential and a divergence-free, trace-free tensor.

In the plane, $f=\tr\Q$ in \eqref{eq:2d_alg_id} is the Airy stress function. With our convention for divergence, Airy's stress components \cite[p.~55, \S11]{Airy1863} form the matrix
\[
 \begin{pmatrix}
  \partial_{22}f&-\partial_{12}f\\
  -\partial_{12}f&\partial_{11}f
 \end{pmatrix}=(\Delta f)\Id-\nabla^2f .
\]
In three dimensions we take $\curl$ by rows and define
\[
 \inc\colon\DD'(D;\Sym^3)\longrightarrow\DD'(D;\Sym^3),\qquad
 \inc\Q=\curl\bigl((\curl\Q)^\top\bigr).
\]
In the same frame $\be\times$ acts on $\be^\perp$ by $\J$, and
\[
 \begin{gathered}
 -|\bxi|^{-2}\widehat{\inc}(\bxi)\Q
 =\begin{pmatrix}0&\bzero^\top\\\bzero&\J\Q_\perp\J^\top\end{pmatrix},\\
 \J\bigl(\Q_\perp-(q+\tr\Q_\perp)\Id_2\bigr)\J^\top
 =-\Q_\perp-q\Id_2 .
 \end{gathered}
\]
Comparison with \eqref{eq:transverse} gives
\begin{equation}\label{eq:beltrami}
 \opB\Q=-\inc\bigl(\Q-(\tr\Q)\Id\bigr).
\end{equation}
The representation of three-dimensional equilibrium stresses by six potentials goes back to Beltrami \cite{Beltrami1892}.
Here $\inc$ is the incompatibility operator in the elasticity complex \cite[(2)]{Eastwood2000}. For the planar scalar Airy potential and the three-dimensional symmetric tensor potential, compare \cite[(11.13) and (11.14)]{ArnoldFalkWinther}.

In any dimension, \eqref{eq:B} is a special case of the representation of stresses by fourth-order tensor potentials in Conti, M\"uller and Ortiz \cite[(3.75)--(3.77)]{ContiMullerOrtiz2018}, \cite[(3.23) and (3.24)]{ContiMullerOrtiz2020}.
For homogeneous constant-coefficient operators, the equivalence between constant rank and the existence of a differential potential was proved by Rai\textcommabelow{t}\u{a} \cite[Theorem 1]{Raita2019}.
We will use the specific coefficients in \eqref{eq:B} to cancel the highest derivatives after localization.

\subsection{Endpoint estimates}\label{sub:endpoint}

On $\TT^2$, if an integrable symmetric tensor $\Tens$ has vanishing double divergence, then $\J^\top(\Tens-\overline{\Tens})\J$ is a symmetric gradient. For the corresponding decomposition in $L^2(\Omega;\Sym^2)$ on a bounded simply connected planar Lipschitz domain $\Omega$ with connected boundary, see \cite[Lemma 2.8 and (2.32)]{ChenHuang}. Here we need an estimate for the vector potential of an $L^1$ tensor on $\TT^2$. The critical Sobolev exponent for the symmetric gradient in the plane is exactly two.

\begin{proposition}[{A potential representation in two dimensions}]\label{prop:2d_endpoint}
If $\Tens\in L^1(\TT^2;\Sym^2)$ and $\Dtwo\Tens=0$, the mean-zero vector field
\begin{equation}\label{eq:pot_v}
 \bv=-2\Delta^{-1}\Div\Tens+\nabla\Delta^{-1}\tr\Tens
\end{equation}
satisfies
\begin{equation}\label{eq:pot_rep}
 \Tens-\overline{\Tens}
 =(\Div\bv)\Id-\sym\bv=\J(\sym\bv)\J^\top .
\end{equation}
For an absolute constant $C$,
\begin{equation}\label{eq:2d_l2_l1}
 2\|\Delta^{-1}\Div\Tens\|_{L^2(\TT^2)}
 \le\|\bv\|_{L^2(\TT^2)}
 \le C\|\Tens-\overline{\Tens}\|_{L^1(\TT^2)} .
\end{equation}
\end{proposition}

\begin{proof}
Suppose first that $\Tens$ is smooth. By \eqref{eq:pot_v}, $\Div\bv=\tr(\Tens-\overline{\Tens})$.
Applying \eqref{eq:B} and \eqref{eq:2d_alg_id} to $\Tens$ gives
\[
 \Delta\Tens=(\Delta\tr\Tens)\Id-\sym(\Delta\bv).
\]
Removing the constant mode gives \eqref{eq:pot_rep}.
The first inequality in \eqref{eq:2d_l2_l1} follows from the $L^2(\TT^2)$ orthogonality of the divergence-free field and the gradient in \eqref{eq:pot_v}.

The second inequality uses the Korn-Sobolev estimate of Strauss \cite{Strauss1973}.
Van Schaftingen \cite[Theorem 1.3 and Proposition 6.4]{VanSchaftingen2013} placed this estimate in the theory of elliptic canceling operators. For the stronger Lorentz estimates and proofs by integration along finitely many directions, see \cite{SpectorVS}.
Taking $n=2$ in \cite[(1.2)]{VanSchaftingen2013} gives, for every $\bz\in C_c^\infty(\RR^2;\RR^2)$,
\begin{equation}\label{eq:l1_korn}
 \|\bz\|_{L^2(\RR^2)}\le C\|\sym\bz\|_{L^1(\RR^2)}.
\end{equation}
Take $\eta\in C_c^\infty(\RR^2)$ equal to one on the unit square and extend $\bv$ periodically. By \eqref{eq:l1_korn} and \eqref{eq:pot_rep},
\[
 \begin{aligned}
 \|\bv\|_{L^2(\TT^2)}
 &\le C\|\sym(\eta\bv)\|_{L^1(\RR^2)}\\
 &\le C_\eta\bigl(\|\sym\bv\|_{L^1(\TT^2)}+\|\bv\|_{L^1(\TT^2)}\bigr)\\
 &=C_\eta\bigl(\|\Tens-\overline{\Tens}\|_{L^1(\TT^2)}
            +\|\bv\|_{L^1(\TT^2)}\bigr).
 \end{aligned}
\]
We record the kernel bounds in higher dimensions as well for use in Lemma~\ref{lem:single}. For $n\ge2$, let $G$ be the mean-zero Green function on $\TT^n$, normalized by $\Delta G=\delta_{\bzero}-1$. With exponent $n-2$ and the notation of \cite[(1.2) and (3.1)]{ChodronRosenzweigSerfaty},
\[
 -\Delta g=c_{n,n-2}(\delta_{\bzero}-1),\qquad
 G=-g/c_{n,n-2},\qquad c_{2,0}=2\pi .
\]
Near the origin $G$ differs from the Euclidean fundamental solution by a smooth function. In particular,
\[
 G,\nabla G\in L^1(\TT^n),\qquad
 G,\nabla G\in L^s(\TT^2)\quad(n=2,\ 1\le s<2).
\]
Thus both kernels in \eqref{eq:pot_v} are integrable and $\|\bv\|_{L^1(\TT^2)}\le C\|\Tens-\overline{\Tens}\|_{L^1(\TT^2)}$.
For general $\Tens$, periodic mollification preserves the double divergence constraint. Applying the estimate to differences of mollifications gives convergence in $L^2(\TT^2)$.
\end{proof}

\begin{remark}[{The transverse profile of a three-dimensional pipe flow}]\label{rem:log_profile}
For the three-dimensional pipe flow in Section~\ref{sub:pipes}, we adapt the logarithmic dipole of Zhao \cite[Lemma 4.1 and Proposition 5.2]{Zhao2026}. We cut off the planar logarithmic potential before taking a directional derivative.

Choose a radial cutoff $\chi\in C_c^\infty(B_2)$ equal to one on $B_1$. For $0<\delta<1/2$ set
\[
 G_\delta(\by)=\chi(\by)\log\sqrt{|\by|^2+\delta^2} .
\]
In $B_1$,
\[
 \nabla G_\delta=\frac{\by}{|\by|^2+\delta^2},\qquad
 \Delta G_\delta=\frac{2\delta^2}{(|\by|^2+\delta^2)^2}.
\]
All derivatives are uniformly bounded on the outer annulus. Since $|\nabla G_\delta|\le1/|\by|$ on the inner disk and $\int_{B_1}\Delta G_\delta\dy\le2\pi$, for every unit vector $\btau$ and $1\le s<2$,
\begin{equation}\label{eq:log_profile}
 \begin{gathered}
 \|\Delta G_\delta\|_{L^1(\RR^2)}+\|\nabla G_\delta\|_{L^s(\RR^2)}\le C_s,\\
 \|\partial_{\btau}G_\delta\|_{L^2(\RR^2)}^2
 =\pi\int_0^1\frac{r^3}{(r^2+\delta^2)^2}\,\dd r+O(1)
  =\pi\log(1/\delta)+O(1).
 \end{gathered}
\end{equation}
\end{remark}

When we rescale a small ball to a fixed domain, the diffusivity $\nu$ depends on the radius. Let $\Tens\in L^1(\RR\times\TT^2;\Sym^2)$ satisfy $\Dtwo\Tens=0$. Proposition~\ref{prop:2d_endpoint} gives
\[
 \bw=\Delta^{-1}\Div\Tens,\qquad
 \|\bw\|_{L^1(\RR;L^2(\TT^2))}\le C\|\Tens\|_{L^1(\RR\times\TT^2)} .
\]
In solving the heat equation with source $-\nu\Div\Tens=-\nu\Delta\bw$, the operator norm $\|\nu\Delta\mathrm e^{\nu t\Delta}\|_{L^2(\TT^2)\to L^2(\TT^2)}$ is nonintegrable near $t=0$. A weak-type estimate in time, uniform in $\nu$, will suffice.

\begin{lemma}[{A weak-type estimate in time for the heat equation}]\label{lem:weak11_heat}
Let $\nu>0$. For $\bw\in C_c^\infty(\RR\times\TT^2;\RR^2)$ set
\begin{equation}\label{eq:duhamel}
 \bz(t)=-\int_{-\infty}^t
       \nu\Delta\mathrm e^{\nu(t-\tau)\Delta}\bw(\tau)\,\dd\tau .
\end{equation}
Then $\bz(t)$ vanishes before the time support of $\bw$ and
\[
 (\partial_t-\nu\Delta)\bz=-\nu\Delta\bw,\qquad
 \|\bz\|_{L^2(\RR\times\TT^2)}\le\|\bw\|_{L^2(\RR\times\TT^2)} .
\]
The map $\bw\mapsto\bz$ extends to a bounded operator
\[
 L^1(\RR;L^2(\TT^2;\RR^2))\longrightarrow L^{1,\infty}(\RR;L^2(\TT^2;\RR^2)).
\]
More precisely, for every $\ell>0$,
\begin{equation}\label{eq:weak11}
 \big|\{t\in\RR:\|\bz(t)\|_{L^2(\TT^2)}>\ell\}\big|
 \le\frac C\ell\int_\RR\|\bw(t)\|_{L^2(\TT^2)}\dt .
\end{equation}
The constant $C$ is independent of $\nu$. Formula \eqref{eq:duhamel} still holds for each spatial Fourier mode of the extension.
\end{lemma}

\begin{proof}
The constant mode vanishes. On each spatial mode $\bk\ne\bzero$, \eqref{eq:duhamel} is convolution in time with the probability density $\ind_{\{s>0\}}\lambda\mathrm e^{-\lambda s}$, where $\lambda=4\pi^2\nu|\bk|^2$. Young's inequality in time and Plancherel's theorem in space give the $L^2(\RR\times\TT^2)$ bound.

The heat operator acts componentwise. The time kernel vanishes for $s<0$, and for $s>0$,
\[
 \|(\nu\Delta)^j\mathrm e^{\nu s\Delta}\|_{L^2(\TT^2)\to L^2(\TT^2)}
 \le\sup_{\lambda\ge0}\lambda^j\mathrm e^{-\lambda s}
 =\left(\frac j{\mathrm e s}\right)^j\qquad(j=1,2).
\]
For $\tau\ne0$, both the kernel and its translate vanish when $s<-2|\tau|$. For $s>2|\tau|$ we have $s-\theta\tau\ge s/2$ for $0\le\theta\le1$, so
\[
 \begin{aligned}
 &\int_{2|\tau|}^\infty
 \|\nu\Delta\mathrm e^{\nu(s-\tau)\Delta}-\nu\Delta\mathrm e^{\nu s\Delta}\|_{L^2(\TT^2)\to L^2(\TT^2)}\,\dd s\\
 \le{}&|\tau|\int_{2|\tau|}^\infty\int_0^1
 \|(\nu\Delta)^2\mathrm e^{\nu(s-\theta\tau)\Delta}\|_{L^2(\TT^2)\to L^2(\TT^2)}\,\dd\theta\,\dd s\\
 \le{}&\frac{16|\tau|}{\mathrm e^2}\int_{2|\tau|}^{\infty}s^{-2}\,\dd s
 =\frac{8}{\mathrm e^2}.
 \end{aligned}
\]

This is the H\"ormander condition in time. The operator-valued convolution theorem of Benedek, Calder\'on and Panzone \cite[pp.~357--358, Theorem 2]{BenedekCalderonPanzone} assumes integrability of the kernel on compact sets. We use Blasco's version, which requires a kernel representation only off the diagonal.
In \cite[pp.~45--46, Definition 2.1 and Proposition 2.1(ii)]{Blasco}, take the initial exponent $2$, both input and output spaces $L^2(\TT^2;\RR^2)$, and the bilinear map given by evaluation of an operator on a vector.
The kernel is continuous in operator norm off the time diagonal. If $\bw\in L^1(\RR;L^2(\TT^2))\cap L^2(\RR\times\TT^2)$ and $d=\dist(t,\supp_t\bw)>0$, then
\[
 \int_{-\infty}^t
 \|\nu\Delta\mathrm e^{\nu(t-\tau)\Delta}\bw(\tau)\|_{L^2(\TT^2)}\,\dd\tau
 \le\frac{\|\bw\|_{L^1(\RR;L^2(\TT^2))}}{\mathrm e\,d}.
\]
Outside the time support of $\bw$, the integral in \eqref{eq:duhamel} and the $L^2$ solution have the same spatial Fourier coefficients and hence agree almost everywhere. Blasco's theorem gives \eqref{eq:weak11} uniformly in $\nu$.

By density, \eqref{eq:weak11} gives a unique extension to $L^1(\RR;L^2(\TT^2))$. Each nonzero mode is given by a contraction on $L^1(\RR)$, so we can pass to the limit in each Fourier coefficient. Thus \eqref{eq:duhamel} holds mode by mode on a common set of full measure in time.
\end{proof}

\subsection{Energy concentration and pressure on time slices}\label{sub:slices}

In two dimensions we want to locate the energy of the velocity difference at a single time.
A space-time energy bound lets us select slices of bounded energy. It tells us little about how this energy is distributed among small balls.

Let $m_i$ be the integral of the squared velocity difference on the $i$th ball. For $\eta>0$,
\[
 \sum_{\{i:m_i<\eta\}}m_i\le\eta^{1/4}\sum_i m_i^{3/4},\qquad
 \#\{i:m_i\ge\eta\}\le\eta^{-3/4}\sum_i m_i^{3/4}.
\]
We seek a bound on $\sum_i m_i^{3/4}$ independent of the radius. We use the exponent $3/2$ on the $L^2(B_r(\bx_i))$ norms for two reasons. An exponent below two makes the total contribution of the small masses tend to zero with $\eta$. An exponent above one lets us sum the weak-type estimates in time over the balls.

To use periodic operators we first fit the cylinder of interest and a slightly larger neighborhood inside the unit space-time cube. The two-dimensional parabolic scaling is
\begin{equation}\label{eq:rescale}
 \begin{aligned}
 \Phi_\lambda(t,\bx)&=(t_0+\lambda^2t,\bx_0+\lambda\bx),\qquad\lambda>0,\\
 \bu_\lambda&=\lambda\bu\circ \Phi_\lambda,\qquad
 \M_\lambda(E)=\lambda^{-2}\M(\Phi_\lambda E),\\
 \langle p_\lambda,\varphi\rangle
 &=\lambda^{-2}\langle p,\varphi\circ \Phi_\lambda^{-1}\rangle .
 \end{aligned}
\end{equation}
Since $\det D\Phi_\lambda=\lambda^4$, the defect transforms by the same rule as the flux. When the pressure has a density, the inverse transformation is
\[
 \begin{gathered}
 (t,\bx)=\Phi_\lambda^{-1}(s,\by)
 =\left(\frac{s-t_0}{\lambda^2},\frac{\by-\bx_0}{\lambda}\right),\\
 \bu(s,\by)=\lambda^{-1}\bu_\lambda(t,\bx),\qquad
 p(s,\by)=\lambda^{-2}p_\lambda(t,\bx) .
 \end{gathered}
\]
A fixed change of variables preserves \eqref{eq:NS_lin}, positivity of the defect and the modes of convergence in Theorem~\ref{thm:2d_class}.

Define the periodic pressure operator $\opP\colon\DD'(\TT^2;\Sym^2)\to\DD'(\TT^2)$ by
\begin{equation}\label{eq:pressure_op}
 \opP\Q=\Delta^{-1}\Dtwo\Q,\qquad
 \overline{\opP\Q}=0 .
\end{equation}
On space-time distributions $\opP$ acts only in the spatial variables. We have $\Dtwo(\Q-(\opP\Q)\Id)=0$. In particular, periodic solutions of \eqref{eq:NS_lin} satisfy $p-\overline p=-\opP\M$.

\begin{proposition}[{Energy bounds on small balls and cancellation of atoms}]\label{prop:2d_slices}
Let $(\bu_j,p_j)$ be weak solutions on an open set $U\subset\RR\times\RR^2$ with $p_j\in L^1_{\loc}(U)$ and
\[
 \bu_j\to\bu\quad\text{in }L^1_{\loc}(U),\qquad
 \sup_j\int_K(|\bu_j|^2+|p_j|)\dx\dt<\infty\quad(K\Subset U).
\]
Choose open intervals $I,J$ and open spatial sets $\Omega,V,W$ such that
\begin{equation}\label{eq:inner}
 \Omega\Subset V\Subset W\Subset(0,1)^2,\qquad
 I\Subset J,\qquad J\times W\Subset U .
\end{equation}
Write
\[
 \F_j=\bu_j\otimes\bu_j+p_j\Id,\qquad
 e_j(t)=\int_W(|\bu_j(t)|^2+|p_j(t)|)\dx .
\]
After passing to a subsequence, still denoted by $(\bu_j,p_j)$, we can choose a set $I_0\subset I$ of full measure such that for every $t\in I_0$
\[
 \begin{gathered}
 \bu_j(t)\to\bu(t)\ \text{in }L^1(W),\qquad \bu(t)\in L^2(W),\\
 e_j(t)<\infty,\qquad \Dtwo\F_j(t)=0\ \text{in }\DD'(W)
 \quad\text{for each }j.
 \end{gathered}
\]
For $0<3r<\dist(\overline V,\partial W)$, cover $\overline V$ by finitely many balls $B_r(\bx_i)$ centered in $\overline V$ so that the balls $B_{3r}(\bx_i)$ have bounded overlap uniformly in $r$. Set
\begin{equation}\label{eq:concentration}
 X_{j,r}(t)=\left(\sum_i
 \|(\bu_j-\bu)(t)\|_{L^2(B_r(\bx_i))}^{3/2}\right)^{2/3}.
\end{equation}
For every $\ell>0$,
\begin{equation}\label{eq:multiball_tail}
 \limsup_{j\to\infty}|\{t\in I:X_{j,r}(t)>\ell\}|
 \le \frac{C}{\ell}\sup_m\|\F_m\|_{L^1(J\times W)} ,
\end{equation}
where $C$ depends only on the overlap bound. There are radii $r_j\downarrow0$ such that this estimate still holds for $X_j=X_{j,r_j}$ and
\begin{equation}\label{eq:moment}
 \sup_j\int_I\sqrt{X_j(t)}\dt<\infty .
\end{equation}

Fix $\chi\in C_c^\infty(V)$, $0\le\chi\le1$, equal to one near $\overline\Omega$.
For any $t\in I_0$ and any subsequence $\{j_k\}$ with $\sup_k(e_{j_k}(t)+X_{j_k}(t))<\infty$, a further subsequence satisfies, on~$\TT^2$,
\begin{equation}\label{eq:slice_limits}
 \begin{gathered}
 \chi(\bu_{j_k}(t)-\bu(t))\otimes(\bu_{j_k}(t)-\bu(t))\,\dd\bx\weakstar\A_t,\\
 \chi p_{j_k}(t)\,\dd\bx\weakstar P_t,\\
 \opP(\chi\F_{j_k}(t))\rightharpoonup q_t
       \quad\text{in }L^{3/2}(\TT^2).
 \end{gathered}
\end{equation}
Here $\A_t$ is a purely atomic positive semidefinite matrix-valued measure, $P_t$ is a finite signed measure, and
$\|q_t\|_{L^{3/2}(\TT^2)}\le C_\chi\liminf_k e_{j_k}(t)$, with the lower limit taken along the original $\{j_k\}$.
These limits satisfy
\begin{equation}\label{eq:slice_torus_id}
 \Dtwo\bigl(\chi\bu(t)\otimes\bu(t)\,\dd\bx+\A_t+
 (P_t-q_t\,\dd\bx)\Id\bigr)=0,
\end{equation}
and for each $\bx_0\in\TT^2$,
\begin{equation}\label{eq:atomic_cancel}
 \A_t(\{\bx_0\})+P_t(\{\bx_0\})\Id=\Zero .
\end{equation}
\end{proposition}

On the slices and subsequences selected in the proposition, the two velocity components carry equal energy at each point of concentration. Since $\A_t$ is purely atomic, \eqref{eq:atomic_cancel} gives
\[
 \A_t=-P_t^{\mathrm{at}}\Id,\qquad
 \tr\A_t=-2P_t^{\mathrm{at}} .
\]
The subsequence chosen at a fixed time may depend on $t$. The measure $\A_t$ describes concentration along that subsequence at that time.
The space-time defect $\bmu$ may also arise from time sets of vanishing length, so in general $\A_t$ cannot be identified with a disintegration of $\bmu$ in time.

\begin{proof}
By the convergence in $L^1(J\times W)$ and the uniform integral bound on the total flux, we can pass to a subsequence such that $\bu_j(t)\to\bu(t)$ in $L^1(W)$ for almost every $t\in J$ and $\F_j\,\dd\bx\dt$ converges weakly-$*$ in $\MM(J\times W;\Sym^2)$. Testing the momentum equation with $\phi(t)\nabla\varphi(\bx)$ and using a countable dense family of spatial tests yields
\[
 \Dtwo\F_j(t)=0\quad\text{in }\DD'(W)
 \qquad\text{for a.e. }t\in J\text{ and every }j .
\]
This gives $I_0$. The centers of the covering balls can be taken to form a maximal $r$-separated subset of $\overline V$.

\par\smallskip\noindent\textbf{Summing weak-type estimates in time.}\enspace\ignorespaces
If a finite family of nonnegative measurable functions $y_i$ on $I$ satisfies $|\{t\in I:y_i(t)>\tau\}|\le c_i/\tau$ for every $\tau>0$, then for $\ell>0$,
\begin{equation}\label{eq:layer_cake}
 \begin{aligned}
&\left|\left\{t\in I:\left(\sum_i y_i(t)^{3/2}\right)^{2/3}>\ell\right\}\right|\\
 \le{}&\ell^{-3/2}\sum_i\int_I\min(y_i(t),\ell)^{3/2}\dt\\
 ={}&\ell^{-3/2}\sum_i\int_0^\ell\tfrac32\tau^{1/2}
          |\{t\in I:y_i(t)>\tau\}|\,\dd\tau
 \le\frac3\ell\sum_i c_i .
 \end{aligned}
\end{equation}

\par\smallskip\noindent\textbf{A spatial estimate on a fixed ball.}\enspace\ignorespaces
Cutting off $\F_j$ before taking a potential brings in negative powers of the radius from the derivatives of the cutoff.
We rescale all balls to the same reference ball and remove the double divergence created by the cutoff there.
Let $\theta\in C^\infty(\TT^2)$ and let $\F$ be a symmetric tensor-valued measure with $\Dtwo\F=0$ in a neighborhood of $\supp\theta$. Then
\begin{equation}\label{eq:cutoff_div2}
 \Dtwo(\theta\F)=2\Div(\F\nabla\theta)-\F:\nabla^2\theta .
\end{equation}
Since $G,\nabla G\in L^{3/2}(\TT^2)$,
\begin{equation}\label{eq:ql_l32}
 \begin{aligned}
 \|\opP(\theta\F)\|_{L^{3/2}(\TT^2)}
 &=\left\|2\sum_i\partial_iG*(\F\nabla\theta)_i-G*(\F:\nabla^2\theta)\right\|_{L^{3/2}(\TT^2)}\\
 &\le C_\theta|\F|(\supp\theta) .
 \end{aligned}
\end{equation}

In $(-1/2,1/2)^2$ fix $\Theta\in C_c^\infty(B_{3/8})$, $0\le\Theta\le1$, equal to one near $\overline{B_{1/8}}$.
Given $\F\in L^1(B_{3/8};\Sym^2)$ with $\Dtwo\F=0$, put $q=\opP(\Theta\F)$.
Since $\Dtwo(\Theta\F-q\Id)=0$, \eqref{eq:2d_l2_l1} and Young's inequality with $\nabla G\in L^{6/5}(\TT^2)$ give
\[
 \begin{aligned}
 \|\Delta^{-1}\Div(\Theta\F)\|_{L^2(\TT^2)}
 &\le C\|\Theta\F-q\Id\|_{L^1(\TT^2)}+\|\nabla\Delta^{-1}q\|_{L^2(\TT^2)}\\
 &\le C(\|\Theta\F\|_{L^1(\TT^2)}+\|q\|_{L^{3/2}(\TT^2)})
 \le C\|\F\|_{L^1(B_{3/8})}.
 \end{aligned}
\]

\par\smallskip\noindent\textbf{The heat equation on small balls.}\enspace\ignorespaces
To compare all balls at the same time, we rescale space alone. For $h=8r$ set
\[
 \bx=\bx_i+h\by,\qquad
 \bu_{j,i}(t,\by)=\bu_j(t,\bx_i+h\by),\qquad
 \F_{j,i}(t,\by)=\F_j(t,\bx_i+h\by).
\]
Then $B_{3r}(\bx_i)$ corresponds to $B_{3/8}$ and
\[
 (\partial_t-h^{-2}\Delta_{\by})\bu_{j,i}=-h^{-1}\Div_{\by}\F_{j,i} .
\]
Take $\phi\in C_c^\infty(J)$ with $0\le\phi\le1$ and $\phi=1$ near $\overline I$. Put $\psi(t,\by)=\phi(t)\Theta(\by)$.
Extend products involving $\psi$ or its derivatives by zero from $J\times B_{3/8}$ to $\RR\times\TT^2$ and set
\[
 \bw_{j,i}=h\Delta_{\by}^{-1}\Div_{\by}(\psi\F_{j,i}),\qquad
 -h^{-2}\Delta_{\by}\bw_{j,i}=-h^{-1}\Div_{\by}(\psi\F_{j,i}).
\]
The estimate on the reference ball gives
\begin{equation}\label{eq:unif_overlap}
 \begin{aligned}
 h\|\bw_{j,i}\|_{L^1(J;L^2(\TT^2))}
 &\le Ch^2\|\F_{j,i}\|_{L^1(J\times B_{3/8})}
 = C\|\F_j\|_{L^1(J\times B_{3r}(\bx_i))},\\
 \sum_i h\|\bw_{j,i}\|_{L^1(J;L^2(\TT^2))}
 &\le C\|\F_j\|_{L^1(J\times W)} .
 \end{aligned}
\end{equation}

With spatial derivatives in $\by$, \eqref{eq:loc_heat} gives
\begin{equation}\label{eq:loc_t2_heat}
 \begin{gathered}
 (\partial_t-h^{-2}\Delta)(\psi\bu_{j,i})
 =-h^{-2}\Delta\bw_{j,i}+\bg_{j,i},\\
 \bg_{j,i}
 =h^{-1}\F_{j,i}\nabla\psi+(\partial_t\psi+h^{-2}\Delta\psi)\bu_{j,i}
                   -2h^{-2}\Div(\bu_{j,i}\otimes\nabla\psi).
 \end{gathered}
\end{equation}
Let $\bz_{j,i}$ be the image of $\bw_{j,i}$ under the extension in Lemma~\ref{lem:weak11_heat} with $\nu=h^{-2}$. Almost everywhere on $I\times\TT^2$,
\[
 \psi\bu_{j,i}=\bz_{j,i}+\bv_{j,i},\qquad
 \bv_{j,i}(t)=\int_{-\infty}^t
      \mathrm e^{h^{-2}(t-\tau)\Delta}\bg_{j,i}(\tau)\,\dd\tau .
\]
All terms vanish before $J$. Solving \eqref{eq:loc_t2_heat} mode by mode gives the identity. The zero mode yields $\overline{\bz_{j,i}}=\bzero$ and $\overline{\bv_{j,i}}=\overline{\psi\bu_{j,i}}$.
The periodic heat kernel and its first spatial derivatives are integrable on finite time intervals. Thus $\bv_{j,i}(t)\in L^1(\TT^2)$ for almost every $t$, while Lemma~\ref{lem:weak11_heat} gives $\bz_{j,i}(t)\in L^2(\TT^2)$. Fourier uniqueness applies on the set of full measure where the identities hold for all modes.

\par\smallskip\noindent\textbf{First fix the radius, then let it tend to zero.}\enspace\ignorespaces
A direct estimate of $\bg_{j,i}$ would lose the cancellation of scale factors in \eqref{eq:unif_overlap}. We use the fact that $\psi=1$ near $\overline{I\times B_{1/8}}$.
Let $\Gamma_h$ be the heat kernel of $\partial_t-h^{-2}\Delta$ on $\TT^2$, extended by zero to negative times. For $(t,\by)\in\overline{I\times B_{1/8}}$, \eqref{eq:loc_t2_heat} gives
\[
 \begin{aligned}
 \bv_{j,i}(t,\by)
 &=h^{-1}\int_{J\times B_{3/8}}
 \Gamma_h(t-\tau,\by-\bxi)\F_{j,i}\nabla_{\bxi}\psi\,\dd\bxi\,\dd\tau\\
 &{}+\int_{J\times B_{3/8}}
 \Gamma_h(t-\tau,\by-\bxi)(\partial_\tau\psi+h^{-2}\Delta_{\bxi}\psi)\bu_{j,i}\,\dd\bxi\,\dd\tau\\
 &{}+2h^{-2}\int_{J\times B_{3/8}}
 \bigl(\nabla_{\bxi}[\Gamma_h(t-\tau,\by-\bxi)]\cdot\nabla_{\bxi}\psi\bigr)
 \bu_{j,i}\,\dd\bxi\,\dd\tau .
 \end{aligned}
\]
The coefficients of $\F_{j,i}$ and $\bu_{j,i}$ are smooth and compactly supported in $J\times B_{3/8}$. Thus $\bv_{j,i}$ converges pointwise along the subsequence chosen at the start of the proof. Moreover,
\[
 \|\bv_{j,i}\|_{C^1(\overline{I\times B_{1/8}})}
 \le C_r\bigl(\|\F_{j,i}\|_{L^1(J\times B_{3/8})}
                 +\|\bu_{j,i}\|_{L^1(J\times B_{3/8})}\bigr)
 \le C'_r .
\]
The convergence is uniform. Since there are finitely many balls at fixed $r$,
\[
 \epsilon_{j,r}=\sup_{k\ge j}h
 \left(\sum_i\|\bv_{j,i}-\bv_{k,i}\|_{C(\overline I;L^2(B_{1/8}))}^{3/2}
 \right)^{2/3}\longrightarrow0 .
\]

Write $X_{j,k,r}$ for the expression in \eqref{eq:concentration} with $\bu_j-\bu_k$ in place of $\bu_j-\bu$. For $k\ge j$ and almost every $t\in I$,
\[
 \begin{aligned}
 \|(\bu_j-\bu_k)(t)\|_{L^2(B_r(\bx_i))}
 &=h\|(\bu_{j,i}-\bu_{k,i})(t)\|_{L^2(B_{1/8})},\\
 X_{j,k,r}(t)
 &\le\epsilon_{j,r}+h\left(\sum_i
 \|(\bz_{j,i}-\bz_{k,i})(t)\|_{L^2(\TT^2)}^{3/2}\right)^{2/3}.
 \end{aligned}
\]
By \eqref{eq:layer_cake}, \eqref{eq:weak11} and \eqref{eq:unif_overlap}, for every $\ell>0$,
\[
 \begin{aligned}
 |\{t\in I:X_{j,k,r}(t)>\epsilon_{j,r}+\ell\}|
 &\le\frac{C}{\ell}\sum_i h\|\bw_{j,i}-\bw_{k,i}\|_{L^1(J;L^2(\TT^2))}\\
 &\le\frac{C_0}{\ell},\qquad
 C_0=C_1\sup_m\|\F_m\|_{L^1(J\times W)} .
 \end{aligned}
\]
Fix $j$. On $I_0$, convergence of $\bu_k(t)$ to $\bu(t)$ in $L^1(W)$ and lower semicontinuity of each $L^2(B_r(\bx_i))$ norm give $X_{j,r}\le\liminf_k X_{j,k,r}$. Hence
\[
 \begin{aligned}
 |\{t\in I:X_{j,r}(t)>\epsilon_{j,r}+\ell\}|
 &\le\liminf_k|\{t\in I:X_{j,k,r}(t)>\epsilon_{j,r}+\ell\}|
 \le C_0/\ell .
 \end{aligned}
\]
Consequently, for $L>\epsilon_{j,r}$,
\[
 \begin{aligned}
 |\{t\in I:X_{j,r}(t)>L\}|&\le\frac{C_0}{L-\epsilon_{j,r}},\\
 \int_I\sqrt{X_{j,r}(t)}\dt
 &\le |I|\sqrt{\epsilon_{j,r}}+\int_I\sqrt{(X_{j,r}(t)-\epsilon_{j,r})_+}\dt\\
 &\le |I|\sqrt{\epsilon_{j,r}}+
 \int_0^\infty\min\{|I|,C_0/\tau^2\}\,\dd\tau =|I|\sqrt{\epsilon_{j,r}}+2\sqrt{C_0|I|}.
 \end{aligned}
\]
For fixed $L>0$, letting $j\to\infty$ gives \eqref{eq:multiball_tail}.
Choose $s_m\downarrow0$ and strictly increasing integers $J_m$ such that $\epsilon_{j,s_m}\le1/m$ for $j\ge J_m$. Set $r_j=s_m$ for $J_m\le j<J_{m+1}$ and $r_j=s_1$ for $j<J_1$. Since $\epsilon_{j,r_j}\to0$, the two bounds give \eqref{eq:multiball_tail} and \eqref{eq:moment} for $X_j$.

\par\smallskip\noindent\textbf{Atoms on a time slice.}\enspace\ignorespaces
Fix $t$ and the subsequence in the statement. Pass first to a subsequence along which $e_{j_k}(t)$ tends to its lower limit.
Convergence in $L^1(W)$ and boundedness in $L^2(W)$ imply $\bu_{j_k}(t)\rightharpoonup\bu(t)$ in $L^2(W)$.
Weak-$*$ compactness of measures and \eqref{eq:ql_l32} with cutoff $\chi$ give a further subsequence with the three limits $\A_t,P_t,q_t$ and the asserted bound.
The cross terms vanish by weak convergence, so
\[
 \chi\bu_{j_k}(t)\otimes\bu_{j_k}(t)\,\dd\bx
 \weakstar \chi\bu(t)\otimes\bu(t)\,\dd\bx+\A_t .
\]
Passing to the limit in $\Dtwo(\chi\F_{j_k}(t)-\opP(\chi\F_{j_k}(t))\Id)=0$ gives \eqref{eq:slice_torus_id}.

Partition $V$ into disjoint Borel sets $E_{k,i}\subset B_{r_{j_k}}(\bx_{k,i})$. Then
\[
 m_{k,i}=\int_{E_{k,i}}\chi|\bu_{j_k}(t)-\bu(t)|^2\dx,\qquad
 \sum_i m_{k,i}^{3/4}\le X_{j_k}(t)^{3/2}\le C_t .
\]
Since $r_{j_k}\to0$ and the total mass is bounded,
\[
 \begin{gathered}
 \sum_i m_{k,i}\delta_{\bx_{k,i}}\weakstar\tr\A_t,\\
 \sum_{m_{k,i}<\eta}m_{k,i}\le C_t\eta^{1/4},\qquad
 \#\{i:m_{k,i}\ge\eta\}\le C_t\eta^{-3/4}.
 \end{gathered}
\]
For fixed $\eta>0$ the sum of the terms of mass at least $\eta$ converges along a subsequence to a measure supported on finitely many points. The nonatomic part of $\tr\A_t$ thus has mass at most $C_t\eta^{1/4}$.
Letting $\eta\downarrow0$ and using $\A_t\ge\Zero$ proves that $\A_t$ is purely atomic.

Finally, test \eqref{eq:slice_torus_id} with $r^2\varphi((\bx-\bx_0)/r)$, where $\varphi\in C_c^\infty(B_1)$, $0<r<1/4$, and the difference $\bx-\bx_0$ is taken in local coordinates.
The Hessian is uniformly bounded, equals $\nabla^2\varphi(\bzero)$ at $\bx_0$, and tends to zero everywhere else.
Dominated convergence gives
\[
 \bigl(\A_t(\{\bx_0\})+P_t(\{\bx_0\})\Id\bigr):\nabla^2\varphi(\bzero)=0 .
\]
Since the Hessian at the origin ranges over $\Sym^2$, this proves \eqref{eq:atomic_cancel}.
\end{proof}

\subsection{Uniform integrability of the pressure}\label{sub:equi}

By \eqref{eq:atomic_cancel}, if the limiting pressure $P_t$ on a slice has no atoms, then $\A_t=\Zero$.
Uniform integrability in space-time does not by itself give uniform integrability on individual time slices.

\begin{proof}[{Necessity in Theorem~\ref{thm:2d_class}(1)}]
Start with any sequence satisfying \eqref{eq:rec_conv} on $U_0\Subset U$ with locally uniformly integrable pressures.
Take $I\times\Omega\Subset J\times W\Subset U_0$. Rescale as in \eqref{eq:rescale} so that $\overline W\subset(0,1)^2$, and choose $V$ as in \eqref{eq:inner}.

Suppose for a contradiction that some $\epsilon,\delta>0$ and a subsequence satisfy
\[
 \bigl|\{t\in I:\|\bu_j(t)-\bu(t)\|_{L^2(\Omega)}>\epsilon\}\bigr|\ge\delta .
\]
We need a time at which the pressure slices are controlled and the velocity difference stays bounded away from zero. Apply Proposition~\ref{prop:2d_slices} to this subsequence to obtain $I_0$ and $X_j$.
By \eqref{eq:moment} and the de la Vall\'ee Poussin criterion there is a nonnegative increasing convex function $\Phi$ with $\Phi(z)/z\to\infty$ and
\[
 Y_j(t)=\int_W\Phi(|p_j(t,\bx)|)\dx,\qquad
 \sup_j\int_I\bigl(e_j(t)+Y_j(t)+\sqrt{X_j(t)}\bigr)\dt<\infty .
\]
Choose $L$ so large that the sets
\[
E_j=\bigl\{t\in I:\|\bu_j(t)-\bu(t)\|_{L^2(\Omega)}>\epsilon,\quad
            e_j(t)+Y_j(t)+\sqrt{X_j(t)}\le L\bigr\}
\]
satisfy $|E_j|\ge\delta/2$ for every $j$.
Since $|I|<\infty$, we have $|\limsup_j E_j|\ge\delta/2$. Fix $t\in I_0\cap\limsup_j E_j$ and apply Proposition~\ref{prop:2d_slices} along indices with $t\in E_{j_k}$. Continue to denote the further subsequence by $\{j_k\}$.

At this time $Y_{j_k}(t)\le L$ gives uniform integrability of $p_{j_k}(t)$ on $W$.
By the Dunford-Pettis theorem, $P_t$ is absolutely continuous with respect to spatial Lebesgue measure.
Thus \eqref{eq:atomic_cancel} forces the purely atomic measure $\A_t$ to vanish.
Since $\chi=1$ on $\Omega$,
\[
 \epsilon^2\le\limsup_k\|\bu_{j_k}(t)-\bu(t)\|_{L^2(\Omega)}^2
 \le\lim_k\int_V\chi|\bu_{j_k}(t)-\bu(t)|^2\dx
 =\tr\A_t(\TT^2)=0 .
\]
Thus $\|\bu_j(t)-\bu(t)\|_{L^2(\Omega)}$ tends to zero in measure on $I$. Since $\sup_j\|\bu_j-\bu\|_{L^2(I\times\Omega)}<\infty$, we obtain \eqref{eq:2d_mixed_compact} for every $1\le q<2$.
So far we have used no convergence assumption on the pressures.

Suppose now that $p_j\weakstar p$. Local uniform integrability and the Dunford-Pettis theorem give $p\in L^1_{\loc}(U_0)$. Passing to the limit in \eqref{eq:NS_lin_weak} gives the linear system, and weak lower semicontinuity gives $\bmu\ge\Zero$.
For $\varphi\in C_c^\infty(\Omega)$ and almost every $t\in I$, the pressure equation and the symmetry of $\nabla^2\varphi$ give
\[
 \begin{aligned}
 &\left|\int_\Omega
 \bigl(p_j(t)\Delta\varphi+\bu(t)\otimes\bu(t):\nabla^2\varphi\bigr)\dx\right|\\
 ={}&\left|\int_\Omega
 (\bu_j(t)-\bu(t))\otimes(\bu_j(t)+\bu(t)):\nabla^2\varphi\dx\right|\\
 \le{}&\|\nabla^2\varphi\|_{L^\infty(\Omega)}
 \|\bu_j(t)-\bu(t)\|_{L^2(\Omega)}
 \|\bu_j(t)+\bu(t)\|_{L^2(\Omega)} .
 \end{aligned}
\]
The last factor is bounded uniformly in $L^2(I)$, so the right-hand side tends to zero in measure on $I$. The left-hand side is uniformly integrable on $I$ and hence tends to zero in $L^1(I)$ by Vitali's theorem. Testing in time gives $\Delta p=-\Dtwo(\bu\otimes\bu)$ on $I\times\Omega$.
By \eqref{eq:div2_balance} and the arbitrariness of the interior cylinder and $U_0\Subset U$, we obtain $p\in L^1_{\loc}(U)$ and \eqref{eq:div2_zero}.
\end{proof}

\subsection{\texorpdfstring{$L^1$}{L1} bounds on the pressure}\label{sub:bounded}

If the pressures satisfy only $\sup_j\|p_j\|_{L^1(U_0)}<\infty$, a limit $P_t$ of the localized pressures at a fixed time may have atoms. By \eqref{eq:atomic_cancel} they still cancel the velocity defect on the same slice.
Since the subsequences may depend on time, we first define a mean-zero distribution from the velocity and use the subsequences only to estimate it.

\begin{proof}[{Necessity in Theorem~\ref{thm:2d_class}(2)}]
Fix $I\times\Omega\Subset U_0\Subset U$ and take a recovery sequence on $U_0$ satisfying \eqref{eq:pressure_bound}. Passing to the limit in \eqref{eq:NS_lin_weak} and using weak lower semicontinuity shows that $(\bu,\M,p)$ is a relaxed solution on $U_0$.
Take $I\times\Omega\Subset J\times W\Subset U_0$. Rescale as in \eqref{eq:rescale} so that $\overline W\subset(0,1)^2$, suppressing the subscript $\lambda$ for now.
Proposition~\ref{prop:2d_slices} gives a subsequence, a cutoff $\chi$, a set $I_0$ of full measure and functions $X_j$. For $t\in I_0$ we have $\bu_j(t)\to\bu(t)$ in $L^1(W)$.
By \eqref{eq:moment} and Fatou's lemma,
\[
 m(t)=\liminf_{j\to\infty}\bigl(e_j(t)+\sqrt{X_j(t)}\bigr),\qquad
 \int_I m(t)\dt\le\liminf_j\int_I(e_j+\sqrt{X_j})\dt<\infty .
\]
Fix $t\in I_0$ with $m(t)<\infty$ and define the mean-zero distribution
\[
 p_{\bu}(t)=-\opP\bigl(\chi\bu(t)\otimes\bu(t)\bigr) .
\]
Apply Proposition~\ref{prop:2d_slices} along a subsequence realizing $m(t)$. We obtain
$|P_t|(\TT^2)\le m(t)$ and $\|q_t\|_{L^{3/2}(\TT^2)}\le C_\chi m(t)$.
Write $P_t^{\mathrm{at}}$ for the atomic part of $P_t$.
Since $\A_t$ is purely atomic, \eqref{eq:atomic_cancel} gives $\A_t=-P_t^{\mathrm{at}}\Id$.
Set
\[
 \gamma_t=P_t-P_t^{\mathrm{at}}-q_t\,\dd\bx,\qquad
 \Q_t=\chi\bu(t)\otimes\bu(t)\,\dd\bx+\gamma_t\Id .
\]
By \eqref{eq:slice_torus_id}, $\Dtwo\Q_t=0$.
Removing the atoms still leaves open the possibility of a singular continuous part of $\gamma_t$. The double divergence constraint excludes it.

In a spatial coordinate ball, the second-order constant-coefficient operator $\Dtwo$ on $\Sym^2$ has wave cone
\[
 \{\Q\in\Sym^2:\bxi^\top\Q\bxi=0
                   \text{ for some }\bxi\ne\bzero\}
   =\{\Q\in\Sym^2:\det\Q\le0\}.
\]
By the structure theorem of De Philippis and Rindler \cite[p.~1018, Theorem 1.1]{DePhilippisRindler2016}, the polar of the singular part of $\Q_t$ lies in this cone almost everywhere with respect to its total variation.
Yet the polar of $\Q_t^{\mathrm{sing}}=\gamma_t^{\mathrm{sing}}\Id$ can only be $\pm\Id/\sqrt2$, with determinant $1/2$.
Thus $\gamma_t$ has an $L^1(\TT^2)$ density, still denoted by $\gamma_t$.
Fixing time is essential here. As a space-time operator, $\Dtwo$ has zero symbol at every nonzero purely temporal frequency.

Since $\Delta(p_{\bu}(t)-\gamma_t)=0$ and harmonic distributions on the torus are constant,
\begin{equation}\label{eq:kin_bound}
 p_{\bu}(t)=\gamma_t-\int_{\TT^2}\gamma_t\dx,\qquad
 \|p_{\bu}(t)\|_{L^1(\TT^2)}\le 2\|\gamma_t\|_{L^1(\TT^2)}\le2(1+C_\chi)m(t).
\end{equation}
For periodic spatial mollifiers $\eta_{1/k}$, the identity
\[
 \eta_{1/k}*_x p_{\bu}(t)
 =-\sum_{i,\ell=1}^2
   \bigl(\partial_i\partial_\ell\Delta^{-1}\eta_{1/k}\bigr)
      *_x\bigl(\chi u_i(t)u_\ell(t)\bigr)
\]
expresses the left side as a jointly measurable function of $(t,\bx)$, since the kernels on the right are smooth.
These spatial convolutions converge in $L^1(\TT^2)$ for almost every $t$, and their norms are bounded by \eqref{eq:kin_bound}. Hence they are Cauchy in $L^1(I\times\TT^2)$.
Restrict the limit to $I\times\Omega$, where $\chi=1$. Restoring the scaling subscript, the solution on the original cylinder is
\[
 p_{\bu}(s,\by)=\lambda^{-2}
 p_{\bu_\lambda}\bigl(\Phi_\lambda^{-1}(s,\by)\bigr).
\]
Since the interior cylinder and $U_0$ were arbitrary, this proves necessity.
\end{proof}

\section{Recovery in two dimensions}\label{sec:2d_recovery}

Given a relaxed solution $(\bu,\M,p)$ and $U_0\Subset U$, we seek weak solutions on $U_0$ for which
\[
 \bu_j\otimes\bu_j\weakstar\M=\bu\otimes\bu\,\dd\bx\dt+\bmu
 \quad\text{in }\MM_{\loc}(U_0;\Sym^2).
\]
If we mollify both the velocity and the flux, the perturbation must account for $\bmu*\eta$ as well as
\[
 (\bu\otimes\bu)*\eta-(\bu*\eta)\otimes(\bu*\eta).
\]
This term tends to zero in $L^1_{\loc}(U)$. To control the pressure we also need an estimate after applying $\Delta^{-1}\Dtwo$. The periodic $L^s(\TT^2)$ bound below requires $s>1$ and cannot be applied with only this convergence.

When $p\in L^1_{\loc}(U)$ and $\Dtwo\bmu=0$, the given pressure $p$ solves \eqref{eq:kin_pressure}. We keep the original velocity and mollify only the defect.
Mollification changes $\Div\bmu$, so we need a small velocity correction to compensate for the change in force. We also need to control the pressure generated by the cross terms $\bu\otimes\bw+\bw\otimes\bu$ when adding a shear flow $\bw$ to a merely square-integrable velocity.

In Theorem~\ref{thm:2d_class}(2), both $\M$ and $p$ are locally integrable. On each cylinder $I\times\Omega\Subset U$, choose $p_{\bu}\in L^1(I\times\Omega)$ solving \eqref{eq:kin_pressure}. Then
\[
 \SSS=\bmu+(p-p_{\bu})\Id\in L^1(I\times\Omega;\Sym^2),\qquad \Dtwo\SSS=0 .
\]
Since $\SSS$ need not be positive semidefinite, we use only $\bmu$ to determine the shear amplitudes. The temporal oscillations of the shear flows compensate for the pressure difference $p-p_{\bu}$ in \eqref{eq:compensation}.

\subsection{A planar stream function estimate}\label{sub:lift}

We work on the unit space-time torus $\TT\times\TT^2$ with normalized Lebesgue measure in each variable.
On the spatial torus, taking the divergence of \eqref{eq:NS_lin} gives
\[
 p-\overline p=-\opP\M,\qquad \opP=\Delta^{-1}\Dtwo .
\]
To control the stress and pressure together, we use the graph norm
\begin{equation}\label{eq:graph}
\begin{aligned}
 \mathrm{Pic}(\TT^2)&=\{\Q\in L^1(\TT^2;\Sym^2):\opP\Q\in L^1(\TT^2)\},\\
 \|\Q\|_{\mathrm{Pic}(\TT^2)}&=\|\Q\|_{L^1(\TT^2)}+\|\opP\Q\|_{L^1(\TT^2)} .
 \end{aligned}
\end{equation}
Continuity of $\opP$ on distributions makes its graph closed in $L^1(\TT^2;\Sym^2)\times L^1(\TT^2)$. Thus $\mathrm{Pic}(\TT^2)$ is a separable Banach space.
Spatial translations act strongly continuously on $\mathrm{Pic}(\TT^2)$, and convolution commutes with $\opP$.

Define the periodic symmetric antidivergence $\opA\colon\DD'(\TT^2;\RR^2)\to\DD'(\TT^2;\Sym^2)$ by
\begin{equation}\label{eq:antidiv_2d}
 \opA\bv=2\sym(\Delta^{-1}\bv)-(\Div\Delta^{-1}\bv)\Id .
\end{equation}
For the use of a periodic trace-free antidivergence in the Euler equations, see \cite[Definition 4.2 and Lemma 4.3]{DeLellisSzekelyhidi2013}. Formula \eqref{eq:antidiv_2d} is the two-dimensional one from \cite[Definition C.1]{CheskidovLuo2023}. Compare also the whole-space formula in \cite[(2.5)]{EncisoPenafielTomasPeraltaSalas2025}.
By \eqref{eq:antidiv_2d}, $\Div\opA\bv=\bv-\overline{\bv}$. Each entry of the convolution kernel of $\opA$ is a linear combination of the components of $\nabla G$. Hence for $1<s<2$ we have the bounded map
\[
 \opA\colon\MM(\TT^2;\RR^2)\longrightarrow L^s(\TT^2;\Sym^2).
\]
The periodic Calder\'on-Zygmund estimate \cite[Lemma 3.2, (3.3)]{ModenaSattig} gives the following bounded maps for $1<r<\infty$ by approximation on the mean-zero subspace.
\begin{equation}\label{eq:periodic_maps}
 \begin{aligned}
 \opA\partial_l&\colon L^r(\TT^2;\RR^2)\longrightarrow L^r(\TT^2;\Sym^2)
 \qquad(l=1,2),\\
 \opA\nabla^\perp&\colon L^r(\TT^2)\longrightarrow L^r(\TT^2;\Sym^2),\\
 \opP&\colon L^r(\TT^2;\Sym^2)\longrightarrow L^r(\TT^2).
 \end{aligned}
\end{equation}

In particular, for each $1<s<2$ we fix $C_s\ge1$, depending only on $s$, such that
\begin{equation}\label{eq:graph_embed}
 \|\Q\|_{\mathrm{Pic}(\TT^2)}\le C_s\|\Q\|_{L^s(\TT^2)} .
\end{equation}

When $\Dtwo\bmu=0$, the vector distribution $\Div\bmu$ locally admits a stream function.
For a general measure, applying an inverse divergence after differentiation need not give a locally integrable function. For positive semidefinite measures we will show that the stream function is square integrable on every interior disk. Saint-Venant compatibility gives a local analogue of \eqref{eq:pot_rep} on a disk. The area formula then controls the skew part of the gradient.

For locally integrable positive semidefinite symmetric tensors in the plane, Serre \cite[Theorem 2.4]{Serre2017} proved local integrability of the determinant when the divergence is a locally finite measure. Here we assume only $\Dtwo\bmu=0$ and use the determinant to estimate the stream function.

\begin{proposition}[{A stream function estimate for positive semidefinite matrix-valued measures in the plane}]\label{prop:planar}
Let $B'\Subset B$ be concentric open disks in the plane. If $\bmu\in\MM(B;\Sym^2_+)$ satisfies $\Dtwo\bmu=0$, there exists $\psi\in L^2(B')$ with
\begin{equation}\label{eq:curl_est}
 \Div\bmu=\nabla^\perp\psi\quad\text{in }\DD'(B'),\qquad
 \|\psi\|_{L^2(B')}\le C_{B',B}|\bmu|(B).
\end{equation}
\end{proposition}

\begin{proof}
\par\smallskip\noindent\textbf{Compatibility and monotonicity.}\enspace\ignorespaces
First suppose $\bmu$ is a smooth density on $B$. Set $\Q=\J^\top\bmu\J$. The equation $\Dtwo\bmu=0$ is precisely the planar Saint-Venant compatibility condition for the strain $\Q$ \cite[Theorem 2.1]{CiarletCiarlet},
\[
 \curl\begin{pmatrix}\partial_1Q_{12}-\partial_2Q_{11}\\
             \partial_1Q_{22}-\partial_2Q_{12}\end{pmatrix}
 =\partial_{11}Q_{22}+\partial_{22}Q_{11}-2\partial_{12}Q_{12}=0 .
\]
Since $B$ is simply connected, we may find $\omega$ and then $\bz$ with
\[
 \nabla\omega=\begin{pmatrix}\partial_1Q_{12}-\partial_2Q_{11}\\
                  \partial_1Q_{22}-\partial_2Q_{12}\end{pmatrix},\qquad
 \nabla\bz=\begin{pmatrix} Q_{11}&Q_{12}-\omega\\
 Q_{12}+\omega&Q_{22}\end{pmatrix}.
\]
Indeed, each row of the second matrix is curl-free. We have
\[
\begin{gathered}
 \sym\bz=\Q\ge\Zero,\qquad \bmu=(\Div\bz)\Id-\sym\bz,\\
 \Div\bmu=-\tfrac12\nabla^\perp(\curl\bz),\qquad
 \det\nabla\bz=\det\bmu+\tfrac14|\curl\bz|^2 .
 \end{gathered}
\]
We first subtract an infinitesimal rigid motion $\boldsymbol a+\alpha\J\bx$ from $\bz$ to bound $\bz$ on the inner disk in terms of $\|\bmu\|_{L^1(B)}$. A strictly monotone perturbation then gives multiplicity at most one in the area formula.

Take the concentric disk $B''$ whose radius is the mean of those of $B'$ and $B$. Subtracting the rigid motion changes $\omega$ only by a constant. On $B''$ we can choose $\boldsymbol a,\alpha$ so that
\begin{equation}\label{eq:bd_korn}
 \|\bz\|_{L^1(B'')}
 \le C\operatorname{diam}(B'')\|\sym\bz\|_{L^1(B'')}
 \le C_B\|\bmu\|_{L^1(B)} .
\end{equation}
This is the Poincar\'e inequality for functions of bounded deformation. For the general theory see \cite{TemamStrang1980,AmbrosioCosciaDalMaso1997}.
More precisely, the symmetric gradient is $\mathbb C$-elliptic and its kernel consists of infinitesimal rigid motions. Thus the projection estimate of \cite[Example 2.2(b) and Theorem 3.2]{BreitDieningGmeineder} applies on the disk.
For this use of the estimate we need smoothness of $\bz$ only near $\overline{B''}$.

For local boundedness, graph area and integrability of minors of maximal monotone maps, see Alberti and Ambrosio \cite[Corollary 1.3(3), Proposition 3.1 and Theorem 3.2]{AlbertiAmbrosio}. We use the cone estimate in their Remark 5.7 to bound $\bz$ on the inner disk.
Integrating $\sym\bz\ge\Zero$ along segments gives
\[
 (\bz(\bx)-\bz(\by))\cdot(\bx-\by)\ge0\qquad(\bx,\by\in B'').
\]
For $\bx\in B'$ with $\bz(\bx)\ne\bzero$, consider the sector with vertex $\bx$, axis $\bz(\bx)$, half-angle $\pi/3$ and radius $\dist(B',\partial B'')$. Throughout this sector,
\[
 |\bz(\by)|\,|\by-\bx|\ge \bz(\bx)\cdot(\by-\bx)
 \ge \tfrac12|\bz(\bx)|\,|\by-\bx| .
\]
Its area is independent of $\bx$. Integration in $\by$ and \eqref{eq:bd_korn} give
\begin{equation}\label{eq:monotone_linf}
 \|\bz\|_{L^\infty(B')}\le C_{B',B}\|\bmu\|_{L^1(B)} .
\end{equation}

\par\smallskip\noindent\textbf{Area and curl.}\enspace\ignorespaces
Let $\bx_c$ be the center. For $\delta>0$ the map $\bz_\delta(\bx)=\bz(\bx)+\delta(\bx-\bx_c)$ is strictly monotone, hence injective, and
\[
 \det\nabla\bz_\delta
 =\det\Q+\tfrac14|\curl\bz|^2+\delta\tr\Q+\delta^2>0 .
\]
By the area formula and $\det\Q=\det\bmu\ge0$,
\[
 \tfrac14\int_{B'}|\curl\bz|^2\dx
 \le\int_{B'}\det\nabla\bz_\delta\dx=|\bz_\delta(B')| \le\pi\bigl(\|\bz\|_{L^\infty(B')}+
                      \delta\operatorname{diam}(B')\bigr)^2 .
\]
Letting $\delta\downarrow0$ and applying \eqref{eq:monotone_linf}, we obtain \eqref{eq:curl_est} with $\psi=-\curl\bz/2$.

For a general measure, take smooth nonnegative kernels $\eta_\kappa$ of unit integral supported in $B_\kappa$, with
\[
 0<\kappa<\dist(B'',\partial B),\qquad
 \|\bmu*\eta_\kappa\|_{L^1(B'')}\le|\bmu|(B) .
\]
Mollification preserves positivity and compatibility on $B''$. The estimate for smooth densities on $B'\Subset B''$ has a constant independent of $\kappa$.
Taking a weak $L^2(B')$ limit of the stream functions proves \eqref{eq:curl_est}.
\end{proof}

We now apply the estimate on spatial slices, allowing the measure in time to have atoms.

\begin{corollary}[{The divergence after localization}]\label{cor:lift}
Let $1<s<2$ and let $\bmu\in\MM_{\loc}(U;\Sym^2_+)$ satisfy $\Dtwo\bmu=0$ on a space-time open set $U$. Let $\chi$ be smooth with $0\le\chi\le1$ and
$\supp\chi\Subset V\Subset U\cap(0,1)^3$.
Write $\nu$ for the time projection of $\tr(\bmu|_V)$ and disintegrate $\bmu|_V=\bmu_t\,\dd\nu(t)$.
Extend $\chi(t)\bmu_t$ by zero to $\TT^2$. Set
\begin{equation}\label{eq:lift}
 \HH_t=\opA\Div(\chi(t)\bmu_t),\qquad
 \HH=\HH_t(\bx)\,\dd\bx\,\dd\nu(t).
\end{equation}
Then $t\mapsto\HH_t$ belongs to $L^1(\TT,\dd\nu;L^s(\TT^2;\Sym^2))$ and
$\Div\HH=\Div(\chi\bmu)$ on $\TT\times\TT^2$.
\end{corollary}

\begin{proof}
We have $\tr\bmu_t(V(t))=1$ for $\nu$-almost every $t$, where $V(t)=\{\bx:(t,\bx)\in V\}$.
Choose finitely many cylinders $I_i\times B_i'\Subset J_i\times B_i\Subset V$ with concentric disks, and write $\chi$ as a sum of smooth functions $\chi_i$ supported in $I_i\times B_i'$.
In each larger cylinder test $\Dtwo\bmu=0$ against products of time test functions and a countable dense family of spatial test functions.
On a common set of full $\nu$-measure we then have $\Dtwo\bmu_t=0$ in $B_i$ whenever $t\in J_i$.
Fix such a $t$. For each $i$ with $t\in I_i$, Proposition~\ref{prop:planar} gives $\psi_i$ with
$\Div\bmu_t=\nabla^\perp\psi_i$ in $B_i'$ and $\|\psi_i\|_{L^2(B_i')}\le C_i$.
Extend products involving $\chi_i$ or its derivatives by zero outside the disk. By \eqref{eq:periodic_maps} and the measure estimate preceding it,
\[
 \begin{aligned}
 \Div(\chi_i\bmu_t)
   &=\nabla^\perp(\chi_i\psi_i)+\bmu_t\nabla\chi_i-\psi_i\nabla^\perp\chi_i,\\
 \|\opA\nabla^\perp(\chi_i\psi_i)\|_{L^2(\TT^2)}
   &\le C\|\chi_i\psi_i\|_{L^2(\TT^2)}\le C_i,\\
 \|\opA(\bmu_t\nabla\chi_i-\psi_i\nabla^\perp\chi_i)\|_{L^s(\TT^2)}
   &\le C_{s,i}\bigl(|\bmu_t|(B_i)+\|\psi_i\|_{L^1(B_i')}\bigr)
   \le C'_{s,i}.
 \end{aligned}
\]
Summing gives $\|\HH_t\|_{L^s(\TT^2)}\le C$, where $C$ depends only on $s$ and the finite decomposition.

We need no measurable choice of the $\psi_i$. For any smooth symmetric matrix field $\B$,
\[
 \langle\HH_t,\B\rangle
 =\langle\bmu_t,\chi(t)(\opA\Div)^*\B\rangle
\]
is $\nu$-measurable since the adjoint multiplier preserves smoothness. Density of smooth functions in $L^{s/(s-1)}(\TT^2;\Sym^2)$ and the uniform bound on $\HH_t$ give weak measurability. As $L^s(\TT^2;\Sym^2)$ is separable, the Pettis measurability theorem gives strong measurability.
Since $\Div(\chi(t)\bmu_t)$ has mean zero, \eqref{eq:antidiv_2d} gives $\Div\HH_t=\Div(\chi(t)\bmu_t)$.
\end{proof}

\subsection{Regularization of the stress}\label{sub:regularize}

With a smooth cutoff $0\le\chi\le1$, the stress to be regularized in Section~\ref{sub:recover} is
\[
 \Tens=\chi\bmu+c\Id,\qquad
 c=\chi(p-p_{\bu})\in L^1(\TT\times\TT^2).
\]
We mollify $\chi\bmu$ and $c$ with the same kernel. Only the mollification of the positive semidefinite term $\chi\bmu$ determines the shear amplitudes. The mollification of $c$ corrects the pressure. If $\Tens$ has a singular part, the mollification error cannot tend to zero in total variation.
Only the divergence of the stress enters the momentum equation. We look for a measure $\HH$ with the same divergence as $\Tens$ and an integrable spatial density with respect to some time measure. We can then approximate $\HH$ in space and choose a separate time scale for each difference of consecutive mollifications.

\begin{proposition}[{Regularization of the stress}]\label{prop:reg}
Let $U_0$ be open in the space-time torus $\TT\times\TT^2$, let $\nu$ be a finite nonnegative measure on $\TT$ and let $\mathrm{Pic}(\TT^2)$ be given by \eqref{eq:graph}.
Let $\Tens$ be a finite symmetric matrix-valued measure on the space-time torus and let $\HH=\HH_t(\bx)\,\dd\bx\,\dd\nu(t)$ with $t\mapsto\HH_t$ in $L^1(\TT,\dd\nu;\mathrm{Pic}(\TT^2))$. Assume
\[
 \Div\HH=\Div\Tens\quad\text{in }\TT\times\TT^2,\qquad
 \Dtwo\Tens=0\quad\text{near }\overline{U_0}.
\]
For each $\delta>0$ there exist $0<\sigma,\tau<\delta$ and smooth nonnegative convolution kernels $\eta_\sigma,\vartheta_\tau$ of unit integral supported in $B_\sigma$ and $(-\tau,\tau)$, respectively, with the following properties. Set
\[
 \Tens^{\sigma,\tau}=(\Tens*_x\eta_\sigma)*_t\vartheta_\tau .
\]
Then there exist fields $\bz\in L^2(\TT;C^1(\TT^2;\RR^2))$ and $\E\in L^1(\TT;\mathrm{Pic}(\TT^2))$ satisfying
\[
 \|\bz\|_{L^2(\TT;C^1(\TT^2))}+\|\E\|_{L^1(\TT;\mathrm{Pic}(\TT^2))}<\delta ,
\]
and on $U_0$ we have
\begin{equation}\label{eq:reg_balance}
 \Dtwo\Tens^{\sigma,\tau}=0,\qquad \Div\bz=0,\qquad
 (\partial_t-\Delta)\bz+\Div(\Tens^{\sigma,\tau}+\E-\Tens)=\bzero .
\end{equation}
As $\delta\downarrow0$, $\Tens^{\sigma,\tau}\weakstar\Tens$. If $\Tens\ge\Zero$, then $\Tens^{\sigma,\tau}\ge\Zero$ and $\int_{\TT\times\TT^2}\tr\Tens^{\sigma,\tau}\dx\dt=\tr\Tens(\TT\times\TT^2)$.
\end{proposition}

\begin{proof}
Fix $s=3/2$. Choose $U_0\Subset W'\Subset W$ with $\Dtwo\Tens=\Dtwo\HH=0$ on $W$.
Taking the distance to the empty set to be $+\infty$, we require the spatial and temporal radii to satisfy
\[
 \sigma_k<\min\{\delta,\dist(W',W^c)\},\qquad
 \tau_k<\min\{\delta,1/4,\dist(U_0,(W')^c)\}.
\]
The double divergence then vanishes on $W'$ after spatial mollification and on $U_0$ after the subsequent time mollification.

Write $\HH^\sigma=\HH*_x\eta_\sigma$.
Continuity of translations on $\mathrm{Pic}(\TT^2)$ and dominated convergence give $\sigma_k\downarrow0$ such that
\[
 \int_\TT\|\HH_t-\HH_t^{\sigma_k}\|_{\mathrm{Pic}(\TT^2)}\,\dd\nu(t)
 <2^{-k}\delta/16\qquad(k\ge0).
\]
For the velocity correction we use $\HH$ at every scale, so a single time measure $\nu$ suffices. Set
\[
 \begin{gathered}
 \F_0=\HH^{\sigma_0},\qquad
 \F_k=\HH^{\sigma_k}-\HH^{\sigma_{k-1}}\quad(k\ge1),\qquad
 \F_k=\F_{k,t}(\bx)\,\dd\bx\,\dd\nu(t),\\
 \sum_{k=0}^m\F_k=\HH^{\sigma_m}\weakstar\HH,\qquad
 \sum_{k\ge1}\int_\TT\|\F_{k,t}\|_{\mathrm{Pic}(\TT^2)}\,\dd\nu(t)<3\delta/16 .
 \end{gathered}
\]
On $W'$ we have $\Dtwo\F_k=0$. For every $k\ge0$,
\[
 \int_\TT\|\HH_t^{\sigma_k}\|_{C^2(\TT^2)}\,\dd\nu(t)
 \le\|\eta_{\sigma_k}\|_{C^2(\TT^2)}
       \int_\TT\|\HH_t\|_{L^1(\TT^2)}\,\dd\nu(t)<\infty .
\]

Let $\vartheta_\tau$ be a smooth nonnegative kernel of unit integral supported in $(-\tau,\tau)$. We use the primitive of $\vartheta_\tau-\delta_0$ given by
\[
 \Psi_\tau(r)=\int_{-1/2}^r\vartheta_\tau(s)\,\dd s-\ind_{\{r\ge0\}},
 \qquad -1/2<r<1/2 ,
\]
extended periodically. Since $\supp \Psi_\tau\subset[-\tau,\tau]$ and $|\Psi_\tau|\le1$,
$\|\Psi_\tau\|_{L^2(\TT)}\le\sqrt{2\tau}$.
Set
\[
 \begin{aligned}
 \bz_k&=-\Div(\F_k*_t \Psi_{\tau_k}),\\
 \partial_t\bz_k&=\Div(\F_k-\F_k*_t\vartheta_{\tau_k}),\\
 \|\bz_k\|_{L^2(\TT;C^1(\TT^2))}
 &\le C\sqrt{2\tau_k}
       \int_\TT\|\F_{k,t}\|_{C^2(\TT^2)}\,\dd\nu(t).
 \end{aligned}
\]
The integral on the right may grow with $k$. With the spatial scales fixed, choose the $\tau_k$ individually so that
\[
 \sum_{k\ge0}\|\bz_k\|_{L^2(\TT;C^1(\TT^2))}<\frac{\delta}{8C_s}.
\]

For the smooth stress we convolve $\Tens$ itself. In the application to $\Tens=\chi\bmu+c\Id$, this preserves positive semidefiniteness and the trace integral of the first term. With $\sigma=\sigma_0$ and $\tau=\tau_0$, we have
\[
 \begin{gathered}
 \Div(\F_0*_t\vartheta_{\tau_0})
 =\Div(\HH*_x\eta_\sigma*_t\vartheta_\tau)
 =\Div\Tens^{\sigma,\tau},\\
 \bz=\sum_{k\ge0}\bz_k,\qquad
 \E=\sum_{k\ge1}\F_k*_t\vartheta_{\tau_k}+2\sym\bz.
 \end{gathered}
\]
Contraction under convolution and \eqref{eq:graph_embed} give
\[
 \|\E\|_{L^1(\TT;\mathrm{Pic}(\TT^2))}
 \le 3\delta/16+2C_s\|\bz\|_{L^2(\TT;C^1(\TT^2))}.
\]
Since $\Dtwo\F_k=0$ on $W'$ and $\supp \Psi_{\tau_k}\subset[-\tau_k,\tau_k]$, we have on $U_0$
\[
 \Div\bz_k=-(\Dtwo\F_k)*_t \Psi_{\tau_k}=0,\qquad
 \Delta\bz=\Div(2\sym\bz).
\]
Hence
\[
 (\partial_t-\Delta)\bz
 =\Div\bigl(\HH-\F_0*_t\vartheta_{\tau_0}-\E\bigr) =\Div(\Tens-\Tens^{\sigma,\tau}-\E).
\]
The choice of kernels gives the weak-$*$ convergence and the assertions for $\Tens\ge\Zero$.

\end{proof}

\subsection{Intermittent shear flows}\label{sub:shear}

Fix $1<s<2$, $\epsilon>0$ and a background velocity $\bv\in L^2(\TT\times\TT^2;\RR^2)$. To control the contribution of $\bv\otimes\bw+\bw\otimes\bv$ to the pressure by \eqref{eq:graph_embed}, we seek a shear flow $\bw$ with
\[
 \|\bv\otimes\bw\|_{L^1(\TT;L^s(\TT^2;\RR^{2\times2}))}<\epsilon .
\]
A shear flow at a fixed location may be concentrated precisely where $|\bv|$ is large. We use the temporal intermittency of Cheskidov and Luo \cite[\S4.2]{CheskidovLuo2022} and shift the phases in all directions by the same amount. If the other estimates are uniform in this shift, we can choose it by averaging.

Given a smooth positive semidefinite matrix field $\D$, take a time amplitude $\zeta$ with $\int_\TT\zeta^2\dt=1$. We want the quadratic flux of the shear flows, averaged in the fast spatial variables, to approximate $\zeta^2\D$. Let $Z'=\zeta^2-1$. For a smooth scalar field $q$ to be chosen below,
\[
 (\zeta^2-1)\Div\D
 =Z'\Div(\D-q\Id)+\nabla\bigl((\zeta^2-1)q\bigr).
\]
To make the velocity correction $-Z\Div(\D-q\Id)$ divergence-free on the target open set it suffices to have $\Delta q=\Dtwo\D$ there. This freedom lets us choose $q$ in Section~\ref{sub:recover} according to the prescribed physical pressure.

\begin{lemma}[{Shear flows and phase shifts}]\label{lem:2d_rough_shear}
Let $1<s<2$, $\epsilon>0$ and $\bv\in L^2(\TT\times\TT^2;\RR^2)$. Let $\D,q$ be smooth periodic fields, with $\D$ symmetric and positive semidefinite and $q$ scalar.
There exist a smooth periodic vector field $\bw$, a smooth function $\zeta\colon\TT\to\RR$ and $\R\in L^1(\TT;L^s(\TT^2;\Sym^2))$ such that $\int_\TT\zeta^2\dt=1$ and on the entire space-time torus
\begin{equation}\label{eq:rough_id}
 (\partial_t-\Delta)\bw+\nabla\bigl((1-\zeta^2)q\bigr)+\Div(\bv\otimes\bw+\bw\otimes\bv+\bw\otimes\bw-\D+\R)=\bzero .
\end{equation}
On every open set where $\Delta q=\Dtwo\D$ we have $\Div\bw=0$. For every $\varphi\in C^1(\TT\times\TT^2)$,
\begin{equation}\label{eq:2d_small_moment}
 \begin{gathered}
 \|\R\|_{L^1(\TT;L^s(\TT^2))}+\|\bw\|_{L^1(\TT\times\TT^2)}<\epsilon,\qquad
 \|\bw\|_{L^2(\TT\times\TT^2)}^2\le\int_{\TT\times\TT^2}\tr\D\dx\dt+2\epsilon,\\
 \left|\int_{\TT\times\TT^2}\varphi(\bw\otimes\bw-\D)\dx\dt\right|
 \le\epsilon\|\varphi\|_{C^1(\TT\times\TT^2)},
 \end{gathered}
\end{equation}
\begin{equation}\label{eq:2d_p_bounds}
 \begin{gathered}
 \left|\int_{\TT\times\TT^2}\varphi(1-\zeta^2)q\dx\dt\right|\le\epsilon\|\varphi\|_{C^1(\TT\times\TT^2)},\\
 \|\zeta^2q\|_{L^1(\TT\times\TT^2)}\le\|q\|_{L^1(\TT\times\TT^2)}+\epsilon.
 \end{gathered}
\end{equation}
\end{lemma}

\begin{proof}
\par\smallskip\noindent\textbf{Directions and amplitudes.}\enspace\ignorespaces
First approximate $\D$ using finitely many directions. Choose nonzero pairwise nonparallel vectors $\bk_i\in\ZZ^2$ and smooth real amplitudes $\gamma_i$ such that
\[
 \bomega_i=\frac{\J\bk_i}{|\bk_i|},\qquad
 \left\|\D-\sum_i\gamma_i^2\bomega_i\otimes\bomega_i\right\|_{L^\infty(\TT\times\TT^2)}
 <\epsilon/4 .
\]
Indeed, take a finite open cover of the space-time torus on each member of which $\D$ varies by less than $\epsilon/8$ in norm.
Use the spectral decomposition of the matrix at one point of each open set. Discard the zero eigenvalues and perturb all the eigendirections to pairwise nonparallel directions of rational slope, keeping the error in each matrix below $\epsilon/8$.
Choose smooth cutoffs $\eta_l$ subordinate to the cover with $\sum_l\eta_l^2=1$.
For each retained eigenvalue $\lambda$ on the $l$th set, take the amplitude $\eta_l\sqrt\lambda$.

\par\smallskip\noindent\textbf{Spatial concentration and temporal intermittency.}\enspace\ignorespaces
Write $\theta_i=N\bk_i\cdot\bx+\xi$, where $N$ is a positive integer and $\xi\in\TT$ is to be chosen.
Choose $\psi,\zeta_0\in C_c^\infty((-1/4,1/4))$ normalized by $\|\psi'\|_{L^2(\RR)}=\|\zeta_0\|_{L^2(\RR)}=1$. For a positive integer $m$ set
\[
 \begin{aligned}
 \psi_N(y)&=N^{-m/2}\psi(N^my)
       &&(-1/2\le y<1/2),\\
 \zeta_N(t)&=N^m\zeta_0(N^{2m+1}t)
       &&(-1/(2N)\le t<1/(2N)).
 \end{aligned}
\]
Extend $\psi_N$ and $\zeta_N$ periodically with periods $1$ and $1/N$, respectively. Each strip has width at most $N^{-m-1}/|\bk_i|$ in the normal direction $\bk_i$. On the unit torus,
\begin{equation}\label{eq:single_param}
 \begin{gathered}
 \|\psi_N'\|_{L^2(\TT)}^2=N^m N^{-m}=1,\qquad
 \|\zeta_N\|_{L^2(\TT)}^2=N\,N^{2m}N^{-2m-1}=1,\\
 \|\psi_N\|_{L^\infty(\TT)}\le CN^{-m/2},\\
 N^m\|\psi_N\|_{L^s(\TT)}+\|\psi_N'\|_{L^s(\TT)}+N^{-m}\|\psi_N''\|_{L^s(\TT)}
 \le CN^{-m(1/s-1/2)},\\
 \|\zeta_N\|_{L^1(\TT)}\le CN^{-m},\qquad
 \|\zeta_N'\|_{L^1(\TT)}\le CN^{m+1}.
 \end{gathered}
\end{equation}
Constants below may depend on $s,m$, the fixed profiles, $\D,q$, $\|\bv\|_{L^2(\TT\times\TT^2)}$ and the finite approximation above. They are independent of $N,\xi$.

\par\smallskip\noindent\textbf{Velocity and pressure corrections.}\enspace\ignorespaces
Set
\[
 Z_N(t)=\int_0^t(\zeta_N(\tau)^2-1)\,\dd\tau,\qquad
 \Q=\D-q\Id .
\]
Then $Z_N$ has period $1/N$ and $\|Z_N\|_{L^\infty(\TT)}\le2/N$. For any periodic Lipschitz function $\beta$,
\begin{equation}\label{eq:time_avg}
 \left|\int_\TT(\zeta_N^2-1)\beta\dt\right|
 =\left|\int_\TT Z_N\beta'\dt\right|
 \le\frac2N\|\beta'\|_{L^1(\TT)} .
\end{equation}
Taking $\beta(t)=\int_{\TT^2}q\varphi\dx$ and $\beta(t)=\|q(t)\|_{L^1(\TT^2)}$ gives \eqref{eq:2d_p_bounds} with $C/N$ in place of $\epsilon$.

Write the shear flow as the sum of its principal part $\bw_{\mathrm p}$ and a correction $\bw_{\mathrm c}$.
\begin{equation}\label{eq:stream_id}
 \begin{aligned}
 \bw_{\mathrm{sh}}
 &=\zeta_N\sum_i\nabla^\perp
    \left(\frac{\gamma_i}{N|\bk_i|}\psi_N(\theta_i)\right)
   =\bw_{\mathrm p}+\bw_{\mathrm c},\\
 \bw_{\mathrm p}&=\zeta_N\sum_i\gamma_i\psi_N'(\theta_i)\bomega_i,\qquad
 \bw_{\mathrm c}=\zeta_N\sum_i
          \frac{\nabla^\perp\gamma_i}{N|\bk_i|}\psi_N(\theta_i),\\
 \bw&=\bw_{\mathrm{sh}}-Z_N\Div\Q .
 \end{aligned}
\end{equation}
The time correction satisfies
\begin{equation}\label{eq:time_correction}
 \begin{gathered}
 \Div\bw=-Z_N(\Dtwo\D-\Delta q),\\
 (\partial_t-\Delta)(-Z_N\Div\Q)+(1-\zeta_N^2)\nabla q
 +\Div\bigl((\zeta_N^2-1)\D+Z_N(\partial_t-\Delta)\Q\bigr)=\bzero .
 \end{gathered}
\end{equation}

\par\smallskip\noindent\textbf{Viscosity and the time derivative.}\enspace\ignorespaces
Since $\bw_{\mathrm{sh}}$ is divergence-free and has zero spatial mean,
\[
 \Div(2\sym\bw_{\mathrm{sh}}-\opA\partial_t\bw_{\mathrm{sh}})
 =-(\partial_t-\Delta)\bw_{\mathrm{sh}} .
\]
By \eqref{eq:stream_id}, \eqref{eq:single_param} and \eqref{eq:periodic_maps},
\[
 \begin{aligned}
 \|\nabla\bw_{\mathrm{sh}}\|_{L^1(\TT;L^s(\TT^2))}
 &\le C\|\zeta_N\|_{L^1(\TT)}
  \bigl(N\|\psi_N''\|_{L^s(\TT)}+\|\psi_N'\|_{L^s(\TT)}+N^{-1}\|\psi_N\|_{L^s(\TT)}\bigr)\\
 &\le CN^{-m}N^{m+1}N^{-m(1/s-1/2)}=CN^{1-m(1/s-1/2)},\\
 \|\opA\partial_t\bw_{\mathrm{sh}}\|_{L^1(\TT;L^s(\TT^2))}
 &\le CN^{-1}(\|\zeta_N'\|_{L^1(\TT)}+\|\zeta_N\|_{L^1(\TT)})\|\psi_N\|_{L^s(\TT)}\\
 &\le CN^{-1}N^{m+1}N^{-m}N^{-m(1/s-1/2)}=CN^{-m(1/s-1/2)} .
 \end{aligned}
\]
Also $\|Z_N(\partial_t-\Delta)\Q\|_{L^\infty(\TT\times\TT^2)}\le C/N$.

Now choose the positive integer $m$ so that $m(1/s-1/2)\ge2$. The bounds for the viscous term and the time derivative are then $C/N$ and $C/N^2$, respectively.

\par\smallskip\noindent\textbf{An Airy stress in the quadratic term.}\enspace\ignorespaces
If $i\ne j$, the map $\bx\mapsto(\theta_i,\theta_j)$ is a surjective torus homomorphism followed by a translation, so
\[
 \|\zeta_N^2\psi_N'(\theta_i)\psi_N'(\theta_j)\|_{L^1(\TT;L^s(\TT^2))}
 =\|\zeta_N\|_{L^2(\TT)}^2\|\psi_N'\|_{L^s(\TT)}^2\le CN^{-4}.
\]
The diagonal terms have size
\[
 \|(\psi_N')^2\|_{L^s(\TT)}=N^{m(1-1/s)}\|(\psi')^2\|_{L^s(\RR)}.
\]
We approximate their oscillatory part by a divergence-free Airy stress. Choose the mean-zero periodic function $\Phi_N$ with
\[
 \begin{gathered}
 \Phi_N''=(\psi_N')^2-1,\qquad
 \|\Phi_N\|_{L^\infty(\TT)}+\|\Phi_N'\|_{L^\infty(\TT)}\le C\|(\psi_N')^2-1\|_{L^1(\TT)}\le2C,\\
 \frac{\Delta_{\bx}[\Phi_N(\theta_i)]\Id-\nabla_{\bx}^2[\Phi_N(\theta_i)]}{N^2|\bk_i|^2}
 =\Phi_N''(\theta_i)\left(\Id-\frac{\bk_i\otimes\bk_i}{|\bk_i|^2}\right)
 =\Phi_N''(\theta_i)\bomega_i\otimes\bomega_i .
 \end{gathered}
\]
In view of \eqref{eq:2d_alg_id}, set
\begin{equation}\label{eq:airy_shear}
 \begin{gathered}
 f_N=\zeta_N^2\sum_i\frac{\gamma_i^2}{N^2|\bk_i|^2}\Phi_N(\theta_i),\\
 \Tens_N=\opB\bigl(\tfrac12 f_N\Id\bigr)
      =(\Delta f_N)\Id-\nabla^2 f_N,\qquad \Div\Tens_N=\bzero .
 \end{gathered}
\end{equation}
The product rule gives
\[
 \begin{aligned}
 &\biggl\|\Tens_N-\zeta_N^2\sum\nolimits_i\gamma_i^2
 \bigl(\psi_N'(\theta_i)^2-1\bigr)\bomega_i\otimes\bomega_i
 \biggr\|_{L^1(\TT;L^\infty(\TT^2))}\\
 \le{}& C\|\zeta_N\|_{L^2(\TT)}^2
 \left(\frac{\|\Phi_N'\|_{L^\infty(\TT)}}{N}+\frac{\|\Phi_N\|_{L^\infty(\TT)}}{N^2}\right)\le C/N .
 \end{aligned}
\]
For $\varphi\in C^1(\TT\times\TT^2)$,
\[
 \begin{aligned}
 \int_{\TT\times\TT^2}\varphi\Tens_N\dx\dt
 &=\int_{\TT\times\TT^2}\bigl(\nabla f_N\otimes\nabla\varphi
        -(\nabla f_N\cdot\nabla\varphi)\Id\bigr)\dx\dt,\\
 \left|\int_{\TT\times\TT^2}\varphi\Tens_N\dx\dt\right|
 &\le C\|\nabla f_N\|_{L^1(\TT\times\TT^2)}\|\nabla\varphi\|_{L^\infty(\TT\times\TT^2)}
 \le (C/N)\|\nabla\varphi\|_{L^\infty(\TT\times\TT^2)} .
 \end{aligned}
\]

By \eqref{eq:single_param} and \eqref{eq:stream_id},
\[
 \begin{gathered}
 \|\bw_{\mathrm p}(t)\|_{L^s(\TT^2)}\le C|\zeta_N(t)|N^{-2},\qquad
 \|\bw_{\mathrm c}\|_{L^2(\TT;L^\infty(\TT^2))}\le CN^{-1-m/2},\\
 \|Z_N\Div\Q\|_{L^\infty(\TT\times\TT^2)}\le C/N .
 \end{gathered}
\]
Thus $\|\bw\|_{L^1(\TT\times\TT^2)}\le C/N$ and
\[
 \begin{aligned}
 &\|\bw\otimes\bw-\bw_{\mathrm p}\otimes\bw_{\mathrm p}\|_{L^1(\TT;L^s(\TT^2))}\\
 \le{}&\|\bw-\bw_{\mathrm p}\|_{L^2(\TT;L^\infty(\TT^2))}
       \left(2\|\bw_{\mathrm p}\|_{L^2(\TT;L^s(\TT^2))}
       +\|\bw-\bw_{\mathrm p}\|_{L^2(\TT;L^\infty(\TT^2))}\right)
 \le C/N^2 .
 \end{aligned}
\]
Combining the directional approximation with the estimates for the cross terms and the diagonal terms gives
\begin{equation}\label{eq:airy_error}
 \|\bw\otimes\bw-\zeta_N^2\D-\Tens_N\|_{L^1(\TT;L^s(\TT^2))}
 <\epsilon/4+C/N .
\end{equation}
By \eqref{eq:time_avg} and \eqref{eq:airy_error},
\[
 \begin{aligned}
 \int_{\TT\times\TT^2}\varphi(\bw\otimes\bw-\D)\dx\dt
 &=\int_{\TT\times\TT^2}\varphi(\bw\otimes\bw-\zeta_N^2\D-\Tens_N)\dx\dt\\
 &{}+\int_{\TT\times\TT^2}\varphi\Tens_N\dx\dt
       -\int_{\TT\times\TT^2} Z_N\partial_t(\varphi\D)\dx\dt ,\\
 \left|\int_{\TT\times\TT^2}\varphi(\bw\otimes\bw-\D)\dx\dt\right|
 &\le(\epsilon/4+C/N)\|\varphi\|_{C^1(\TT\times\TT^2)} .
 \end{aligned}
\]
Setting $\varphi=1$ and taking the trace yields
\[
 \|\bw\|_{L^2(\TT\times\TT^2)}^2
 \le\int_{\TT\times\TT^2}\tr\D\dx\dt+\sqrt2(\epsilon/4+C/N) .
\]

\Needspace{9\baselineskip}
\par\smallskip\noindent\textbf{Choice of phase shift.}\enspace\ignorespaces
All estimates so far are uniform in $\xi$. Write $\bw^\xi$ for the velocity in \eqref{eq:stream_id} with the same phase shift $\xi$ in every direction. At fixed $(t,\bx)$, translation invariance gives
\[
 \begin{aligned}
 \|\bw^\xi(t,\bx)\|_{L^s(\TT,\dd\xi)}
 &\le C|\zeta_N(t)|\bigl(\|\psi_N'\|_{L^s(\TT)}
                         +N^{-1}\|\psi_N\|_{L^s(\TT)}\bigr)+C/N\\
 &\le C\bigl(N^{-2}|\zeta_N(t)|+N^{-1}\bigr).
 \end{aligned}
\]
By Jensen's inequality and Fubini's theorem,
\[
 \begin{aligned}
 &\int_\TT\|\bv\otimes\bw^\xi\|_{L^1(\TT;L^s(\TT^2;\RR^{2\times2}))}\,\dd\xi\\
 \le{}&\int_\TT\left(\int_{\TT^2}|\bv(t,\bx)|^s
          \|\bw^\xi(t,\bx)\|_{L^s(\TT,\dd\xi)}^s\dx\right)^{1/s}\dt\\
 \le{}&C\int_\TT\bigl(N^{-2}|\zeta_N(t)|+N^{-1}\bigr)
              \|\bv(t)\|_{L^s(\TT^2)}\dt
 \le\frac CN\|\bv\|_{L^2(\TT\times\TT^2)} .
 \end{aligned}
\]
Fix a shift $\xi$ for which the integrand in the first line is at most its average. The same bound holds for $\bw^\xi\otimes\bv$.

\par\smallskip\noindent\textbf{The stress error.}\enspace\ignorespaces
Set
\begin{equation}\label{eq:shear_residual}
 \begin{aligned}
 \R={}&2\sym\bw_{\mathrm{sh}}-\opA\partial_t\bw_{\mathrm{sh}}
       +Z_N(\partial_t-\Delta)\Q\\
 &{}+\zeta_N^2\D+\Tens_N-\bw\otimes\bw
       -\bv\otimes\bw-\bw\otimes\bv .
 \end{aligned}
\end{equation}
Identity \eqref{eq:time_correction} and $\Div\Tens_N=\bzero$ in \eqref{eq:airy_shear} give \eqref{eq:rough_id}.

By \eqref{eq:airy_error} and the bounds above, the stress in \eqref{eq:shear_residual} satisfies
\[
 \|\R\|_{L^1(\TT;L^s(\TT^2))}+\|\bw\|_{L^1(\TT\times\TT^2)}<\epsilon/4+C/N .
\]
Taking $N$ sufficiently large and setting $\zeta=\zeta_N$ gives \eqref{eq:2d_small_moment} and \eqref{eq:2d_p_bounds}.
\end{proof}

\subsection{Removal of the stress error}\label{sub:elim}

The error $\R$ in Lemma~\ref{lem:2d_rough_shear} may have negative eigenvalues. At the next step we build the shear flows from a mollification of $\R+|\R|\Id$ and subtract the mollification of $|\R|$ from the pressure.
We allow an arbitrary distribution $\bfv$ on the right of the momentum equation. After extension to the torus, the data need only solve the unforced equation on the open set of interest.

\begin{proposition}[{Velocity and pressure estimates for the removal of the stress}]\label{prop:2d_elim}
Let $\mathrm{Pic}(\TT^2)$ be as in \eqref{eq:graph}. Given a vector distribution $\bfv$ on $\TT\times\TT^2$, let $\bv_1\in L^2(\TT\times\TT^2;\RR^2)$, $p_1\in L^1(\TT\times\TT^2)$ and $\R_1\in L^1(\TT;\mathrm{Pic}(\TT^2))$ satisfy
\begin{equation}\label{eq:forced_eq}
 (\partial_t-\Delta)\bv_1+\Div(\bv_1\otimes\bv_1+\R_1)+\nabla p_1=\bfv .
\end{equation}
Set $\delta=\|\R_1\|_{L^1(\TT\times\TT^2)}$. There exist $\bv\in L^2(\TT\times\TT^2;\RR^2)$ and $p\in L^1(\TT\times\TT^2)$ such that
\[
 (\partial_t-\Delta)\bv+\Div(\bv\otimes\bv)+\nabla p=\bfv,\qquad
 \Div\bv=\Div\bv_1 ,
\]
and
\begin{equation}\label{eq:2d_elim_bounds}
 \|\bv-\bv_1\|_{L^2(\TT\times\TT^2)}\le4\sqrt\delta,\qquad
 \|p-p_1\|_{L^1(\TT\times\TT^2)}\le 2\delta+2\|\opP\R_1\|_{L^1(\TT\times\TT^2)}.
\end{equation}
In particular, $(\bv,p)$ is a weak solution on any open set where $\bfv=\bzero$ and $\Div\bv_1=0$.
\end{proposition}

\begin{proof}
We may assume $\delta>0$. Fix $1<s<2$ and let $\delta_k=4^{1-k}\delta$.
We keep $\bfv$ and $\Div\bv_1$ fixed and require
\[
 \|\R_1\|_{L^1(\TT\times\TT^2)}=\delta_1,\qquad
 \|\R_k\|_{L^1(\TT\times\TT^2)}+\|\opP\R_k\|_{L^1(\TT\times\TT^2)}\le\delta_k\quad(k\ge2).
\]
At the first step we need only finiteness of $\|\opP\R_1\|_{L^1(\TT\times\TT^2)}$.

Since convolution commutes with $\opP$, at step $k$ we can choose a smooth nonnegative space-time mollifier $\eta_k$ of integral one such that
$\|\R_k-\R_k*\eta_k\|_{L^1(\TT;\mathrm{Pic}(\TT^2))}<\delta_k/8$. Set
\[
 \rho_k=|\R_k|*\eta_k,\qquad
 \D_k=(\R_k+|\R_k|\Id)*\eta_k,\qquad
 q_k=(\opP\R_k+|\R_k|)*\eta_k .
\]
Then $\D_k\ge\Zero$, $\Delta q_k=\Dtwo\D_k$ and
\[
 \begin{gathered}
 \|\rho_k\|_{L^1(\TT\times\TT^2)}=\|\R_k\|_{L^1(\TT\times\TT^2)}\le\delta_k,\qquad
 \int_{\TT\times\TT^2}\tr\D_k\dx\dt\le(\sqrt2+2)\delta_k,\\
 \|q_k\|_{L^1(\TT\times\TT^2)}\le\|\opP\R_k\|_{L^1(\TT\times\TT^2)}+\|\R_k\|_{L^1(\TT\times\TT^2)} .
 \end{gathered}
\]
Apply Lemma~\ref{lem:2d_rough_shear} to $\bv_k,\D_k,q_k$ with $\epsilon_k=\delta_k/(8C_s)$, and denote the resulting fields by $\bw_k,\zeta_k,\R_k^{\mathrm{sh}}$. Let
\[
 \begin{gathered}
 \bv_{k+1}=\bv_k+\bw_k,\qquad
 \R_{k+1}=\R_k-\R_k*\eta_k+\R_k^{\mathrm{sh}},\\
 p_{k+1}=p_k-\rho_k+(1-\zeta_k^2)q_k .
 \end{gathered}
\]
The divergence is unchanged since $\Div\bw_k=0$. By $\D_k=\R_k*\eta_k+\rho_k\Id$ and \eqref{eq:rough_id}, \eqref{eq:forced_eq} holds at step $k+1$.
By \eqref{eq:graph_embed},
\[
 \|\R_{k+1}\|_{L^1(\TT;\mathrm{Pic}(\TT^2))}<\delta_k/8+C_s\epsilon_k=\delta_{k+1}.
\]
Retaining the spatial mean of $\rho_k$ in $q_k=(\opP\R_k)*\eta_k+\rho_k$ gives
\[
 p_{k+1}-p_k
 =-\rho_k+(1-\zeta_k^2)q_k =(\opP\R_k)*\eta_k-\zeta_k^2q_k .
\]
By \eqref{eq:2d_small_moment} and \eqref{eq:2d_p_bounds},
\[
 \begin{aligned}
 \|\bw_k\|_{L^2(\TT\times\TT^2)}^2
 &\le(\sqrt2+2)\delta_k+2\epsilon_k<4\delta_k,\\
 \|p_{k+1}-p_k\|_{L^1(\TT\times\TT^2)}&\le 2\|\opP\R_k\|_{L^1(\TT\times\TT^2)}+\|\R_k\|_{L^1(\TT\times\TT^2)}+\epsilon_k .
 \end{aligned}
\]
Thus $\bv_k$ and $p_k$ converge strongly in $L^2(\TT\times\TT^2;\RR^2)$ and $L^1(\TT\times\TT^2)$, respectively. Estimate \eqref{eq:2d_elim_bounds} follows from
\[
 \sum_{k\ge1}\sqrt{\delta_k}=2\sqrt\delta,
\]
\[
 \begin{aligned}
 \sum_{k\ge1}\|p_{k+1}-p_k\|_{L^1(\TT\times\TT^2)}
 &\le 2\|\opP\R_1\|_{L^1(\TT\times\TT^2)}+\delta
       +2\sum_{k\ge2}\delta_k+\sum_{k\ge1}\epsilon_k\\
 &\le 2\|\opP\R_1\|_{L^1(\TT\times\TT^2)}
       +\left(1+\tfrac23+\tfrac16\right)\delta .
 \end{aligned}
\]

The tensors $\bv_k\otimes\bv_k$ converge strongly in $L^1(\TT\times\TT^2;\Sym^2)$ and $\R_k$ tends to zero in the same space. Passing to the limit proves the proposition.
\end{proof}

\subsection{Recovery under the three pressure conditions}\label{sub:recover}

\begin{proof}[{Proof of Theorem~\ref{thm:2d_class} (continued)}]
Fix $U_0\Subset U_1\Subset U$. Replace the sets by their preimages under $\Phi_\lambda$ in \eqref{eq:rescale}, with $\Phi_\lambda^{-1}(\overline{U_1})\subset(0,1)^3$. We suppress the scaling parameter.
The auxiliary pressure in \eqref{eq:kin_pressure} scales in the same way as the physical pressure.
Choose $\chi,\beta\in C_c^\infty(U_1)$ with values in $[0,1]$, $\chi=1$ near $\overline{U_0}$ and $\beta=1$ near $\supp\chi$.
Extend all data compactly supported in $U_1$ by zero to the space-time torus.

\par\smallskip\noindent\textbf{Recovery from a square-integrable velocity and a smooth positive semidefinite stress.}\enspace\ignorespaces
Suppose that the periodic fields $\bv_j\in L^2(\TT\times\TT^2;\RR^2)$, $P_j\in L^1(\TT\times\TT^2)$ and $\R_j\in L^1(\TT;\mathrm{Pic}(\TT^2))$, together with smooth periodic $\D_j\ge\Zero$ and $q_j$, satisfy on $U_0$
\begin{equation}\label{eq:prepared}
 \begin{gathered}
 (\partial_t-\Delta)\bv_j+\Div(\bv_j\otimes\bv_j+\D_j+\R_j)+\nabla P_j=\bzero,\\
 \Div\bv_j=0,\qquad \Delta q_j=\Dtwo\D_j .
 \end{gathered}
\end{equation}
Assume also that
\[
 \begin{gathered}
 \bv_j\to\bu\ \text{in }L^2(U_0),\qquad
 \D_j\weakstar\bmu\ \text{in }\MM_{\loc}(U_0;\Sym^2),\\
 \sup_j\int_{\TT\times\TT^2}\tr\D_j\dx\dt<\infty,\qquad
 \|\R_j\|_{L^1(\TT;\mathrm{Pic}(\TT^2))}\to0 .
 \end{gathered}
\]
Fix $1<s<2$ and let $\epsilon_j\downarrow0$. For each $j$, first fix $\bv_j,\D_j,q_j$, then apply Lemma~\ref{lem:2d_rough_shear} with error $\epsilon_j$ to obtain $\bw_j,\zeta_j,\R_j^{\mathrm{sh}}$.
Adding \eqref{eq:rough_id} to \eqref{eq:prepared} yields the velocity $\bv_j+\bw_j$, pressure $P_j+(1-\zeta_j^2)q_j$ and stress error $\R_j+\R_j^{\mathrm{sh}}$.
For these three fields the left-hand side of \eqref{eq:forced_eq} defines a distribution $\bfv$ on the entire torus that vanishes on $U_0$. Moreover,
\[
 \|\R_j+\R_j^{\mathrm{sh}}\|_{L^1(\TT;\mathrm{Pic}(\TT^2))}
 \le\|\R_j\|_{L^1(\TT;\mathrm{Pic}(\TT^2))}+C_s\epsilon_j\to0 .
\]
Proposition~\ref{prop:2d_elim} and \eqref{eq:2d_p_bounds} now give weak solutions $(\bu_j,p_j)$ on $U_0$ with
\begin{equation}\label{eq:recovered_pressure}
 \begin{aligned}
 \|\bu_j-\bv_j-\bw_j\|_{L^2(U_0)}&\to0,\\
 \|p_j-P_j-(1-\zeta_j^2)q_j\|_{L^1(U_0)}&\to0,\\
 (1-\zeta_j^2)q_j&\to0\quad\text{in }\DD'(U_0).
 \end{aligned}
\end{equation}

By \eqref{eq:2d_small_moment} and the uniform bound on $\int_{\TT\times\TT^2}\tr\D_j\dx\dt$,
\[
 \begin{gathered}
 \bw_j\rightharpoonup\bzero\quad\text{in }L^2(U_0),\qquad
 \bw_j\to\bzero\quad\text{in }L^r(U_0)\quad(1\le r<2),\\
 \bw_j\otimes\bw_j\weakstar\bmu\quad\text{in }\MM_{\loc}(U_0;\Sym^2).
 \end{gathered}
\]
For $\varphi\in C_c(U_0)$,
\[
 \int_{U_0}\varphi\,\bv_j\otimes\bw_j\dx\dt
 =\int_{U_0}\varphi\,\bu\otimes\bw_j\dx\dt+o(1)\to\Zero ,
\]
and likewise for the transpose. Together with \eqref{eq:recovered_pressure} this proves \eqref{eq:rec_conv}.

\par\smallskip\noindent\textbf{Choice of the pressure in the shear flows.}\enspace\ignorespaces
We first treat Theorem~\ref{thm:2d_class}(1) and (2). In both cases we keep the original background velocity. Choose an open set $V$ with $\supp\chi\Subset V\Subset U_1$ and $\beta=1$ on $V$. For now suppose that $p_{\bu}\in L^1(\TT\times\TT^2)$ solves \eqref{eq:kin_pressure} on $V$. We construct such a pressure below from solutions on interior cylinders. Set
\[
 c=\chi(p-p_{\bu})\in L^1(\TT\times\TT^2).
\]
Choose $\overline{U_0}\subset W\Subset V$ with $\chi=1$ on $W$. Then $\Dtwo(\chi\bmu+c\Id)=0$ on $W$.
Convolve $\chi\bmu$ and $c$ with the same product kernel $\eta_{\sigma_j}(\bx)\vartheta_{\tau_j}(t)$, obtaining smooth fields $\D_j,c_j$. Provided $\overline{U_0}-\supp(\eta_{\sigma_j}\vartheta_{\tau_j})\subset W$, we have
\[
 \Dtwo\D_j+\Delta c_j=
 \bigl(\Dtwo(\chi\bmu+c\Id)*_x\eta_{\sigma_j}\bigr)*_t\vartheta_{\tau_j}=0
 \qquad\text{in }U_0 .
\]

Thus we may take $q_j=-c_j$ in \eqref{eq:prepared}. With $P_j=p_{\bu}+c_j$ we obtain
\begin{equation}\label{eq:compensation}
 P_j+(1-\zeta_j^2)q_j
 =p_{\bu}+c_j-(1-\zeta_j^2)c_j
 =p_{\bu}+\zeta_j^2c_j .
\end{equation}
In part (1), \eqref{eq:div2_balance} and \eqref{eq:div2_zero} allow us to take $p_{\bu}=\beta p$, so $c=0$.

\par\smallskip\noindent\textbf{Conditions for regularization.}\enspace\ignorespaces
To apply Proposition~\ref{prop:reg} to $\chi\bmu+c\Id$, we seek $\HH=\HH_t(\bx)\,\dd\bx\,\dd\nu(t)$ such that
\[
 \Div\HH=\Div(\chi\bmu+c\Id),\qquad
 \int_\TT\|\HH_t\|_{\mathrm{Pic}(\TT^2)}\,\dd\nu(t)<\infty .
\]
In part (1), $\bmu$ may have a singular part. Since $\Dtwo\bmu=0$, Corollary~\ref{cor:lift} and \eqref{eq:graph_embed} give the required $\HH$.

In part (2), $\M$ and $p$ are locally integrable, so we take $\dd\nu=\dd t$. The auxiliary pressures on different cylinders need not agree on the overlaps.
Cover $\supp\beta$ by finitely many cylinders $I_i\times\Omega_i\Subset U_1$ and choose subordinate nonnegative smooth cutoffs $\xi_i$ with $\sum_i\xi_i=\beta^2$. On each cylinder choose $p_{\bu,i}\in L^1(I_i\times\Omega_i)$ solving \eqref{eq:kin_pressure}.
Set $\F_i=\bu\otimes\bu+p_{\bu,i}\Id$. Testing \eqref{eq:kin_pressure} with products of time test functions and a countable dense family of spatial test functions gives $\Dtwo\F_i(t)=0$ on $\Omega_i$ for almost every $t\in I_i$. By \eqref{eq:ql_l32},
\[
 \int_{I_i}\|\opP(\xi_i(t)\F_i(t))\|_{L^{3/2}(\TT^2)}\dt
 \le C_{\xi_i}\|\F_i\|_{L^1(I_i\times\Omega_i)} .
\]
Consequently,
\[
 p_{\bu}=-\opP\bigl((\beta\bu)\otimes(\beta\bu)\bigr) =\sum_i\bigl(\xi_ip_{\bu,i}-\overline{\xi_ip_{\bu,i}}
                         -\opP(\xi_i\F_i)\bigr)\in L^1(\TT\times\TT^2) .
\]
Since $\beta=1$ on $V$, we have $\Delta p_{\bu}=-\Dtwo(\bu\otimes\bu)$ on $V$.

Put $\chi_i=\chi\xi_i$ and $\SSS_i=\bmu+(p-p_{\bu,i})\Id$ on $I_i\times\Omega_i$. Since $\sum_i\chi_i=\chi\beta^2=\chi$,
\begin{equation}\label{eq:local_stress}
 \chi\bmu+c\Id=\sum_i\chi_i\SSS_i+g\Id,\qquad
 g=\sum_i\chi_i(p_{\bu,i}-p_{\bu})\in L^1(\TT\times\TT^2).
\end{equation}
By \eqref{eq:div2_balance} and \eqref{eq:kin_pressure}, $\Dtwo\SSS_i=0$ on $I_i\times\Omega_i$. As for $\F_i$, we obtain $\Dtwo\SSS_i(t)=0$ on $\Omega_i$ for almost every $t\in I_i$. By \eqref{eq:cutoff_div2} and \eqref{eq:ql_l32},
\[
 \begin{aligned}
 \opP(\chi_i(t)\SSS_i(t))
 &=2\Delta^{-1}\Div(\SSS_i(t)\nabla\chi_i(t))
      -\Delta^{-1}(\SSS_i(t):\nabla^2\chi_i(t)),\\
 \|\opP(\chi_i(t)\SSS_i(t))\|_{L^{3/2}(\TT^2)}
 &\le C_{\chi_i}\|\SSS_i(t)\|_{L^1(\Omega_i)} .
 \end{aligned}
\]
The right side of the first identity is a sum of convolutions with $G,\nabla G\in L^{3/2}(\TT^2)$ and is therefore strongly measurable in $L^{3/2}(\TT^2)$. By \eqref{eq:graph},
\begin{equation}\label{eq:local_graph}
 \bigl(\chi_i(t)\SSS_i(t)\bigr)_{t\in I_i}
 \in L^1(I_i;\mathrm{Pic}(\TT^2)) .
\end{equation}
Extend each $\chi_i\SSS_i$ by zero. Since $\opP(g\Id)=g-\overline g$, \eqref{eq:local_stress} allows us to take
\[
 \HH=\chi\bmu+c\Id=\sum_i\chi_i\SSS_i+g\Id\in L^1(\TT;\mathrm{Pic}(\TT^2)).
\]

\par\smallskip\noindent\textbf{Velocity correction and pressure limits.}\enspace\ignorespaces
In both cases apply Proposition~\ref{prop:reg} with $\Tens=\chi\bmu+c\Id$ and $\delta=\epsilon_j$.
Mollifying $\chi\bmu$ and $c$ separately with the resulting pair of kernels gives
\[
 \begin{gathered}
 \D_j\ge\Zero,\quad \D_j\weakstar\chi\bmu,\quad
 \int_{\TT\times\TT^2}\tr\D_j\dx\dt=\int_{\TT\times\TT^2}\chi\,\dd(\tr\bmu),\\
 c_j\to c\quad\text{in }L^1(\TT\times\TT^2),\qquad \|c_j\|_{L^1(\TT\times\TT^2)}\le \|c\|_{L^1(\TT\times\TT^2)}.
 \end{gathered}
\]
The same proposition yields $\bz_j,\E_j$ with $\|\bz_j\|_{L^2(\TT;C^1(\TT^2))}+\|\E_j\|_{L^1(\TT;\mathrm{Pic}(\TT^2))}<\epsilon_j$.
By \eqref{eq:reg_balance}, on $U_0$ we have $\Div\bz_j=0$, $\Dtwo(\D_j+c_j\Id)=0$ and
\[
 (\partial_t-\Delta)\bz_j+
 \Div\bigl(\D_j+c_j\Id+\E_j-(\chi\bmu+c\Id)\bigr)=\bzero .
\]
Set
\[
 \begin{aligned}
 \bv_j&=\beta\bu+\bz_j,\qquad P_j=p_{\bu}+c_j,\qquad q_j=-c_j,\\
 \R_j&=\E_j-(\beta\bu)\otimes\bz_j-\bz_j\otimes(\beta\bu)-\bz_j\otimes\bz_j .
 \end{aligned}
\]
On $U_0$, identifying functions with their associated measures, we have
\[
 \bu\otimes\bu+\chi\bmu+c\Id+p_{\bu}\Id=\M+p\Id .
\]
Hence \eqref{eq:prepared} holds. By \eqref{eq:graph_embed},
\[
 \|\R_j-\E_j\|_{L^1(\TT;\mathrm{Pic}(\TT^2))}
 \le C_s\bigl(2\|\beta\bu\|_{L^2(\TT\times\TT^2)}\|\bz_j\|_{L^2(\TT;L^\infty(\TT^2))}
                 +\|\bz_j\|_{L^2(\TT;L^\infty(\TT^2))}^2\bigr)\to0 .
\]
In part (1), $c=0$, so \eqref{eq:recovered_pressure} and \eqref{eq:compensation} give $p_j\to p$ in $L^1(U_0)$.
In part (2), $P_j=p_{\bu}+c_j\to p$ in $L^1(U_0)$, so \eqref{eq:recovered_pressure} gives $p_j\to p$ in $\DD'(U_0)$. By \eqref{eq:compensation} and \eqref{eq:2d_p_bounds},
\[
 \|p_j\|_{L^1(U_0)}
 \le \|p_{\bu}\|_{L^1(\TT\times\TT^2)}+\|\zeta_j^2 c_j\|_{L^1(\TT\times\TT^2)}+o(1) \le \|p_{\bu}\|_{L^1(\TT\times\TT^2)}+\|c\|_{L^1(\TT\times\TT^2)}+o(1).
\]
Thus $\sup_j\|p_j\|_{L^1(U_0)}<\infty$, and distributional convergence gives $p_j\weakstar p$ in $\MM_{\loc}(U_0)$. This proves sufficiency in Theorem~\ref{thm:2d_class}(1) and (2).

\par\smallskip\noindent\textbf{Direct mollification for distributional convergence of the pressure.}\enspace\ignorespaces
Assume only that $(\bu,\M,p)$ is a relaxed solution with $p\in\DD'(U)$.
Take $\tau_j\downarrow0$ with $\tau_j<\dist(\supp\chi,\partial U_1)$.
Near $\supp\chi$ convolve the three fields with the same smooth nonnegative even kernel $\eta_j$ supported in the space-time ball $B_{\tau_j}$ and normalized by $\int_{\RR\times\RR^2}\eta_j\dx\dt=1$. Write $\bu^{(j)},\M^{(j)},p^{(j)}$ for the resulting fields.
Let
\[
 \begin{aligned}
 \bv_j&=\chi\bu^{(j)},\qquad P_j=\chi p^{(j)},\qquad \R_j=\Zero,\\
 \D_j&=\chi\bigl(\M^{(j)}-\bu^{(j)}\otimes\bu^{(j)}\bigr),\\
 q_j&=-P_j-\opP\bigl(\chi\bu^{(j)}\otimes\bu^{(j)}\bigr).
 \end{aligned}
\]
By Jensen's inequality,
\[
 \D_j=\chi\bigl(\bmu*\eta_j+(\bu\otimes\bu)*\eta_j
                    -\bu^{(j)}\otimes\bu^{(j)}\bigr)\ge\Zero,\qquad
 \int_{\TT\times\TT^2}\tr\D_j\dx\dt\le(\tr\M)(U_1).
\]
Convolution preserves the linear equations, and $\Dtwo(\M^{(j)}+p^{(j)}\Id)=0$ gives $\Delta q_j=\Dtwo\D_j$ on $U_0$. This proves \eqref{eq:prepared}.
Also $\bv_j\to\bu$ in $L^2(U_0)$ and $\D_j\weakstar\bmu$ in $\MM_{\loc}(U_0;\Sym^2)$.
For each fixed $j$ choose the shear flows of Lemma~\ref{lem:2d_rough_shear}. For $\varphi\in C_c^\infty(U_0)$, \eqref{eq:recovered_pressure} gives
\[
 \langle p_j-p,\varphi\rangle
 =\int_{U_0}(p_j-P_j)\varphi\dx\dt
   +\langle p,\eta_j*\varphi-\varphi\rangle
 \longrightarrow0 .
\]
This requires no uniform bound on $q_j$.
Conversely, in any dimension $n\ge2$, \eqref{eq:rec_conv} and distributional convergence of the pressures suffice for passage to the limit in \eqref{eq:NS_lin_weak}. Weak lower semicontinuity as in Section~\ref{sub:heat} gives $\bmu\ge\Zero$. Since $U_0$ was arbitrary, this proves Theorem~\ref{thm:2d_class}(3).

Finally, the inverse transformation following \eqref{eq:rescale} returns each sequence to the original domain.
\end{proof}

\section{Weak closure and compactly supported solutions in~higher~dimensions}\label{sec:higher_dim}

Let $n\ge3$. We first construct stationary periodic pipe flows whose second moment approximates a prescribed positive semidefinite matrix while the symmetric stress $\Tens$ sustaining the flows is arbitrarily small in $L^1(\TT^n)$.
In localizing the perturbation to a given open set, we require that the pressure remain unchanged and that the flux increment have zero spatial integral at each time.

\subsection{Pipe flows and logarithmic dipoles}\label{sub:pipes}

On $\TT^n$ consider a smooth velocity $\bw$ and a smooth symmetric stress $\Tens$, both of mean zero, satisfying
\begin{equation}\label{eq:stat_conc}
 \Div\bw=0,\qquad \Div(\bw\otimes\bw)=\bzero,\qquad
 \Div\Tens=\Delta\bw .
\end{equation}
An axial flow along a closed geodesic satisfies the first two identities if the axial velocity depends only on the transverse coordinates.
Daneri and Sz\'ekelyhidi \cite{DaneriSzekelyhidi2017} used such Mikado flows to realize prescribed positive definite stresses. For pipe flows concentrated in the transverse variables in the transport and stationary Navier-Stokes equations, see \cite{ModenaSzekelyhidi2018,Luo2019}.
The simplest choice for the third identity is $\Tens=2\sym\bw$.
Compressing a fixed smooth transverse profile to radius $r$ with $\|\bw\|_{L^2(\TT^n)}=1$ gives
\[
 \|\nabla\bw\|_{L^1(\TT^n)}\asymp r^{n-1}r^{-(n-1)/2}r^{-1}
 =r^{(n-3)/2}.
\]
In three dimensions shrinking the pipe alone cannot make this quantity tend to zero.

\begin{lemma}[{Second moments and viscous stresses of stationary pipe flows}]\label{lem:profiles}
Let $n\ge3$, $\M_0\in\Sym^n_+$, $1\le s<2$ and $\sigma>0$. There exist smooth mean-zero periodic fields satisfying \eqref{eq:stat_conc} and
\begin{equation}\label{eq:profiles_bound}
 \left|\int_{\TT^n}\bw\otimes\bw\dx-\M_0\right|
       +\|\bw\|_{L^s(\TT^n)}+\|\Tens\|_{L^1(\TT^n)}\le\sigma .
\end{equation}
If $\M_0=\bnu\otimes\bnu$ with $\bnu=\bk/|\bk|$ and $\bk\in\ZZ^n\setminus\{\bzero\}$, the second moment can equal $\M_0$ exactly, with both fields supported in any given tubular neighborhood of the closed geodesic $\RR\bnu\bmod\ZZ^n$.
\end{lemma}

\begin{proof}
\par\smallskip\noindent\textbf{Periodization of a single pipe.}\enspace\ignorespaces
Choose the primitive integer vector $\bk$ in the direction $\bnu$ and let $\pi_\perp$ be the orthogonal projection onto $\bnu^\perp$. For $\bmvec\in\ZZ^n\setminus\ZZ\bk$,
\[
 |\bk|^2|\pi_\perp\bmvec|^2
 =|\bk|^2|\bmvec|^2-(\bk\cdot\bmvec)^2\in\ZZ_{\ge1} .
\]
Choose $0<r_0\le1/(3|\bk|)$ so that the pipe of radius $r_0$ lies in the given neighborhood. Define
\[
 \mathcal E_{\bnu}\colon C_c^\infty(B_{r_0}\cap\bnu^\perp)\longrightarrow C^\infty(\TT^n),\qquad (\mathcal E_{\bnu}\phi)(\bx)=
 \sum_{[\bmvec]\in\ZZ^n/\ZZ\bk}
      \phi\bigl(\pi_\perp(\bx-\bmvec)\bigr).
\]
The summands have disjoint supports and the periodic function is constant along the axis.
Unfolding the integral on $\RR^n/\ZZ\bk$, where the axial period has length $|\bk|$, gives
\begin{equation}\label{eq:unfold}
 \int_{\TT^n}\mathcal E_{\bnu}\phi\dx=|\bk|\int_{\bnu^\perp}\phi\dy,\qquad
 \|\mathcal E_{\bnu}\phi\|_{L^p(\TT^n)}^p=|\bk|\int_{\bnu^\perp}|\phi|^p\dy
 \quad(1\le p<\infty).
\end{equation}

\par\smallskip\noindent\textbf{Dimensions four and higher.}\enspace\ignorespaces
In the unit ball of $\bnu^\perp$, take $\phi_0\in C_c^\infty(B_1)$ with $\int_{B_1}\phi_0\dy=0$ and $\int_{B_1}\phi_0^2\dy=1$. For $0<r\le r_0$ set
\[
 \phi_r(\by)=\frac{\phi_0(\by/r)}{\sqrt{|\bk|r^{n-1}}},\qquad
 \bw=(\mathcal E_{\bnu}\phi_r)\bnu,\qquad
 \Tens=2\sym\bw.
\]
By \eqref{eq:unfold} the second moment equals $\bnu\otimes\bnu$. With $C$ depending only on $n,s,\bk,\phi_0$ we have
\[
 \|\bw\|_{L^s(\TT^n)}\le C r^{(n-1)(1/s-1/2)},\qquad
 \|\Tens\|_{L^1(\TT^n)}\le C r^{(n-3)/2}.
\]

\par\smallskip\noindent\textbf{The stress correction in three dimensions.}\enspace\ignorespaces
Fix a unit vector $\btau$ in $\bnu^\perp$. With $G_\delta$ from Remark~\ref{rem:log_profile}, set
\[
 \psi_\delta(\by)=G_\delta(2\by/r_0),\qquad
 \Q_\delta=(\mathcal E_{\bnu}\psi_\delta)
       (\bnu\otimes\btau+\btau\otimes\bnu).
\]
By axial invariance,
\[
 \begin{aligned}
 \bw_\delta=\Div\Q_\delta
  &=(\mathcal E_{\bnu}\partial_{\btau}\psi_\delta)\bnu,\\
 \Tens_\delta=\Delta\Q_\delta
  &=(\mathcal E_{\bnu}\Delta\psi_\delta)
               (\bnu\otimes\btau+\btau\otimes\bnu).
 \end{aligned}
\]
Both fields have mean zero and satisfy \eqref{eq:stat_conc}.
Since $\tr\Q_\delta=0$ and $\Dtwo\Q_\delta=0$, equations \eqref{eq:B} and \eqref{eq:beltrami} give
\begin{equation}\label{eq:dipole_cancel}
 \begin{gathered}
 \Tens_\delta=2\sym\bw_\delta+\opB\Q_\delta
             =2\sym\bw_\delta-\inc\Q_\delta,\\
 \Div\opB\Q_\delta=\bzero,\qquad \tr\opB\Q_\delta=0 .
 \end{gathered}
\end{equation}
On the rescaled cross section write $\bz=2\by/r_0$ and $r=|\bz|$. For $0<r\le1$ the radial and tangential eigenvalues of $\nabla^2G_\delta(\bz)$ are
\[
 \lambda_r=\frac{\delta^2-r^2}{(r^2+\delta^2)^2},\qquad
 \lambda_\theta=\frac{1}{r^2+\delta^2},\qquad
 \lambda_r+\lambda_\theta=\frac{2\delta^2}{(r^2+\delta^2)^2}.
\]
For $2\delta\le R\le1/2$, along every ray we have
\[
 \begin{aligned}
 \int_R^{2R}|\nabla^2G_\delta\,\btau|\,r\,\dd r
 &\ge\int_R^{2R}|\lambda_r|\,r\,\dd r
 \ge \frac{12}{25}\log 2 ,\\
 \int_R^{2R}\Delta G_\delta\,r\,\dd r
 &=\frac{3\delta^2R^2}{(4R^2+\delta^2)(R^2+\delta^2)}
 \le\frac{3\delta^2}{4R^2}.
 \end{aligned}
\]
Also $|\nabla^2G_\delta\,\btau|\le\lambda_\theta$ on $B_1$.

By \eqref{eq:unfold} and \eqref{eq:log_profile}, with $\bk,r_0,s$ fixed and $\delta\downarrow0$,
\[
 \begin{aligned}
 \|\bw_\delta\|_{L^2(\TT^3)}^2
 &=|\bk|\,\|\partial_{\btau}G_\delta\|_{L^2(\RR^2)}^2
   =\pi|\bk|\log(1/\delta)+O(1),\\
 \|\bw_\delta\|_{L^s(\TT^3)}
 &=|\bk|^{1/s}(r_0/2)^{2/s-1}\|\partial_{\btau}G_\delta\|_{L^s(\RR^2)}\le C,\\
 \|2\sym\bw_\delta\|_{L^1(\TT^3)}
 &=\sqrt2\,|\bk|\,\|\nabla^2G_\delta\,\btau\|_{L^1(\RR^2)}
   \asymp\log(1/\delta),\\
 \|\Tens_\delta\|_{L^1(\TT^3)}&=\sqrt2\,|\bk|\,\|\Delta G_\delta\|_{L^1(\RR^2)}\le C .
 \end{aligned}
\]
Set $(\bw,\Tens)=(\bw_\delta,\Tens_\delta)/\|\bw_\delta\|_{L^2(\TT^3)}$. Then
\[
 \begin{gathered}
 \int_{\TT^3}\bw\otimes\bw\dx=\bnu\otimes\bnu,\\
 \|\bw\|_{L^s(\TT^3)}+\|\Tens\|_{L^1(\TT^3)}\le\frac C{\sqrt{\log(1/\delta)}},\qquad
 \|2\sym\bw\|_{L^1(\TT^3)}\asymp\sqrt{\log(1/\delta)} .
 \end{gathered}
\]

\par\smallskip\noindent\textbf{Superposition of pipes.}\enspace\ignorespaces
Take the zero fields if $\M_0=\Zero$. Otherwise, by the spectral decomposition and density of rational directions, choose finitely many positive $c_l$ and rational directions $\bnu_l$ such that
\[
 \left|\sum_l c_l\bnu_l\otimes\bnu_l-\M_0\right|\le\sigma/2 .
\]
Denote the corresponding closed geodesics by $\Gamma_l$. The difference set $\Gamma_i-\Gamma_l$ is a smooth image of a two-dimensional torus and has measure zero for $n\ge3$.
Choose $\bx_l\notin\bigcup_{i<l}(\bx_i+\Gamma_i-\Gamma_l)$ successively, so that the translated geodesics are disjoint.
In disjoint tubular neighborhoods take the rank-one profiles above with
\[
 \|\bw_l\|_{L^s(\TT^n)}+\|\Tens_l\|_{L^1(\TT^n)}
 \le\frac{\sigma}{2\sum_i\sqrt{c_i}} .
\]
Set $(\bw,\Tens)=\sum_l\sqrt{c_l}(\bw_l,\Tens_l)$. Disjointness of the supports gives
\[
 \bw\otimes\bw=\sum_l c_l\bw_l\otimes\bw_l,\qquad
 \int_{\TT^n}\bw\otimes\bw\dx=\sum_l c_l\bnu_l\otimes\bnu_l .
\]
This proves \eqref{eq:stat_conc} and \eqref{eq:profiles_bound}.
\end{proof}

\begin{comparison}[{The logarithmic dipole and the Beltrami stress potential}]
Zhao \cite[Proposition 5.2, (5.15) to (5.19)]{Zhao2026} constructed three-dimensional periodic pipe flows with fixed second moment and viscous stress tending to zero in $L^1(\TT^3)$. For the profile above, \eqref{eq:dipole_cancel} connects this estimate to Proposition~\ref{prop:transverse}. The correction $-\inc\Q_\delta$ removes the logarithmic loss from the Hessian while leaving both the viscous force and the trace of the stress unchanged. We next use the same stress potential to localize time-dependent perturbations.
\end{comparison}

\subsection{Localization by differential potentials}\label{sub:potentials}

Multiplying a periodic pipe flow by a cutoff introduces errors in both the divergence constraint and the momentum equation. Following the construction of compactly supported perturbations by De Lellis and Sz\'ekelyhidi \cite[Lemma 3.4]{DeLellisSzekelyhidi2009}, we first cut off the potentials and then differentiate.
Isett and Oh \cite{IsettOh2016} study the role of angular momentum in localizing Euler flows. For viscous flows, Coiculescu and Palasek \cite{CoiculescuPalasek2026} use a double curl to localize the velocity to periodic pipes.
Here we need to prescribe the support, preserve the physical pressure and control the spatial integral of the stress at every time.

Let $D$ be open in $\RR^n$ or $\TT^n$. Define $\opL\colon\DD'(D;\RR^n)\to\DD'(D;\Sym^n)$ by
\begin{equation}\label{eq:L}
 \opL\bv=2\sym\bv-2(\Div\bv)\Id,\qquad
 \Div\opL\bv=\Delta\bv-\nabla\Div\bv .
\end{equation}
The right side of the two-dimensional representation \eqref{eq:pot_rep} is precisely $-\opL\bv/2$.
Let $n\ge2$. For a smooth mean-zero periodic symmetric tensor $\Tens$ with zero double divergence, take
\[
 \bv=-2\Delta^{-1}\Div\Tens+
               \frac1{n-1}\nabla\Delta^{-1}\tr\Tens .
\]
Among mean-zero vector fields, $\bv$ is uniquely determined by
\[
 (n-1)\Div\bv=\tr\Tens,\qquad \Delta\bv=\nabla\Div\bv-2\Div\Tens .
\]
Thus
\begin{equation}\label{eq:transverse_split}
 \Tens=-\tfrac12\opL\bv+\Tens_\perp,\qquad
 \Div\Tens_\perp=\bzero,\quad\tr\Tens_\perp=0,\quad\overline{\Tens_\perp}=\Zero .
\end{equation}
The remainder satisfies $\Tens_\perp=\opB\Delta^{-1}\Tens_\perp$. By Proposition~\ref{prop:transverse}, $\Tens_\perp$ vanishes in two dimensions.
For the three-dimensional pipe in \eqref{eq:dipole_cancel}, the decomposition \eqref{eq:transverse_split} gives $\bv=-2\bw_\delta$ and $\Tens_\perp=\opB\Q_\delta$.

\begin{lemma}[{Differential potentials preserving pressure and support}]\label{lem:potential}
Let $n\ge2$, and let $\bpsi,\Q$ be a smooth vector field and a smooth symmetric matrix field on $\RR\times\RR^n$. With the operators in \eqref{eq:B} and \eqref{eq:L}, set
\begin{equation}\label{eq:pot_def}
 \bw=\Div\opL\bpsi,\qquad
 \Tens=\opB\Q+\opL(\Delta-\partial_t)\bpsi .
\end{equation}
Then $\Div\bw=0$, $(\partial_t-\Delta)\bw+\Div\Tens=\bzero$ and
\[
 \supp\bw\cup\supp\Tens\subset\supp\bpsi\cup\supp\Q .
\]
Whenever $\bpsi(t),\partial_t\bpsi(t),\Q(t)$ have compact spatial support, $\int_{\RR^n}\Tens(t,\bx)\dx=\Zero$.

On the spatial torus, let smooth periodic fields $\bw,\Tens$ satisfy the same equations, with $\Tens$ symmetric and both fields of spatial mean zero at every time. Then there are smooth periodic potentials $\bpsi,\Q$ satisfying \eqref{eq:pot_def}.
\end{lemma}

\begin{proof}
By \eqref{eq:L}, $\Div\opL\bpsi$ is divergence-free. Since $\Div\opB\Q=\bzero$ and the constant-coefficient spatial operators commute with the heat operator,
\[
 \Div\Tens=(\Delta-\partial_t)\Div\opL\bpsi=(\Delta-\partial_t)\bw .
\]
Differentiation does not enlarge supports. Each term in $\Tens$ contains at least one spatial derivative, giving the integral identity at each time.
Conversely, on the torus set $\bpsi=\Delta^{-1}\bw$ and $\Q=\Delta^{-1}\Tens$. Then
\[
 \Div\bpsi=0,\qquad
 \Div\Q=(\Delta-\partial_t)\bpsi,\qquad\Dtwo\Q=0 .
\]
Hence $\Div\opL\bpsi=\bw$. Now $\opB\Q=\Delta\Q-\opL(\Div\Q)$, which gives \eqref{eq:pot_def}.
\end{proof}

In three dimensions $\Div\opL\bpsi=-\curl\curl\bpsi$, and \eqref{eq:beltrami} gives the second-order stress potential.
For the periodic inversion of the stress operator compare \cite[Lemma 3.13]{ContiMullerOrtiz2020}. For local extensions of stresses and the associated boundary conditions see \cite[Definition 2.7 and Lemma 2.8]{EncisoPenafielTomasPeraltaSalas2025}.
Only the converse construction for periodic profiles uses the inverse Laplacian.

For a smooth solution $(\bu,\M,p)$ of the linear system \eqref{eq:NS_lin} on an open set $U$, write
\[
 \R=\M-\bu\otimes\bu,\qquad
 U(t)=\{\bx:(t,\bx)\in U\}.
\]
Here $\R$ may have negative eigenvalues. Increments and differences of errors compactly supported in $U$ are extended by zero.

\begin{lemma}[{Local approximation of the stress $\gamma^2\M_0$}]\label{lem:single}
Let $n\ge3$, let $(\bu,\M,p)$ be a smooth solution of \eqref{eq:NS_lin} on $U$ and put $\R=\M-\bu\otimes\bu$. Take $\gamma\in C_c^\infty(U)$ and $\M_0\in\Sym^n_+$.
For velocity and flux increments $(\bw,\Tens)$, write
\[
 \bu_1=\bu+\bw,\qquad \M_1=\M+\Tens,\qquad
 \R_1=\M_1-\bu_1\otimes\bu_1 .
\]
For every $\delta>0$ there is a smooth solution $(\bw,\Tens,0)$ of \eqref{eq:NS_lin} on $\RR\times\RR^n$ such that $\supp(\bw,\Tens)\subset\supp\gamma$ and
\begin{equation}\label{eq:single_err}
 \|\bw\|_{C_b(\RR;L^1(\RR^n))}+
 \|\R_1-(\R-\gamma^2\M_0)\|_{C_b(\RR;L^1(\RR^n))}\le\delta .
\end{equation}
The same flux increment $\Tens$ satisfies, for every $t$ and every $\varphi\in C^1(\RR^n)$ with bounded gradient,
\begin{equation}\label{eq:single_ws}
 \int_{\RR^n}\Tens(t)\dx=\Zero,\qquad
 \left|\int_{\RR^n}\varphi\Tens(t)\dx\right|
 \le\delta\|\nabla\varphi\|_{L^\infty(\RR^n)} .
\end{equation}
\end{lemma}

\begin{proof}
\par\smallskip\noindent\textbf{Periodic potentials and their scales.}\enspace\ignorespaces
Let $(\bw_0,\Tens_0)$ be periodic fields as in Lemma~\ref{lem:profiles}. For a positive integer $N$,
\[
 \Delta[\bw_0(N\bx)]
 =N^2(\Delta\bw_0)(N\bx)
 =\Div[N\Tens_0(N\bx)] .
\]
We need $N\|\Tens_0\|_{L^1(\TT^n)}\to0$. Taking $\sigma=N^{-2}$ and $s=3/2$ in Lemma~\ref{lem:profiles} gives
\[
 \|\bw_0\|_{L^{3/2}(\TT^n)}+\|\Tens_0\|_{L^1(\TT^n)}+
 \left|\overline{\bw_0\otimes\bw_0}-\M_0\right|\le N^{-2} .
\]
The profiles depend on $N$, so the estimates must be independent of their higher derivatives.

Take the mean-zero periodic potentials
\[
 \bpsi_0=\Delta^{-1}\bw_0,\qquad
 \Q_{\mathrm{flux}}=\Delta^{-1}(\bw_0\otimes\bw_0),\qquad
 \Q_{\mathrm{visc}}=\Delta^{-1}\Tens_0 .
\]
By \eqref{eq:stat_conc}, $\Div\bpsi_0=0$ and
\[
 \begin{aligned}
 \Div\Q_{\mathrm{flux}}&=\bzero,&
 \opB\Q_{\mathrm{flux}}&=\bw_0\otimes\bw_0-\overline{\bw_0\otimes\bw_0},\\
 \Div\Q_{\mathrm{visc}}&=\bw_0,&
 \opB\Q_{\mathrm{visc}}&=\Tens_0-\opL\bw_0 .
 \end{aligned}
\]
The following maps are bounded on the torus.
\[
 \begin{aligned}
 \Delta^{-1}&\colon L^r(\TT^n;\RR^n)\longrightarrow W^{2,r}(\TT^n;\RR^n)
                         &&(r=2,3/2),\\
 \Delta^{-1}&\colon L^1(\TT^n;\Sym^n)\longrightarrow W^{1,1}(\TT^n;\Sym^n).
 \end{aligned}
\]
The first follows from the periodic Calder\'on-Zygmund estimate \cite[Lemma 3.2, (3.3)]{ModenaSattig}. The second requires only $G,\nabla G\in L^1(\TT^n)$. Since $\|\bw_0\|_{L^2(\TT^n)}^2\le\tr\M_0+\sqrt n$, we obtain
\begin{equation}\label{eq:pot_bounds}
 \begin{aligned}
 \|\bpsi_0\|_{W^{2,2}(\TT^n)}&\le C,&
 \|\bpsi_0\|_{W^{2,3/2}(\TT^n)}&\le CN^{-2},\\
 \|\Q_{\mathrm{flux}}\|_{W^{1,1}(\TT^n)}&\le C,&
 \|\Q_{\mathrm{visc}}\|_{W^{1,1}(\TT^n)}&\le CN^{-2}.
 \end{aligned}
\end{equation}
Here $C$ depends only on $n,\M_0$.

\par\smallskip\noindent\textbf{Localization.}\enspace\ignorespaces
We use the same cutoff for $\bpsi_0$ and $\Q_{\mathrm{visc}}$ so that the highest-order viscous terms still cancel after localization.
\begin{equation}\label{eq:local_pots}
 \begin{aligned}
 \bpsi(t,\bx)&=N^{-2}\gamma(t,\bx)\bpsi_0(N\bx),\\
 \Q(t,\bx)&=N^{-2}\gamma(t,\bx)^2\Q_{\mathrm{flux}}(N\bx)
                      +N^{-1}\gamma(t,\bx)\Q_{\mathrm{visc}}(N\bx).
 \end{aligned}
\end{equation}
Define $\bw,\Tens$ by \eqref{eq:pot_def}. Lemma~\ref{lem:potential} gives the required support and linear equations, and $\int_{\RR^n}\Tens(t)\dx=\Zero$.

Let $P$ be a homogeneous constant-coefficient spatial differential operator of order $m\ge1$, $g$ a smooth compactly supported space-time function and $F$ a smooth periodic field. For $1\le r<\infty$ we have
\begin{equation}\label{eq:product}
 \|P(gF(N\,\cdot))-N^mg(PF)(N\,\cdot)\|_{C_b(\RR;L^r(\RR^n))}
 \le CN^{m-1}\|F\|_{W^{m-1,r}(\TT^n)} .
\end{equation}
Indeed, if $\supp g\subset\RR\times B_R$, then for $0\le j<m$,
\[
 \int_{B_R}|(\nabla^j F)(N\bx)|^r\dx
 =N^{-n}\int_{B_{NR}}|(\nabla^j F)(\by)|^r\dy
 \le C_R\|\nabla^j F\|_{L^r(\TT^n)}^r .
\]
At most $m-1$ derivatives fall on $F$ in each term of the remainder. Thus $C$ depends only on $P,g,r,n$.
Below, $C$ may also depend on $\M_0$ and a bound for $\bu$ on $\supp\gamma$.

Applying \eqref{eq:product} to $\Div\opL$ and using \eqref{eq:pot_bounds} gives
\[
 \begin{aligned}
 \|\bw-\gamma\bw_0(N\,\cdot)\|_{C_b(\RR;L^2(\RR^n))}
    &\le CN^{-1}\|\bpsi_0\|_{W^{1,2}(\TT^n)}\le C/N,\\
 \|\gamma\bw_0(N\,\cdot)\|_{C_b(\RR;L^2(\RR^n))}
    &\le C\|\bw_0\|_{L^2(\TT^n)}\le C,\\
 \|\gamma\bw_0(N\,\cdot)\|_{C_b(\RR;L^1(\RR^n))}
    &\le C\|\bw_0\|_{L^{3/2}(\TT^n)}\le C/N^2 .
 \end{aligned}
\]
By H\"older's inequality,
\begin{equation}\label{eq:single_w}
 \|\bw\|_{C_b(\RR;L^1(\RR^n))}+
 \|\bw\otimes\bw-\gamma^2(\bw_0\otimes\bw_0)(N\,\cdot)\|_{C_b(\RR;L^1(\RR^n))}
 \le C/N .
\end{equation}

\par\smallskip\noindent\textbf{Cancellation of the viscous terms.}\enspace\ignorespaces
Substituting \eqref{eq:local_pots} into \eqref{eq:pot_def} gives
\[
 \begin{aligned}
 \opB\Q-\gamma^2(\opB\Q_{\mathrm{flux}})(N\bx)
 &=-N\gamma(\opL\bw_0)(N\bx)+N\gamma\Tens_0(N\bx)+\E_1,\\
 \opL(\Delta-\partial_t)\bpsi
 &=\phantom{-}N\gamma(\opL\bw_0)(N\bx)+\E_2 .
 \end{aligned}
\]
By \eqref{eq:product}, the remainders satisfy
\[
 \begin{aligned}
 \|\E_1\|_{C_b(\RR;L^1(\RR^n))}
 &\le C\bigl(N^{-1}\|\Q_{\mathrm{flux}}\|_{W^{1,1}(\TT^n)}
                  +\|\Q_{\mathrm{visc}}\|_{W^{1,1}(\TT^n)}\bigr)\le C/N,\\
 \|\E_2\|_{C_b(\RR;L^1(\RR^n))}
 &\le C\bigl(\|\bpsi_0\|_{W^{2,3/2}(\TT^n)}
            +N^{-1}\|\bpsi_0\|_{W^{1,3/2}(\TT^n)}\bigr)\le C/N^2 .
 \end{aligned}
\]
Together with \eqref{eq:single_w} this yields
\[
 \begin{aligned}
 &\|\Tens-\gamma^2(\opB\Q_{\mathrm{flux}})(N\,\cdot)\|_{C_b(\RR;L^1(\RR^n))}\\
 \le{}&CN\|\Tens_0\|_{L^1(\TT^n)}+\|\E_1\|_{C_b(\RR;L^1(\RR^n))}+\|\E_2\|_{C_b(\RR;L^1(\RR^n))}
 \le C/N ,\\[7pt]
 &\|\R_1-\R+\gamma^2\M_0\|_{C_b(\RR;L^1(\RR^n))}\\
 \le{}&C/N+C|\overline{\bw_0\otimes\bw_0}-\M_0|
 +2\|\bu\|_{L^\infty(\supp\gamma)}\|\bw\|_{C_b(\RR;L^1(\RR^n))}
 \le C/N .
 \end{aligned}
\]
After cancellation of the highest derivatives, estimating $\E_2$ requires at most two derivatives of $\bpsi_0$. We therefore need no bound on $\nabla\bw_0$.

Finally, by \eqref{eq:pot_def}, \eqref{eq:local_pots} and \eqref{eq:pot_bounds},
\[
 \begin{aligned}
 \left|\int_{\RR^n}\varphi\Tens(t)\dx\right|
 &\le C\|\nabla\varphi\|_{L^\infty(\RR^n)}
 \left(\|\nabla\Q(t)\|_{L^1(\RR^n)}+\|(\Delta-\partial_t)\bpsi(t)\|_{L^1(\RR^n)}\right)\\
 &\le (C/N)\|\nabla\varphi\|_{L^\infty(\RR^n)} .
 \end{aligned}
\]
For sufficiently large $N$ this proves \eqref{eq:single_err} and \eqref{eq:single_ws}.
\end{proof}

\subsection{Approximation of positive semidefinite stresses}\label{sub:step}

We apply the preceding lemma to finitely many amplitudes in succession. At each step the background includes all earlier perturbations.
The flux increment has zero spatial integral at each time. Thus the prescribed tensor $\D$ and the final error in \eqref{eq:step_error} determine the change in energy without any pairwise estimates on the velocity increments.

\begin{proposition}[{Approximation of a prescribed positive semidefinite stress}]\label{prop:step}
Suppose $n\ge3$ and let $(\bu,\M,p)$ be a smooth solution of \eqref{eq:NS_lin} on $U$. Let $\D\in C_c^\infty(U;\Sym^n_+)$ and $\supp\D\subset W\Subset U$ with $W$ open.
For increments $(\bw,\Tens)$, write
\[
 \R=\M-\bu\otimes\bu,\qquad \bu_1=\bu+\bw,\qquad
 \M_1=\M+\Tens,\qquad \R_1=\M_1-\bu_1\otimes\bu_1 .
\]
For every $\delta>0$ there is a smooth solution $(\bw,\Tens,0)$ of \eqref{eq:NS_lin} on $\RR\times\RR^n$ such that $\supp(\bw,\Tens)\Subset W$ and
\begin{equation}\label{eq:step_error}
 \|\bw\|_{C_b(\RR;L^1(\RR^n))}+\|\R_1-(\R-\D)\|_{C_b(\RR;L^1(\RR^n))}\le\delta .
\end{equation}
These increments also satisfy, for every $t$ and every $\varphi\in C^1(\RR^n)$ with bounded gradient,
\begin{equation}\label{eq:step_mean}
 \begin{gathered}
 \int_{\RR^n}\Tens(t)\dx=\Zero,\qquad
 \left|\int_{\RR^n}\varphi\Tens(t)\dx\right|\le\delta\|\nabla\varphi\|_{L^\infty(\RR^n)},\\
 \left|\int_{W(t)}\bigl(|\bu_1|^2-|\bu|^2-\tr\D\bigr)\dx\right|\le\delta,\qquad
 \int_{\RR^n}|\bw(t)|^2\dx\le\int_{\RR^n}\tr\D(t)\dx+\delta .
 \end{gathered}
\end{equation}
\end{proposition}

\begin{proof}
For $\D=\Zero$ use the zero perturbation. Otherwise choose $\delta_0>0$ so that
\[
 (1+\sqrt n+2\|\bu\|_{L^\infty(W)})\delta_0\le\delta .
\]
Let $\Omega$ be a bounded nonempty open set containing the spatial projection of $W$. Cover $\supp\D$ by finitely many open sets relatively compact in $W$, on each of which the oscillation of $\D$ is less than $\delta_0/(2|\Omega|)$.
Let $\D_l$ be the value of $\D$ at a point of the $l$th set. Choose smooth amplitudes $\gamma_l$ supported in the respective sets such that $\sum_{l=1}^m\gamma_l^2$ is at most one everywhere and equals one near $\supp\D$. Then
\[
 \left\|\D-\sum_{l=1}^m\gamma_l^2\D_l\right\|_{C_b(\RR;L^1(\RR^n))}\le\delta_0/2 .
\]

Apply Lemma~\ref{lem:single} successively to the current smooth solution of the linear system with $\gamma_l,\D_l$ and error $\delta_0/(2m)$. Denote the total velocity and flux increments by $\bw,\Tens$.
Summing gives \eqref{eq:step_error} and both assertions about $\Tens$ in \eqref{eq:step_mean}, with $\delta_0$ in place of $\delta$.
With $\E=\R_1-(\R-\D)$ we have
\[
 \begin{gathered}[b]
 \bu_1\otimes\bu_1-\bu\otimes\bu=\Tens+\D-\E,\qquad \int_{W(t)}\Tens(t)\dx=\Zero,\\
 \left|\int_{W(t)}(|\bu_1|^2-|\bu|^2-\tr\D)\dx\right|
 =\left|\int_{W(t)}\tr\E\dx\right|\le\sqrt n\,\delta_0,\\
 \int_{W(t)}(|\bw|^2-\tr\D)\dx
 =-\int_{W(t)}(\tr\E+2\bu\cdot\bw)\dx \le(\sqrt n+2\|\bu\|_{L^\infty(W)})\delta_0\le\delta .
 \end{gathered}\qedhere
\]
\end{proof}

When $\R$ has negative eigenvalues, we first make an isotropic shift
\begin{equation}\label{eq:isotropic}
 (\bu,\M,p)\longmapsto(\bu,\M+\rho\Id,p-\rho).
\end{equation}
This preserves the linear system and changes the stress error to $\R+\rho\Id$. We give the two choices used in the local weak closure theorem.

\begin{corollary}[{Local reduction of the stress error}]\label{cor:step}
Let $V\Subset W\Subset U$, $\delta>0$ and $n\ge3$. Let $(\bu,\M,p)$ be a smooth solution of \eqref{eq:NS_lin} on $U$ with $\R=\M-\bu\otimes\bu$.
There exist $0\le\rho\in C_c^\infty(W)$ and a smooth solution $(\bw,\Tens,0)$ of \eqref{eq:NS_lin} with $\supp(\bw,\Tens)\Subset W$. For each $t$ and each $\varphi\in C^1(\RR^n)$ with bounded gradient, $\Tens$ satisfies the first two relations in \eqref{eq:step_mean}. Set
\[
 (\bu_1,\M_1,p_1)=(\bu+\bw,\M+\rho\Id+\Tens,p-\rho) .
\]
The stress error $\R_1$ of the new solution satisfies
\[
 \|\bw\|_{C_b(\RR;L^1(\RR^n))}\le\delta,\qquad
 \sup_{t\in\RR}\|\R_1(t)\|_{L^1(V(t))}\le\delta .
\]
Moreover,
\begin{equation}\label{eq:step_shift}
 \|\rho\|_{C_b(\RR;L^1(\RR^n))}+\|\bw\|_{C_b(\RR;L^2(\RR^n))}^2
 \le C_n\left(\sup_{t\in\RR}\|\R(t)\|_{L^1(W(t))}+\delta\right).
\end{equation}
Here $C_n$ depends only on the dimension. If $\R\ge\Zero$ on $W$, we can take $\rho=0$ and obtain for every $t$
\begin{equation}\label{eq:step_positive}
 \int_{W(t)}|\bu_1|^2\dx\le\int_{W(t)}\tr\M\dx+\delta .
\end{equation}
\end{corollary}

\begin{proof}
Take a smooth $0\le\theta\le1$ compactly supported in $W$ and equal to one near $\overline V$.
Let $\Omega$ be a bounded nonempty open set containing the spatial projection of $W$. Take
\[
 \rho=\theta\sqrt{|\R|^2+(\delta/|\Omega|)^2},\qquad
 \D=\theta\R+\rho\Id\ge\Zero .
\]
Apply Proposition~\ref{prop:step} to $(\bu,\M+\rho\Id,p-\rho)$ in \eqref{eq:isotropic} with target stress $\D$. By \eqref{eq:step_error} and \eqref{eq:step_mean},
\[
 \begin{aligned}
 \|\R_1-(1-\theta)\R\|_{C_b(\RR;L^1(\RR^n))}&\le\delta,\\
 \|\rho\|_{C_b(\RR;L^1(\RR^n))}
 &\le\sup_{t\in\RR}\|\R(t)\|_{L^1(W(t))}+\delta,\\
 \|\bw\|_{C_b(\RR;L^2(\RR^n))}^2
 &\le\sqrt n\sup_{t\in\RR}\|\R(t)\|_{L^1(W(t))}
      +n\|\rho\|_{C_b(\RR;L^1(\RR^n))}+\delta.
 \end{aligned}
\]
Thus $C_n=n+\sqrt n+2$ suffices in \eqref{eq:step_shift}.
If $\R\ge\Zero$ on $W$, take $\rho=0$ and $\D=\theta\R$ directly.
Since $\tr\D\le\tr\R$ on $W$, \eqref{eq:step_mean} gives \eqref{eq:step_positive}.
\end{proof}

\subsection{Local weak closure}\label{sub:closure}

\begin{proof}[{Proof of Theorem~\ref{thm:closure}(ii)}]
The integral of the trace of the prescribed defect need not be small. We use its positive semidefiniteness to leave the pressure unchanged in the first step.
The subsequent stress errors may have negative eigenvalues, but are small enough to be removed with summable pressure increments.

Fix $U_0\Subset U$. Choose open sets $G,V$ and decreasing open sets $O_k$ such that
\[
 U_0\Subset O_{k+1}\Subset O_k\Subset G\Subset V\Subset U\qquad(k\ge0) .
\]
Let $I$ be a bounded interval containing the time projection of $V$. We mollify the data only on $G$, so we can convolve the distributional pressure directly.
Choose smooth even nonnegative kernels $\eta_j$ of integral one supported in space-time balls of radii $\tau_j$ centered at the origin, with $\tau_j\downarrow0$ and $\tau_j<\dist(\overline G,\partial V)$.
Fix $j$. For $(t,\bx)\in G$ set
\[
 \begin{gathered}
 \bv_0=\bu*\eta_j,\qquad \M_0=\M*\eta_j,\qquad
 q_0(t,\bx)=\langle p,\eta_j(t-\cdot,\bx-\cdot)\rangle,\\
 \delta_k=4^{-j-k}\qquad(k\ge1).
 \end{gathered}
\]
The triple $(\bv_0,\M_0,q_0)$ solves the linear system on $G$. By Jensen's inequality,
\[
 \R_0=\M_0-\bv_0\otimes\bv_0
 =\bmu*\eta_j+(\bu\otimes\bu)*\eta_j-\bv_0\otimes\bv_0\ge\Zero .
\]

For $k\ge0$, apply Corollary~\ref{cor:step} on $G$ with inner and outer sets $O_{k+1},O_k$ and error $\delta_{k+1}$. Denote the resulting smooth solution of the linear system by $(\bv_{k+1},\M_{k+1},q_{k+1})$. With $\R_k=\M_k-\bv_k\otimes\bv_k$ we have
\[
 \sup_{t\in\RR}\|\R_k(t)\|_{L^1(O_k(t))}\le\delta_k\quad(k\ge1).
\]
At the first step we take the shift to be zero, so $q_1=q_0$. By \eqref{eq:step_positive},
\begin{equation}\label{eq:v1_unif}
 \|\bv_1\|_{L^2(O_0)}^2
 \le\int_{O_0}\tr\M_0\dx\dt+|I|\delta_1
 \le(\tr\M)(V)+|I|\delta_1 .
\end{equation}

For $k\ge1$, extend the increments supported in $O_k$ by zero. By \eqref{eq:step_shift},
\[
 \|q_{k+1}-q_k\|_{C_b(\RR;L^1(\RR^n))}+
 \|\bv_{k+1}-\bv_k\|_{C_b(\RR;L^2(\RR^n))}^2\le2C_n\delta_k .
\]
With $j$ fixed let $k\to\infty$. The velocities and pressures converge strongly to $\bu_j,p_j$ in $L^2(U_0)$ and $L^1(U_0)$, respectively, with
\[
 \begin{gathered}
 \|\bu_j-\bv_0\|_{L^1(U_0)}
 \le |I|\sum_{k\ge0}\delta_{k+1}=\frac{|I|}{3}4^{-j},\\
 \|\bu_j-\bv_1\|_{L^2(U_0)}\le\sqrt{2C_n|I|}\,2^{-j},\qquad
 \|p_j-q_0\|_{L^1(U_0)}\le (2C_n|I|/3)\,4^{-j}.
 \end{gathered}
\]
Since $\|\R_k\|_{L^1(U_0)}\le|I|\delta_k\to0$, we have $\M_k\to\bu_j\otimes\bu_j$ in $L^1(U_0)$. Passing to the limit in the linear system gives a weak solution $(\bu_j,p_j)$.

The isotropic shift \eqref{eq:isotropic} leaves the total flux unchanged. Write $\Tens_k$ for the field $\Tens$ in Corollary~\ref{cor:step} at step $k$. Extending $\varphi\in C_c^1(U_0)$ by zero, we obtain from \eqref{eq:step_mean}, for $k\ge0$,
\[
 \begin{gathered}
 \M_{k+1}-\M_k+(q_{k+1}-q_k)\Id=\Tens_k,\\
 \left|\int_{U_0}\varphi\Tens_k\dx\dt\right|
 \le |I|\delta_{k+1}\|\nabla_{\bx}\varphi\|_{L^\infty(U_0)} .
 \end{gathered}
\]
Summing the pairings gives
\begin{equation}\label{eq:total_flux_test}
 \begin{aligned}
 &\left|\int_{U_0}\varphi(\bu_j\otimes\bu_j-\M_0)\dx\dt\right|\\
\le{}&\sum_{k\ge0}\left|\int_{U_0}\varphi\Tens_k\dx\dt\right|
 +\sqrt n\,\|p_j-q_0\|_{L^1(U_0)}\|\varphi\|_{L^\infty(U_0)}\\
 \le{}&\frac{|I|}{3}4^{-j}
 \bigl(\|\nabla_{\bx}\varphi\|_{L^\infty(U_0)}+
 2\sqrt n\,C_n\|\varphi\|_{L^\infty(U_0)}\bigr).
 \end{aligned}
\end{equation}

We now let $j\to\infty$. Since $\bv_0=\bu*\eta_j\to\bu$ in $L^2(U_0)$, the increment estimates and \eqref{eq:v1_unif} give
\[
 \bu_j\to\bu\quad\text{in }L^1(U_0),\qquad
 \sup_j\|\bu_j\|_{L^2(U_0)}<\infty .
\]
Thus $\bu_j$ converges to $\bu$ weakly in $L^2(U_0)$ and strongly in $L^r(U_0)$ for $1\le r<2$. Since $\M_0=\M*\eta_j\weakstar\M$, the flux estimate \eqref{eq:total_flux_test} and the uniform $L^2(U_0)$ bound give the last convergence in \eqref{eq:rec_conv} by density.

Since $q_0=p*\eta_j$ and $\|p_j-q_0\|_{L^1(U_0)}\to0$, the pressures converge to $p$ in $\DD'(U_0)$ and, if $p\in L^1_{\loc}(U)$, strongly in $L^1(U_0)$. For $p\in\MM_{\loc}(U)$ we have
\[
 \|p_j\|_{L^1(U_0)}\le |p|(V)+(2C_n|I|/3)\,4^{-j},\qquad
 p_j\weakstar p\quad\text{in}\,\MM_{\loc}(U_0).\qedhere
\]
\end{proof}

\Needspace{7\baselineskip}
\subsection{A lower bound for the pressure norm}\label{sub:affine}
In proving local weak closure, we used the fact that the perturbation in Proposition~\ref{prop:step} leaves the physical pressure unchanged. To prescribe the energy, we also use the identity $\int_{\RR^n}\Tens(t)\dx=\Zero$ from \eqref{eq:step_mean}. We first test the momentum equation against affine vector fields to see how compact spatial support constrains the pressure.
On a time slice satisfying the pressure equation on the whole space, with $\bu(t)\in L^2(\RR^n)$ and $p(t)\in L^1(\RR^n)$, Brandolese and Meyer \cite[(1) and (2)]{BrandoleseMeyer2002} derived equipartition of energy from continuity of the Fourier transform of the pressure at zero frequency.
For whole-space weak solutions, Chae \cite[Definition 1.1, Theorem 1.1, (1.5) and (1.6)]{Chae2011} proved equipartition at almost every time assuming $\bu\in L^1(0,T;L^2(\RR^n))$, $p\in L^1((0,T)\times\RR^n)$ and $\int_{\RR^n}p(t)\dx\le0$ for almost every $t$.
For compactly supported stationary solutions in three dimensions, Zhao \cite[Proposition 1.4]{Zhao2026} obtained the same matrix identity and a lower bound on the pressure norm by testing with affine fields. We give a version valid at every time for the linear system with time-continuous data.

\begin{proposition}[{Total flux and a lower bound for the pressure norm}]\label{prop:affine}
Let $n\ge2$, let $I$ be an open interval and let $\Omega\subset\RR^n$ be open. Suppose $(\bu,\M,p)$ satisfies \eqref{eq:NS_lin} on $I\times\Omega$ with
\[
 \bu\in C(I;L^2(\Omega;\RR^n)),\qquad
 \M\in C(I;L^1(\Omega;\Sym^n)),\qquad p\in C(I;L^1(\Omega)).
\]
Assume that a fixed compact set $E\Subset\Omega$ contains the spatial supports of all three fields at all times.
Then for every $t\in I$,
\begin{equation}\label{eq:affine_flux}
 \int_\Omega(\M(t)+p(t)\Id)\dx=\Zero .
\end{equation}
If $\M=\bu\otimes\bu$ almost everywhere, then for every $t\in I$,
\begin{equation}\label{eq:affine_K}
 \int_\Omega\bu(t)\otimes\bu(t)\dx
 =\frac{\|\bu(t)\|_{L^2(\Omega)}^2}{n}\Id,\qquad
 \int_\Omega p(t)\dx=-\frac{\|\bu(t)\|_{L^2(\Omega)}^2}{n}.
\end{equation}
Consequently $\|p(t)\|_{L^1(\Omega)}\ge\|\bu(t)\|_{L^2(\Omega)}^2/n$, with equality if and only if $p(t,\cdot)\le0$ almost everywhere.
\end{proposition}

\begin{proof}
Choose $\chi\in C_c^\infty(\Omega)$ equal to one near $E$ and any $\phi\in C_c^\infty(I)$.
Testing $\Div\bu=0$ with $\phi(t)x_ix_j\chi(\bx)$ and using time continuity gives
$\int_\Omega(u_ix_j+u_jx_i)\dx=0$ at every time.
Testing \eqref{eq:NS_lin_weak} with $\be_i\phi(t)x_j\chi(\bx)$ and using $\Delta(x_j\chi)=0$ on $E$ gives
\[
 \frac{\dd}{\dd t}\int_\Omega\bu(t)\otimes\bx\dx
 =\int_\Omega(\M(t)+p(t)\Id)\dx\quad\text{in }\DD'(I).
\]
The left side is skew-symmetric and the right side symmetric, so both vanish. Time continuity yields \eqref{eq:affine_flux}.
If $\M=\bu\otimes\bu$ almost everywhere, continuity gives equality in $L^1(\Omega;\Sym^n)$ at every time. Now \eqref{eq:affine_flux} and its trace yield \eqref{eq:affine_K}.
\end{proof}

\subsection{Attainment of the lower bound with prescribed energy}\label{sub:energy}

To attain the bound in Proposition~\ref{prop:affine}, we start with $p=0$ and take $\rho\ge0$ at every shift \eqref{eq:isotropic}. The difficulty is to meet the two constraints
\[
 \R+\rho\Id\ge\Zero,\qquad
 \int_\Omega\tr(\M+\rho\Id)\dx
 =\int_\Omega\tr\M\dx+n\int_\Omega\rho\dx\le e(t)
\]
simultaneously. We prescribe the integral of the trace at every step before starting the iteration. The increase allowed from step $k$ to step $k+1$ determines how small the stress error at step $k$ must be.

\begin{proof}[{Proof of Theorem~\ref{thm:main}}]
For $e\equiv0$ take the zero solution. Suppose $e\not\equiv0$. Fix an open ball $B\Subset\Omega$ and choose $\eta_0\in C_c^\infty(B)$ with $\int_B\eta_0^2\dx=1$.

\par\smallskip\noindent\textbf{Prescribing the integral of the trace.}\enspace\ignorespaces
For $k\ge0$ set
\[
 I_k=\{t:e(t)>2^{-k-1}\|e\|_{L^\infty(\RR)}\},\qquad
 I_k\Subset I_{k+1},\qquad \bigcup_k I_k=\{e>0\}.
\]
Choose $\chi_k\in C_c^\infty(I_{k+1})$, $0\le\chi_k\le1$, equal to one near $\overline{I_k}$.
Let $d_k$ be the gap between $e$ and the prescribed trace integral at step $k$. Set
\begin{equation}\label{eq:energy_update}
\begin{gathered}
 d_0=e,\qquad d_{k+1}=(1-\chi_k^2/2)d_k,\\
 \tfrac12 d_k(t)\le d_{k+1}(t)\le
 \begin{cases}
  d_k(t)/2,&t\in I_k,\\
2^{-k-1}\|e\|_{L^\infty(\RR)},&t\notin I_k .
 \end{cases}
 \end{gathered}
\end{equation}
Thus for all $k\ge0$ and $t\in\RR$,
\[
 2^{-k}e(t)\le d_k(t)\le2^{-k}\|e\|_{L^\infty(\RR)} .
\]
\Needspace{9\baselineskip}
We use at most half the trace increment to make the stress positive semidefinite. For this it suffices that the error bound $\delta_k$ at step $k$ satisfy $2n\delta_k\le d_k(t)/4$ on $\supp\chi_k$. For $t\in\supp\chi_k\subset I_{k+1}$,
\[
 \frac{d_k(t)}{8n}\ge\frac{2^{-k}e(t)}{8n}
 >\frac{2^{-k}2^{-k-2}}{8n}\|e\|_{L^\infty(\RR)}
 =\frac{4^{-k}}{32n}\|e\|_{L^\infty(\RR)}
 \eqqcolon\delta_k .
\]

\par\smallskip\noindent\textbf{Choice of the isotropic stress.}\enspace\ignorespaces
Start with $(\bu_0,\M_0,p_0)=(\bzero,\Zero,0)$. At step $k$ the smooth solution of the linear system is to satisfy
\begin{equation}\label{eq:iteration}
 \begin{gathered}
 \supp(\bu_k,\M_k,p_k)\Subset I_k\times B,\qquad
 p_k\le0,\qquad \|\R_k\|_{C_b(\RR;L^1(\RR^n))}\le\delta_k,\\
 \R_k=\M_k-\bu_k\otimes\bu_k,\qquad
 E_k(t)=\int_B\tr\M_k(t)\dx=e(t)-d_k(t).
 \end{gathered}
\end{equation}
These conditions hold at $k=0$. Assume they hold at step $k$.
Choose $\theta_k\in C_c^\infty(B)$, $0\le\theta_k\le1$, equal to one near the union of $\supp\eta_0$ and the spatial projection of $\supp\R_k$. In the transition region the allowed trace increment decreases in proportion to $\chi_k^2$. We use the same factor in the smooth majorant of $|\R_k|$. Set
\[
 \sigma_k=\chi_k^2\theta_k\sqrt{|\R_k|^2+(\delta_k/|B|)^2}
 \ge|\R_k| .
\]
For every $t$,
\[
 \begin{aligned}
 n\int_B\sigma_k(t)\dx
 &\le n\chi_k(t)^2\bigl(\|\R_k(t)\|_{L^1(B)}+\delta_k\bigr)\\
 &\le 2n\delta_k\chi_k(t)^2\le \tfrac14\chi_k(t)^2d_k(t)
 =\tfrac12(d_k(t)-d_{k+1}(t)).
 \end{aligned}
\]
The remaining trace increment is
\[
 h_k(t)=d_k(t)-d_{k+1}(t)-n\int_B\sigma_k(t)\dx
 \ge\tfrac14\chi_k(t)^2 d_k(t)\ge0 .
\]
We distribute this amount in space with density $\eta_0^2$ by taking
\begin{equation}\label{eq:rho_increment}
 \rho_k=\sigma_k+\frac{h_k\eta_0^2}{n},\qquad
 n\int_B\rho_k(t)\dx=\tfrac12\chi_k(t)^2d_k(t)=d_k(t)-d_{k+1}(t).
\end{equation}

\par\smallskip\noindent\textbf{From step $k$ to step $k+1$.}\enspace\ignorespaces
After the shift \eqref{eq:isotropic}, the stress
\[
 \D_k=\R_k+\rho_k\Id\ge\Zero
\]
is smooth and compactly supported in $I_{k+1}\times B$.
Apply Proposition~\ref{prop:step} to $(\bu_k,\M_k+\rho_k\Id,p_k-\rho_k)$ and $\D_k$, with $U=\RR\times\RR^n$, $W=I_{k+1}\times B$ and error $\delta_{k+1}$. Set
\[
 \bu_{k+1}=\bu_k+\bw_k,\qquad
 \M_{k+1}=\M_k+\rho_k\Id+\Tens_k,\qquad
 p_{k+1}=p_k-\rho_k .
\]
By \eqref{eq:step_error}, $\|\R_{k+1}\|_{C_b(\RR;L^1(\RR^n))}\le\delta_{k+1}$.
The support and sign conditions also hold. Since $\int_{\RR^n}\Tens_k(t)\dx=\Zero$,
\[
 E_{k+1}(t)=E_k(t)+n\int_B\rho_k(t)\dx=e(t)-d_{k+1}(t).
\]
This proves \eqref{eq:iteration} for every $k$.

\par\smallskip\noindent\textbf{Uniform convergence in time.}\enspace\ignorespaces
By \eqref{eq:step_mean} and \eqref{eq:rho_increment},
\[
 \begin{aligned}
 \|\rho_k\|_{C_b(\RR;L^1(\RR^n))}&\le 2^{-k-1}\|e\|_{L^\infty(\RR)}/n,\\
 \|\bw_k(t)\|_{L^2(\RR^n)}^2
 &\le\int_B\tr\D_k(t)\dx+\delta_{k+1} \le\sqrt n\,\delta_k+2^{-k-1}\|e\|_{L^\infty(\RR)}+\delta_{k+1}.
 \end{aligned}
\]
Thus $\sum_k\|\bw_k\|_{C_b(\RR;L^2(\RR^n))}$ and $\sum_k\|\rho_k\|_{C_b(\RR;L^1(\RR^n))}$ converge.
Together with \eqref{eq:iteration} this gives
\[
 \begin{aligned}
 \bu_k&\longrightarrow\bu &&\text{in }C_b(\RR;L^2(\RR^n;\RR^n)),\\
 p_k&\longrightarrow p &&\text{in }C_b(\RR;L^1(\RR^n)),\\
 \R_k&\longrightarrow\Zero &&\text{in }C_b(\RR;L^1(\RR^n;\Sym^n)),\\
 \M_k&\longrightarrow\bu\otimes\bu &&\text{in }C_b(\RR;L^1(\RR^n;\Sym^n)).
 \end{aligned}
\]
The linear equations imply that $(\bu,p)$ is a weak solution on the whole space. Both fields are supported in $(\supp e)\times\overline B\Subset I\times\Omega$.
Since the cone of nonpositive functions is closed in $L^1(\RR^n)$, for every $t$ we have $p(t)\le0$ almost everywhere. Also, by \eqref{eq:iteration},
\[
 \left|E_k(t)-\|\bu_k(t)\|_{L^2(\RR^n)}^2\right|
 =\left|\int_B\tr\R_k(t)\dx\right|\le\sqrt n\,\delta_k .
\]
Letting $k\to\infty$ gives
\[
 \|\bu(t)\|_{L^2(\RR^n)}^2=\lim_{k\to\infty}E_k(t)=e(t) .
\]
Proposition~\ref{prop:affine} yields $\|p(t)\|_{L^1(\RR^n)}=e(t)/n$.
\end{proof}

\section*{Acknowledgments}
Xiaoxin Zheng and Ruiyi Zhang were partially supported by the National Natural Science Foundation of China under Grant No.~12371231.

\section*{Declarations}
\noindent\textbf{Conflict of interest.}
The authors declare no conflict of interest.

\medskip
\noindent\textbf{Data availability.}
No datasets were generated or analyzed in this study.

\medskip
\noindent\textbf{Use of Generative AI.}
The authors formulated the research questions, developed the basic approach, and set the direction of the research. They used GPT to strengthen several results.
The authors take full responsibility for the mathematical content of this paper.

\par\bigskip
\noindent\begin{minipage}{\linewidth}
\noindent School of Mathematical Sciences, Beihang University, Beijing 100191, P.~R.~China.\par
\noindent Ruiyi Zhang\quad \href{mailto:ruiyizhang@buaa.edu.cn}{\texttt{ruiyizhang@buaa.edu.cn}}\par
\noindent Xiaoxin Zheng\quad \href{mailto:xiaoxinzheng@buaa.edu.cn}{\texttt{xiaoxinzheng@buaa.edu.cn}}
\end{minipage}\par

\end{document}